\documentclass[11pt]{amsart}
\usepackage{geometry}
\renewcommand{\indent}{\hspace*{\normalparindent}}

\usepackage{amsmath}
\usepackage{amssymb}
\usepackage{amsthm}
\usepackage{amsfonts, dsfont}
\usepackage{paralist}
\usepackage{graphics} 
\usepackage{epsfig} 
\usepackage{graphicx}  
\usepackage{epstopdf}
\usepackage{epstopdf}
\usepackage{verbatim}
\usepackage{mathrsfs}
\usepackage{mathtools}
\usepackage{pstricks}
\usepackage{relsize}
\usepackage{tikz}
\usepackage{tikz-cd}
\usetikzlibrary{matrix}
\usepackage{subcaption}
\usepackage{pgfplots}
\usepackage{enumitem}
\usepackage{ upgreek }
\usepackage{esint}
\usepackage[colorlinks=true]{hyperref}
\hypersetup{urlcolor=blue, linkcolor=blue, citecolor=red}
\usepackage{float}
\usepackage{bm}
\usepackage{appendix}
\usepackage[protrusion=false,final]{microtype}
\usepackage[ruled]{algorithm2e}

\usepackage{booktabs}
\usepackage{xltabular}

\usepackage{xcolor}

\usetikzlibrary{arrows.meta, calc}

\newcommand{\sto}{\mathrel{\scalebox{0.4}[1]{$\rightarrow$}}}

\newcommand{\D}[1]{\mbox{\rm #1}} 
\newcommand{\dd}{\D{d}}

\DeclareMathOperator*{\argmin}{argmin}

\usepackage{soul}
\usepackage{color}

\usepackage[abbrev]{amsrefs}

\usepackage{tikz}
\usepackage{tikz-cd}

\numberwithin{equation}{section}

\theoremstyle{plain} 
\newtheorem{theorem}{Theorem}[section]
\newtheorem{lemma}[theorem]{Lemma}

\newtheorem{corollary}[theorem]{Corollary}
\newtheorem{proposition}[theorem]{Proposition}
\newtheorem{remark}[theorem]{Remark}
\newtheorem{definition}[theorem]{Definition}
\newtheorem{informaltheorem}{Informal Theorem}

\theoremstyle{definition}
\newtheorem{assumption}{Assumptions}

\newtheorem{example}[theorem]{Example}

\definecolor{ForestGreen}{RGB}{34,139,34}
\definecolor{ao(english)}{rgb}{0.0, 0.5, 0.0}

\allowdisplaybreaks

\usepackage{lineno}
\begin{document}

\title[Dual-Ascent Dynamics for Optimal Transport]
{Dual-Ascent Dynamics for Optimal Transport:\\
Continuum Limits and Convergence Rates}

\author{Likhit Ganedi}
\address{Likhit Ganedi \newline 
Department of Mathematics, University of Utah, 155 S 1400 E, Salt Lake City, UT 84112, USA
}
\email{\texttt{lganedi@math.utah.edu}}
\thanks{}

\author{Hicham Kouhkouh}
\address{Hicham Kouhkouh \newline 
Department of Mathematics and Scientific Computing, NAWI, University of Graz, 
Heinrichstra{\ss}e 36, 8010, Graz, Austria
}
\email{\texttt{hicham.kouhkouh@uni-graz.at}}
\thanks{}

\date{\today}

\begin{abstract}
We study a regularized dual-ascent evolution driven by the measure-valued first variation of the Kantorovich dual energy. The regularization alters only the dynamics leaving the Kantorovich problem unchanged. We prove a discrete-to-continuum limit and characterize the limiting dynamics, including a restoration defect generated by the double $c$-transform. For every fixed mollification scale, we show that the transport maps generated by the dynamics converge in the long-time limit to the optimal transport maps. Our convergence results hold without a priori Hessian bounds and even when the optimal map is discontinuous. Assuming only upper bounds on the densities, we also prove a stability estimate that controls transport-map errors by the dual energy gap for general costs. This yields a logarithmic convergence rate independent of the mollification scale. For power costs, an annealing schedule for the scale improves this to an algebraic rate. Our analysis is motivated by dual-ascent methods for computational optimal transport, which perform remarkably well in practice, but lack a complete convergence theory. The general discrete-to-continuum framework provides an analytical foundation for understanding such methods and designing new dual-ascent schemes.
\end{abstract}



\maketitle

\vspace*{-3.5em}

\setcounter{tocdepth}{1}
\tableofcontents

\vspace*{-2em}

\section{Introduction}

\indent Given two probability measures $\mu \ll \mathcal{L}^d$ and $\nu\ll \mathcal{L}^d$ supported  within a compact domain $\overline\Omega\subset\mathbb R^d$ and a suitable cost function $c:\overline\Omega\times\overline\Omega\to\mathbb R$, we consider the Kantorovich optimal transport problem
\begin{equation}\label{eq: KP intro}\tag{KP}
    \inf\left\{\int_{\overline\Omega\times\overline\Omega}c(x,y)\,\dd\gamma(x,y):\gamma\in\Pi(\mu,\nu)\right\},
\end{equation}
where $\Pi(\mu,\nu)$ denotes the set of transport plans between $\mu$ and $\nu$. Rather than optimizing directly over measures on the product space $\overline\Omega\times\overline\Omega$, it is natural to use the Kantorovich dual formulation
\begin{equation}\label{eq: DP intro}\tag{DP}
    \max\left\{\mathscr E(\varphi):=\int_{\overline\Omega}\varphi\,\dd\mu+\int_{\overline\Omega}\varphi^c\,\dd\nu:\varphi\in c\mathrm{-conc}(\overline\Omega)\right\},
\end{equation}
where $\varphi^c$ denotes the $c$-transform of $\varphi$ and $c\mathrm{-conc}(\overline\Omega)$ denotes the class of $c$-concave functions. Under the assumptions considered in this work, it is well known that the maximizers of \eqref{eq: DP intro} exist, the primal and dual optimal values coincide, and that the dual maximizers generate a \(\mu-\)almost everywhere unique optimal transport map \cite{gangbo1996geometry,santambrogio2015optimal,friesecke2024optimal}.

\indent However, the numerical computation of the transport map and its optimal transport cost remains a challenging problem. While many algorithms have been proposed (see \S \ref{sec: review comput}), we focus on the dual-ascent approach, which attempts to maximize the Kantorovich dual problem directly through gradient updates of $c$-concave functions. This viewpoint was initially proposed by Chartrand, Wohlberg, Vixie and Bollt \cite{chartrand2009gradient} and subsequently further developed by Jacobs and L\'eger \cite{jacobs2020fast}, whose back-and-forth method demonstrated substantial empirical numerical gains. However, these papers lack a rigorous convergence analysis due to a fundamental analytic obstacle: the first variation of the Kantorovich dual energy is naturally only a signed measure. Even for absolutely continuous input measures, intermediate iterations can concentrate mass and produce singular pushforward measures. Thus, the first variation need not define a bounded linear functional on $L^2(\Omega)$ or, in dimensions $d\geq2$, on $\dot H^1(\Omega)$, and the corresponding Hilbert gradient that is used in \cite{chartrand2009gradient,jacobs2020fast} need not exist. For the quadratic cost, the ascent estimate of Jacobs and L\'eger \cite[Proposition 1]{jacobs2020fast} assumes uniform two-sided Hessian bounds on the $c$-concave functions, but these bounds are not guaranteed to be preserved by the updates. Nevertheless, the promising speed and accuracy of the numerical experiments motivate the development of an algorithmic framework and convergence theory that apply without imposing a priori second-order regularity or Hessian bounds on the iterates.

\indent In this work, we address this challenge by regularizing the ascent direction while preserving the original Kantorovich functional and its optimizers. We construct continuum dynamics through a vanishing time-step limit and prove convergence for every fixed admissible mollification scale. Under an additional bounded density assumption, we obtain quantitative convergence rates for both the dual energy and the associated transport maps, without assuming any additional a priori regularity on the evolution and the optimal Kantorovich potentials. In particular, our results apply even when the optimal transport map is discontinuous, as in the classical example of Caffarelli \cite{caffarelli1992regularity}, and for a general class of cost functions satisfying Assumptions \ref{ass:cost}-\ref{ass:holder-cost} in \S \ref{subsec:assumptions}.

\subsection{Construction of the Dual Ascent Dynamics}

For a \(c\)-concave function \(\varphi\), the contact relations associated with the \(c\)-transform define maps \(\mathsf T_\varphi\) and \(\mathsf T_{\varphi^c}\) at almost every point under our standing assumptions (see Theorem \ref{thm: c conc prop}). The first variation of the Kantorovich functional can be represented by the transport defect measure \(\sigma_{\varphi^c}:=\mu-(\mathsf T_{\varphi^c})\sharp\nu\) (see Theorem \ref{thm: grad flow})
\begin{equation*}
    \delta\mathscr E(\varphi;\mathsf h) =\langle\sigma_{\varphi^c},\mathsf h\rangle \qquad\forall\,\mathsf h\in C^0(\overline\Omega).
\end{equation*}
Constructing a Hilbert ascent direction from this variation requires a Hilbert space \(H\) on which \(\mathsf h\mapsto\langle\sigma_{\varphi^c},\mathsf h\rangle\) acts continuously. Then, the Riesz isomorphism would supply a representative in $H$. Although this is a standard variational construction for gradient flows, its application to the optimal transport problem encounters two structural obstructions.

\begin{itemize}
    \item \textbf{Analytic obstruction:} The measure-valued first variation has to be an element of the dual of the Hilbert Space. At first glance, it is natural to choose a stronger Hilbert Sobolev space: the embedding \(H^s(\Omega)\hookrightarrow C^0(\overline\Omega)\) for \(s>d/2\) ensures that every finite measure defines a bounded functional on \(H^s(\Omega)\). However, normalized \(c\)-concave functions satisfy uniform fractional Sobolev bounds only for \(1\leq s<1+\alpha/2\) for a constant \(0<\alpha\leq1\) that is the H\"older exponent of the cost gradient (see Proposition \ref{prop:c-concave-frac_sobolev}). These bounds provide the natural compactness used in our analysis. In the quadratic cost case, this regularity is sharp since it is easy to construct \(c\)-concave functions which are not in \(H^{3/2}\). We expect that the estimate in Proposition \ref{prop:c-concave-frac_sobolev} is sharp for other costs, but this is out of the scope of this paper. Thus, choosing a single Sobolev space that both supports arbitrary measure-valued variations and retains the natural compactness of the $c$-concave functions requires
\begin{equation*}
    \frac d2<s<1+\frac{\alpha}{2}.
\end{equation*}
These requirements cannot be satisfied in \(d\geq 3\) and are discussed further in Remark \ref{rmk:alternative_sobolev_geometry}. Note that another approach could be to use a generalized Banach space evolution in a space like \(W^{1,p}(\Omega)\) for some $p>d$. This approach has the flaw that solving a variational problem in \(W^{1,p}(\Omega)\) involves a nonlinear PDE, which can lead to expensive computations in high dimensions. We do not explore this approach, since Hilbert spaces appear to yield good empirical results in \cite{jacobs2020fast}.

    \item \textbf{Geometric obstruction:} The admissible class $c\mathrm{-conc}(\overline\Omega)$ is not stable under additive perturbations. Restoring the $c$-concavity is therefore an essential part of the iteration. This restoration may also destroy the stronger Sobolev regularity of the additive update, and its contribution must be accounted for in the convergence analysis.
\end{itemize}

\indent Our construction addresses both obstructions by combining a mollified Riesz representation of the first variation with restoration of $c$-concavity through the double $c$-transform. This allows us to retain the natural regularity and compactness of the admissible $c$-concave functions and establish a convergence theory in every spatial dimension, without imposing a priori Hessian bounds on $c$-concave functions such as those used in \cite{jacobs2020fast}.

To be precise, fix \(s \in [1,1+\alpha/2)\) and a mollification scale $0<\delta\leq\delta_0$ where $\delta_0$ is as defined in Definition \ref{def: transversal_mapping}. Using the Ern-Guermond \cite{ern2016mollification} mollifier \(\mathsf K_\delta\) from \S \ref{sec: mollification}, we define the unique solution $\mathrm P_{\delta,s}[\varphi^c]\in H^s(\Omega)$ by 
\begin{equation*}
    \left\langle \mathrm P_{\delta,s}[\varphi^c],\mathsf h \right\rangle_{H^s(\Omega)} = \left\langle\sigma_{\varphi^c},\mathsf K_\delta\mathsf h\right\rangle \qquad\forall\,\mathsf h\in H^s(\Omega).
\end{equation*}
We define the ascent direction by $\mathbf G_\delta[\varphi]:=\mathsf K_\delta\mathrm P_{\delta,s}[\varphi^c]$ and restore the $c$-concavity by taking the double $c$-transform and centering. Thus, our iteration for a fixed time step $\tau>0$ is
\begin{equation}\label{eq:intro_algo}
    \mathbf G_\delta[\varphi]:=\mathsf K_\delta\mathrm P_{\delta,s}[\varphi^c],\qquad \Phi_{n+\frac12}=\bigl(\Phi_n+\tau\mathbf G_\delta[\Phi_n]\bigr)^{cc}, \qquad \Phi_{n+1}=\Phi_{n+\frac12}-\fint_\Omega\Phi_{n+\frac12}\,\dd x.
\end{equation}
The mollification provides a regular ascent direction, the double $c$-transform restores admissibility, and subtracting the spatial mean fixes the additive constant. The convergence analysis of the continuum limit of this iteration is the main focus of this work.

\subsection{Main Results}\label{sec:main-results}

In this subsection, we summarize the main results under the standing assumptions of Assumptions \ref{ass:standing} in \ref{subsec:assumptions}. In particular, we require $\mu$ and $\nu$ to be absolutely continuous but impose no strictly positive lower bound on their densities, and the admissible costs include the power costs $c(x,y)=|x-y|^p$ for every $p>1$. In the sequel also fix \(1\leq s<1+\alpha/2\;\) and a mollification scale $0<\delta\leq\delta_0$.

\indent Our first main result concerns the vanishing time-step limit of the preceding iteration. We formulate it for general update operators $\mathbf G_\delta$ satisfying uniform boundedness and continuity assumptions (see Assumptions \ref{ass:prop_G} in \S \ref{sec:main}). This level of generality makes the discrete-to-continuum analysis independent of the specific regularization introduced here and provides a flexible framework for designing and analyzing alternative update operators tailored to specific applications.

\indent The main challenge in passing to the continuum limit is the restoration of $c$-concavity. Sobolev-gradient methods provide a natural framework for optimization in function spaces, including constrained problems involving projections onto admissible tangent spaces (see e.g.  \cite{neuberger2010sobolev,danaila2010new,reiter2021sobolev} and references therein). However, the double $c$-transform in our scheme is not a metric projection associated with the chosen Sobolev geometry. Standard general discrete-to-continuum convergence theories \cite{Peypouquet2009EvolutionEF,conteras2021} cannot be applied directly to the complete iteration since our analysis must account for the possible first-order contribution of the double $c$-transform. In statement (ii) of the following theorem, we show that this contribution enters through a restoration defect, \(\mathsf R_\delta\), in the evolution of the original $c$-concave functions. In general, it is non-zero (see 
Example \ref{ex:nontrivial-restoration-defect}) and is only defined implicitly in the dynamics. However, it has the nice property of non-negativity, and it does not appear when identifying the evolution equation for the centered conjugate trajectory \(\overline \psi\) in (ii) below.

\begin{informaltheorem}[Continuum dynamics and energy inequality]\label{informal_thm_1}
Fix a centered $c$-concave initial function $\Phi_0$. Let $\mathbf G_\delta$ satisfy Assumptions \ref{ass:prop_G}. Let $\varphi_\tau$ and $\psi_\tau$ denote the piecewise-affine interpolants of the original iterates and their centered $c$-transforms, respectively. Write $\mathscr C (f):=f-\fint_\Omega f\,\dd x$.

\begin{enumerate}[label=(\roman*)]
    \item Theorem \ref{thm: continuum limit dynamics - main}: There exist $\tau_k\downarrow0$ and $\overline\varphi,\overline\psi \in C^{0,1}([0,\infty)\times\overline\Omega)$ such that, for every $T>0$,
    \begin{equation*}
        \varphi_{\tau_k}\longrightarrow\overline\varphi, \qquad \psi_{\tau_k}\longrightarrow\overline\psi \quad\text{uniformly on }[0,T]\times\overline\Omega.
    \end{equation*}
    For every $t\geq0$, both limits are centered and $c$-concave, with
    \[
    \overline\psi(t)=\mathscr C(\overline\varphi(t)^c)\qquad\text{and}\qquad \overline\varphi(t)=\mathscr C(\overline\psi(t)^c).
    \]

    \item Theorem \ref{thm: continuum limit dynamics - main}: There exists a nonnegative restoration defect $\mathsf R_\delta \in L^\infty([0,\infty)\times\overline\Omega)$ such that
    \begin{equation*}
        \begin{aligned}
            \partial_t\overline\varphi &=\mathscr C\bigl( \mathbf G_\delta[\overline\varphi]+ \mathsf R_\delta \bigr),\qquad \text{ and } \qquad \partial_t\overline\psi =-\mathscr C\bigl( \mathbf G_\delta[\overline\varphi] \circ\mathsf T_{\overline\psi} \bigr),
        \end{aligned}
    \end{equation*}
    almost everywhere in time and space.

    \item Lemma \ref{lem: energy consistency}: For every $0\leq t_1\leq t_2$,
    \begin{equation*}
        \mathscr E(\overline\varphi(t_2)) -\mathscr E(\overline\varphi(t_1)) \geq \int_{t_1}^{t_2} \delta\mathscr E\bigl( \overline\varphi(t); \mathbf G_\delta[\overline\varphi(t)] \bigr)\,\dd t.
    \end{equation*}
\end{enumerate}
\end{informaltheorem}

The energy inequality (iii) provides the starting point for our long-time analysis. We now specialize to the specific update operator $\mathbf G_\delta$ from \eqref{eq:intro_algo}. For this choice, the integrand in the energy inequality is nonnegative and vanishes precisely at optimal Kantorovich potentials (Lemma \ref{lem: OT energy consistency}). This characterization allows us to establish convergence of the contact maps \(\mathsf T_{\overline\varphi}\) and \(\mathsf T_{\overline\psi}\) to the unique optimal transport maps from $\mu$ to $\nu$ and from $\nu$ to $\mu$, for every fixed admissible mollification scale $0<\delta\leq\delta_0$. We first state the qualitative convergence result.

\begin{informaltheorem}[Qualitative convergence]\label{informal_thm_2}
Let $\overline\varphi,\overline\psi$ be continuum limits generated by the mollified Riesz update in \eqref{eq:intro_algo} as in Informal Theorem \ref{informal_thm_1}.

\begin{enumerate}[label=(\roman*)]
    \item Theorem \ref{thm:long_time_behavior}: The trajectory $\{\overline\varphi(t):t\geq0\}$ is precompact in $C^0(\overline\Omega)$, and every accumulation point as $t\to\infty$ is an optimal Kantorovich potential. Moreover, the dual energy increases to the optimal value:
    \begin{equation*}
        \mathscr E(\overline\varphi(t)) \nearrow\mathscr E_* \qquad\text{as }t\to\infty.
    \end{equation*}

    \item Corollary \ref{cor: long time transport maps}: Along the entire trajectory,
    \begin{equation*}
        \mathsf T_{\overline\varphi(t)} \longrightarrow\mathsf T_{\mu \sto \nu} \quad\text{in }L^1(\Omega;\mu), \qquad \mathsf T_{\overline\psi(t)} \longrightarrow\mathsf T_{\nu \sto \mu} \quad\text{in }L^1(\Omega;\nu), \qquad t\to\infty,
    \end{equation*}
    where $\mathsf T_{\mu \sto \nu}$ and $\mathsf T_{\nu \sto \mu}$ are the unique optimal transport maps from $\mu$ to $\nu$ and from $\nu$ to $\mu$, respectively.
\end{enumerate}
\end{informaltheorem}

Although the Kantorovich energy remains unchanged, smoothing the ascent direction could, in principle, introduce additional stationary states. The preceding result rules out this possibility and establishes the qualitative consistency of the regularized dynamics with the original optimal transport problem. In particular, the long-time limits of the contact maps solve the original transport problem for every fixed admissible mollification scale $0<\delta\leq\delta_0$. This differs from entropic regularization, which modifies the Kantorovich objective and targets the optimizer of a regularized problem \cite{cuturi2013sinkhorn}.

\indent While qualitative convergence holds for every fixed mollification scale, it does not specify how quickly the associated maps approach the optimal transport maps or how this rate depends on $\delta$. Therefore, quantitative rates are needed to guide the choice of the mollification scale. The main ingredient is to establish a stability estimate that controls transport map errors via the dual energy gap, which allows us to convert convergence rates for the energy into convergence rates for the maps.

\indent Quantitative stability of optimal transport maps has attracted considerable attention in recent years. For the quadratic cost, Manole, Balakrishnan, Niles-Weed, and Wasserman \cite[Theorem 6]{manole2024plugin} established Lipschitz stability in $L^2$ with respect to $W_2$ perturbations of the target measure under uniform upper and positive lower Hessian bounds on the reference Brenier potential. Delalande and M\'erigot weakened these assumptions \cite[Theorem 4.2] {delalande2023quantitative} and established an $L^2$ stability estimate with exponent $1/6$ for the $W_1$ distance between target measures, assuming only that the source density is bounded above and below by strictly positive constants on a convex domain. More recently, M\'erigot \cite{merigot2026sharp} obtained the sharp exponent $1/4$ for bounded, compactly supported source densities, without requiring a positive lower bound. Recent months have seen an explosion of new results including sharp $W_2^{1/3}$ stability for uniform sources on convex bodies \cite{openai2026onethird}, its extension to log-concave sources \cite{wangwang2026logconcave}, and stability estimates for $L^r$ perturbations of reference densities of bounded variation, with $W_2$ exponent $(r-1)/(4r-2)$ under a bounded-target assumption \cite{wangwang2026regularization}. For general power costs $c(x,y)=|x-y|^p$, $p>1$, Mischler and Trevisan \cite[Theorem 1.2]{mischler2026quantitative} derived quantitative stability estimates again assuming that the source density is bounded above and below by strictly positive constants on a convex domain. Related results on stability of transport plans, coercivity, and more general source geometries can be found in \cite{linochetto2021stability,letrouit2026gluing,ford2026coercivity,ruan2026conditioning}.

\indent Rather than comparing only optimal maps corresponding to different target measures, we directly control the transport maps generated by an arbitrary $c$-concave function by its Kantorovich dual energy gap. The estimate applies to general strictly convex translation-invariant costs with $C^{1,\alpha}$ regularity and requires only upper bounds on the densities, allowing them to vanish (see Assumption \ref{ass:bounded-densities} in \S \ref{sec: quantitative rates}). Although we formulate the result in terms of the energy gap, a one-sided version of the argument can also be combined with Kantorovich duality to obtain stability under perturbations of the target measure, recovering the sharp rate $W_1^{1/4}$ for quadratic cost and improving the exponents obtained in \cite{mischler2026quantitative} for general power costs.

\begin{informaltheorem}[{Quantitative stability}]\label{informal_thm_3} 
Set $\kappa:=\alpha/(1+\alpha)$, and let $\omega_h$ be the concave modulus of continuity for $(\nabla h)^{-1}$ from Proposition \ref{prop: inverse gradient modulus}. Suppose that $\mu$ and $\nu$ have densities bounded above and compact support in $\Omega$. Denote by $\mathsf T_{\mu \sto \nu}$ and $\mathsf T_{\nu \sto \mu}$ the optimal maps from $\mu$ to $\nu$ and from $\nu$ to $\mu$, respectively. Then the following hold.
\begin{enumerate}[label=(\roman*)]
    \item Theorem \ref{thm:rates-static-contact-gap}: For any  $c$-concave function $\varphi $, define the energy gap $\mathsf e:=\mathscr E_*-\mathscr E(\varphi)$, where $\mathscr E_*$ is the optimal value of the Kantorovich problem. Then for some \(C>0\) we have the estimate 
\begin{equation*}
  \|\mathsf T_\varphi-\mathsf T_{\mu \sto \nu}\|_{L^1(\Omega;\mu)} +\|\mathsf T_{\varphi^c}-\mathsf T_{\nu \sto \mu}\|_{L^1(\Omega;\nu)} \leq 2\omega_h(C\mathsf e^\kappa).
\end{equation*}
\item  In the case of power costs $c(x,y)=|x-y|^p$, $p>1$, we get the estimates
\begin{equation*}
  \|\mathsf T_\varphi-\mathsf T_{\mu \sto \nu}\|_{L^1(\Omega;\mu)} +\|\mathsf T_{\varphi^c}-\mathsf T_{\nu \sto \mu}\|_{L^1(\Omega;\nu)} \leq C\mathsf e^{\theta_p}.
\end{equation*}
where $\theta_p = \frac{p-1}{p}$ if $1<p<2$, and $\theta_p = \frac{1}{2(p-1)}$ if $p\geq 2$.
\end{enumerate}
\end{informaltheorem}

The main novelty is to introduce a new proof technique based on the gradient translation estimate in Proposition \ref{prop:c-concave-frac_sobolev}. This estimate follows from the Besov regularity of the $c$-concave functions for $0<\alpha<1$ and from the $BV$ regularity of their gradients when $\alpha=1$. The argument extends energy-gap stability to the general class of strictly convex translation-invariant costs covered by our standing assumptions.

\indent Our final main result establishes quantitative convergence rates for the dual energy gap, the transport maps, and the transported marginals. The proof follows an HED-type strategy, originating in the classical convex gradient-flow estimates of Br\'ezis \cite{brezis1973ope} and developed further by Otto and Westdickenberg \cite{otto2014relaxation}. Here $H$, $E$, and $D$ correspond to the squared $H^s$-distance $\mathsf H_s(t)$ to an optimal Kantorovich potential, the dual energy gap $\mathsf e(t)$, and the dissipation $\mathsf D(t)$, respectively. The uniform Sobolev regularity of $c$-concave functions (Proposition \ref{prop:c-concave-frac_sobolev}) ensures that $\mathsf H_s(t)\leq M_s^2$ for some $M_s>0$. Together with the Riesz identity \eqref{eq: regularized Riesz problem}, the mollification estimate \eqref{eq: Kdelta uniform approximation}
and the energy-dissipation inequality \eqref{eq: differential continuum EDI}, this yields for some $a>0$ independent of $\delta$
\begin{equation*}
\begin{aligned}
\left\{\mathsf e(t)\leq a\delta+\sqrt{\mathsf H_s(t)\mathsf D(t)},\quad -\mathsf e'(t)\geq\mathsf D(t)\right\}
&\implies \mathsf e(t)\leq C_s\left(\delta+\frac{1}{1+t}\right),
\end{aligned}
\end{equation*}
where the differential inequalities hold almost everywhere in time. 
The HED argument thus yields algebraic decay down to an $\mathcal O(\delta)$ threshold. A separate argument combines quantitative approximation of Lipschitz test functions (Lemma \ref{lem:quantitative-mollified-approximation}) with Kantorovich--Rubinstein duality to obtain a logarithmic decay estimate independent of $\delta$.
Combining the two estimates gives the energy convergence rate. The stability estimate in Theorem \ref{thm:rates-static-contact-gap} then yields convergence rates for the transport maps and the transported marginals.

\begin{informaltheorem}[Quantitative convergence rates and annealing]\label{informal_thm_4}
Suppose that $\mu$ and $\nu$ have densities bounded above, and fix $1\leq s<1+\alpha/2$. For a continuum trajectory $(\overline\varphi,\overline\psi)$ as in Informal Theorem \ref{informal_thm_1}, define $\mathsf e(t):=\mathscr E_*-\mathscr E(\overline\varphi(t))$. Let $\kappa$, $\omega_h$, $\theta_p$, $\mathsf T_{\mu \sto \nu}$, and $\mathsf T_{\nu \sto \mu}$ be as in Informal Theorem \ref{informal_thm_3}.

\begin{enumerate}[label=(\roman*)]
    \item Theorem \ref{thm:mollified-Hs-rates}: For every admissible $0<\delta\leq\delta_0$, we have 
    \begin{equation*}
        \mathsf e(t)\leq C_s \mathsf B_\delta(t), \qquad \text{where} \qquad \mathsf B_\delta(t):=\min\left\{\delta+\frac{1}{1+t},\,\frac{1}{\log(2+t)}\right\}.
    \end{equation*}

    \item Theorem \ref{thm:mollified-Hs-rates}: Along the same trajectory, for every $1\leq q<\infty$,
    \begin{equation*}
        \|\mathsf T_{\overline\varphi(t)}-\mathsf T_{\mu \sto \nu}\|_{L^q(\mu)}+\|\mathsf T_{\overline\psi(t)}-\mathsf T_{\nu \sto \mu}\|_{L^q(\nu)}\leq C_{s,q}\left[\omega_h\!\left(C_s \mathsf B_\delta(t)^\kappa\right)\right]^{1/q}.
    \end{equation*}

    \item Corollary \ref{cor:rates-annealing}: Let $c(x,y)=|x-y|^p$ with $p>1$ and $\alpha=\min\{p-1,1\}$. Let $\delta_0$ be as defined in Definition \ref{def: transversal_mapping} and at the $n$-th discrete step use the scale $\delta(n\tau):=\delta_0/(1+n\tau)$. The resulting interpolants admit subsequential continuum limits, and along every such limit, we have for every $1\leq q<\infty$
    \begin{equation*}
        \mathsf e(t)\leq\frac{C_{s,p}}{1+t},\quad \text{and} \quad \|\mathsf T_{\overline\varphi(t)}-\mathsf T_{\mu \sto \nu}\|_{L^q(\mu)}+\|\mathsf T_{\overline\psi(t)}-\mathsf T_{\nu \sto \mu}\|_{L^q(\nu)}\leq C_{s,p,q}(1+t)^{-\theta_p/q}.
    \end{equation*}
\end{enumerate}
\end{informaltheorem}

For fixed $\delta$, the bound $\mathsf B_\delta(t)$ combines algebraic decay down to an $\mathcal O(\delta)$ threshold with logarithmic convergence to zero. The annealing strategy in (iii) removes this threshold and recovers algebraic convergence to the exact optimum. The resulting $\mathcal O(t^{-1})$ energy decay matches the classical rate for convex gradient flows without strong convexity or spectral-gap assumptions, which follows from the energy--distance estimate of Br\'ezis \cite[Chap. III, \S 3, proof of Theorem 3.7, Eq. (38), p. 77]{brezis1973ope} (see also \cite[Eqs. (1.61)--(1.62)]{otto2014relaxation}). Whether this rate is sharp under our general standing assumptions remains an open question.

\subsection{Relation with Existing Computational Approaches}\label{sec: review comput}

Computational approaches to optimal transport include direct discretizations of the Kantorovich linear program, the dynamical formulation of Benamou and Brenier \cite{benamou2000computational}, and semi-discrete methods such as the damped Newton algorithm of Kitagawa, M\'erigot and Thibert \cite{kitagawa2019convergence}. We refer the reader to \cite{peyre2019computational} for a broader account of these methods. The need for scalable algorithms has motivated regularized approaches such as entropic regularization, popularized by Cuturi \cite{cuturi2013sinkhorn}. This yields a regularized transport problem efficiently solvable by Sinkhorn iterations. However, for a fixed regularization parameter, the resulting optimizer generally differs from that of the original Kantorovich problem, although convergence is recovered as the regularization vanishes \cite{carlier2017entropic}. Transport-map estimators can be obtained through barycentric projection \cite{pooladian2021entropic}, but these generally do not satisfy the exact pushforward constraint. In contrast to entropic regularization, our construction regularizes the ascent direction while leaving the Kantorovich functional and its optimizers unchanged.

\indent Closer to the present work are methods acting directly on the admissible $c$-concave functions for the Kantorovich dual problem. For the quadratic cost, Chartrand, Wohlberg, Vixie and Bollt \cite{chartrand2009gradient} reformulated the transport problem as an unconstrained convex minimization problem and proposed an explicit gradient-descent scheme. Genevay, Cuturi, Peyr\'e and Bach \cite{genevay2016stochastic} also developed stochastic dual optimization methods, including an RKHS formulation for entropically regularized transport between continuous measures. Jacobs and L\'eger \cite{jacobs2020fast} subsequently introduced the back-and-forth method, which alternates $\dot H^1$-gradient-ascent steps on equivalent dual formulations with $c$-transforms. Their method requires only $\mathcal O(N\log N)$ operations per iteration on suitable discretized grids and exhibits rapid empirical convergence. The back-and-forth strategy has subsequently been extended to Wasserstein gradient flows by solving the dual problems arising in the JKO scheme \cite{jacobs2021back}, and to multimarginal optimal transport with pairwise costs \cite{zhou2024efficient}. The method has also been used to compute transport maps for optimal control of linear systems \cite{elamvazhuthi2025optimal}. Related Sobolev dual-ascent methods have also been developed for computing Wasserstein barycenters \cite{kim2025barycenter,kim2026sobolev}. Despite the extensive computational successes, a general convergence theory under natural regularity assumptions remains incomplete. Existing Sobolev ascent estimates require additional control along the iteration, such as a priori Hessian bounds on $c$-concave functions \cite{jacobs2020fast} or bounds on the Sobolev gradients \cite{kim2026sobolev}. Such control does not follow from $c$-concavity and absolute continuity of the marginals alone. 

\indent This gap motivates our study of dual-ascent dynamics under the natural regularity of $c$-concave functions. We address the measure-valued nature of the first variation through mollification and Sobolev Riesz representation, without regularizing the Kantorovich objective. Moreover, we account for the contribution of the double $c$-transform in the vanishing time-step limit and establish qualitative and quantitative long-time convergence of the resulting continuum dynamics and associated transport maps, without imposing a priori assumptions on the evolving $c$-concave functions. 

 \indent More broadly, the rapid empirical convergence of the back-and-forth method \cite{jacobs2020fast} suggests that its iterates are better behaved than the available theoretical guarantees, and the present work is a step towards a framework that explains this behavior. On a fixed grid, we expect the discretization itself to play a regularizing role analogous to the mollification $\mathsf K_\delta$, with the grid spacing in place of $\delta$. Extending our analysis to such grid-based schemes, and to the alternating updates of the back-and-forth method, is the subject of ongoing work by the authors. Since the discrete-to-continuum analysis of \S \ref{sec:main} only requires the assumptions \ref{ass:prop_G1}--\ref{ass:prop_G3}, it provides a systematic way to study various choices of update directions, and with suitable extensions, other numerical acceleration techniques. Finally, it would also be interesting to understand how sampling errors propagate through these dynamics when $\mu$ and $\nu$ are accessible only through samples, in the spirit of the statistical theory of transport map estimation \cite{hutterrigollet,pooladian2023minimax,divol2025optimal}.

\subsection{Organization of the Paper}

The remainder of the paper is organized as follows. In \textbf{Section \ref{sec:survey}}, we recall the optimal transport results used throughout the paper and establish the structural properties of $c$-concave functions and their contact maps. \textbf{Section \ref{sec:PDE}} develops the mollification and Riesz-lifting tools used to regularize the measure-valued variation, while \textbf{Section \ref{sec:opt}} establishes the differentiation, fractional regularity, and dual-optimization results underlying the ascent construction. In \textbf{Section \ref{sec:main}}, we study the iteration in an abstract setting, establish compactness of its time interpolants, and identify the generalized continuum equation together with a condition for vanishing of the restoration defect. \textbf{Section \ref{sec: comp OT}} then specializes the abstract theory to the Kantorovich problem and proves the energy-dissipation and long-time convergence results.

\subsection{Notation}\label{sec:notation}

For the reader's convenience, we present below the main notations used throughout the manuscript, grouped into general symbols and operators; function spaces, norms, and seminorms; duality pairings and inner products; and notions of convergence.

\subsubsection*{General symbols and operators}

\begin{xltabular}{\textwidth}{>{\raggedright\arraybackslash}p{0.15\textwidth}X}

\toprule
\textbf{Notation} & \textbf{Meaning} \\
\midrule
\endfirsthead

\toprule
\textbf{Notation} & \textbf{Meaning} \\
\midrule
\endhead

\midrule
\multicolumn{2}{r}{\small\itshape Continued on next page} \\
\endfoot

\bottomrule
\endlastfoot

$a_+$
& Positive part of $a\in\mathbb R$, defined by $\max\{a,0\}$ \\

$|x|$
& Euclidean norm of $x\in\mathbb R^d$ \\

$|k|_1$
& $\sum_{j=1}^d |k_j|$, where $k=(k_1,\ldots,k_d)\in\mathbb N_0^d$ \\

$B(x,r)$
& Open ball of center $x\in\mathbb R^d$ and radius $r>0$, i.e.\ $\{y\in\mathbb R^d:|y-x|<r\}$ \\

$\overline B(x,r)$
& Closed ball of center $x\in\mathbb R^d$ and radius $r>0$, i.e.\ $\{y\in\mathbb R^d:|y-x|\leq r\}$ \\

$\chi_E$
& Characteristic function of a set $E$ \\

$|Df|$
& Total variation measure of the distributional derivative $Df$ of a $BV$ function \\ 

$A\asymp B$
& Equivalence up to positive multiplicative constants, i.e.\ $cB\leq A\leq CB$ for some constants $c,C>0$ independent of the quantities being estimated \\

a.e.
& Almost everywhere with respect to Lebesgue measure, unless otherwise specified \\

\end{xltabular}

\subsubsection*{Function spaces}

\begin{xltabular}{\textwidth}{>{\raggedright\arraybackslash}p{0.15\textwidth}X}

\toprule
\textbf{Notation} & \textbf{Meaning} \\
\midrule
\endfirsthead

\toprule
\textbf{Notation} & \textbf{Meaning} \\
\midrule
\endhead

\midrule
\multicolumn{2}{r}{\small\itshape Continued on next page} \\
\endfoot

\bottomrule
\endlastfoot

$C^0(\overline\Omega)$
& Space of continuous functions on $\overline\Omega$, equipped with the supremum norm \\

$C^k(\Omega)$
& Space of $k$-times continuously differentiable functions on $\Omega$ \\

$C^{0,\alpha}(K)$
& Space of $\alpha$-H\"older continuous functions on $K$, with $0<\alpha\leq1$ \\

$C_c^\infty(\Omega)$
& Space of smooth functions with compact support in $\Omega$ \\

$C^{0,1}([0,T]\times\Omega)$
& Space of Lipschitz continuous functions on $[0,T]\times\Omega$ \\

$\mathcal D'(\Omega)$
& Space of distributions on $\Omega$, i.e.\ the continuous dual of $C_c^\infty(\Omega)$ \\

$L^p(\Omega)$
& Lebesgue space of $p$-integrable functions for $1\leq p<\infty$, and essentially bounded functions for $p=\infty$ \\

$L^1(\Omega;\mu)$
& Space of integrable functions with respect to the positive measure $\mu$ \\

$W^{s,p}(\Omega)$
& Sobolev space of order $s>0$ and integrability exponent $p$ \\

$H^s(\Omega)$
& Sobolev space $W^{s,2}(\Omega)$ \\

$BV(\Omega;\mathbb R^m)$
& Space of $\mathbb R^m$-valued functions of bounded variation on $\Omega$, , i.e.\ functions in $L^1(\Omega)$ whose distributional gradient is a finite matrix-valued Radon measure  \\

$B^s_{p,q}(\Omega)$
& Besov space of smoothness order $s>0$, integrability exponent $p$, and summability exponent $q$ \\

$\mathcal M(\overline\Omega)$
& Space of finite signed Radon measures on $\overline\Omega$, identified with the continuous dual of $C^0(\overline\Omega)$ \\

$\mathscr P(\overline\Omega)$
& Space of probability measures on $\overline\Omega$ \\

\end{xltabular}

\subsubsection*{Norms and seminorms}

\begin{xltabular}{\textwidth}{>{\raggedright\arraybackslash}p{0.15\textwidth}X}

\toprule
\textbf{Notation} & \textbf{Meaning} \\
\midrule
\endfirsthead

\toprule
\textbf{Notation} & \textbf{Meaning} \\
\midrule
\endhead

\midrule
\multicolumn{2}{r}{\small\itshape Continued on next page} \\
\endfoot

\bottomrule
\endlastfoot

$\|f\|_{C^0}$
& $\sup_{x\in\Omega}|f(x)|$ \\

\addlinespace

$[f]_{C^{0,\alpha}(K)}$
& $\displaystyle\sup_{\substack{x,y\in K\\x\neq y}}\frac{|f(x)-f(y)|}{|x-y|^\alpha}$ \\

\addlinespace

$\operatorname{Lip}(f)$
& Lipschitz seminorm $\displaystyle\sup_{\substack{x,y\in\operatorname{dom}(f)\\x\neq y}}\frac{|f(x)-f(y)|}{|x-y|}$ \\

\addlinespace

$\|f\|_{L^p(\Omega)}$
& $\left(\int_\Omega |f|^p\,\dd x\right)^{1/p}$ for $1\leq p<\infty$, and $\operatorname*{ess\,sup}_{x\in\Omega}|f(x)|$ for $p=\infty$ \\

\addlinespace

$\|f\|_{W^{k,p}(\Omega)}$
& $\sum_{|\beta|_1\leq k}\|D^\beta f\|_{L^p(\Omega)}$ for $k\in\mathbb N$ \\

\addlinespace

$\|f\|_{H^s(\Omega)}$
& Norm induced by $\langle\cdot,\cdot\rangle_{H^s(\Omega)}$ specified after these tables \\

\addlinespace

$\|\mu\|_{\mathcal M(\overline\Omega)}$
& Total variation norm of a signed measure $\mu$, namely $|\mu|(\overline\Omega)$ \\

\end{xltabular}

\subsubsection*{Duality pairings, inner products, and pushforward}

\begin{xltabular}{\textwidth}{>{\raggedright\arraybackslash}p{0.15\textwidth}X}

\toprule
\textbf{Notation} & \textbf{Meaning} \\
\midrule
\endfirsthead

\toprule
\textbf{Notation} & \textbf{Meaning} \\
\midrule
\endhead

\midrule
\multicolumn{2}{r}{\small\itshape Continued on next page} \\
\endfoot

\bottomrule
\endlastfoot

$\langle x^*,x\rangle$
& Duality pairing between $x^*\in X^*$ and $x\in X$ \\

\addlinespace

$\langle\mu,\varphi\rangle_{\mathcal M(\overline\Omega)}$
& $\int_{\overline\Omega}\varphi\,\dd\mu$, with $\varphi\in C^0(\overline\Omega)$; more generally, the same notation is used for $\varphi\in L^1(\overline\Omega;|\mu|)$ \\

\addlinespace

$\langle f,g\rangle_{H^1(\Omega)}$
& $\int_\Omega(\nabla f\cdot\nabla g+fg)\,\dd x$, with $f,g\in H^1(\Omega)$ \\

\addlinespace

$\langle f,g\rangle_{H^s(\Omega)}$
& Inner product on $H^s(\Omega)$ specified after these tables \\

\addlinespace

$\mathsf T\sharp\mu$
& Pushforward of a measure $\mu$ under a Borel measurable map $\mathsf T:\overline\Omega\to\overline{\Omega'}$, defined by $\int_{\overline{\Omega'}}\varphi(y)\,\dd(\mathsf T\sharp\mu)(y)=\int_{\overline\Omega}\varphi(\mathsf T(x))\,\dd\mu(x)$ for every $\varphi\in C^0(\overline{\Omega'})$, where $\overline{\Omega'}$ is compact \\

\end{xltabular}

For fractional Sobolev spaces we follow the conventions of \cite{brezis2018gagliardo}. In particular, $H^s(\Omega):=W^{s,2}(\Omega)$. For $1<s<2$, 
we equip $H^s(\Omega)$ with the scalar product
\begin{equation*}
\langle f,g\rangle_{H^s(\Omega)}:=\int_\Omega fg\,\dd x+\int_\Omega\nabla f\cdot\nabla g\,\dd x+\sum_{i=1}^d\iint_{\Omega\times\Omega}\frac{\bigl(\partial_i f(x)-\partial_i f(y)\bigr)\bigl(\partial_i g(x)-\partial_i g(y)\bigr)}{|x-y|^{d+2(s-1)}}\,\dd x\,\dd y,
\end{equation*}
and with the associated norm 
\begin{equation*}
\|f\|_{H^s(\Omega)}^2:=\langle f,f\rangle_{H^s(\Omega)}=\|f\|_{L^2(\Omega)}^2+\|\nabla f\|_{L^2(\Omega)}^2+\sum_{i=1}^d\iint_{\Omega\times\Omega}\frac{|\partial_i f(x)-\partial_i f(y)|^2}{|x-y|^{d+2(s-1)}}\,\dd x\,\dd y.
\end{equation*}
For $s=1$, we retain the standard scalar product $\;\langle f,g\rangle_{H^1(\Omega)}:=\int_\Omega\nabla f\cdot\nabla g+fg\,\dd x,\;$
with associated norm $\|f\|_{H^1(\Omega)}^2:=\langle f,f\rangle_{H^1(\Omega)}$.

For every $1\leq p<\infty$, we also define the $p$-Wasserstein distance between probability measures $\mu,\nu\in\mathscr P(\overline\Omega)$ as
\begin{equation}\label{eq: wasserstein distance}
W_p(\mu,\nu)^p:=\inf_{\gamma\in\Pi(\mu,\nu)}\int_{\overline\Omega\times\overline\Omega}|x-y|^p\,\dd\gamma(x,y).
\end{equation}

\section{Optimal Transport Preliminaries}\label{sec:survey}

In this section, we collect the standard results from optimal transport that will be used throughout the paper and fix the corresponding notation. We refer to \cite{santambrogio2015optimal,friesecke2024optimal} for general background and to \cite{gangbo1995quelques,gangbo1996geometry} for the properties of $c$-concave functions and transport maps used below.

\subsection{Problem Setting}\label{subsec:assumptions}

We work under the following standing assumptions, which are understood throughout the paper unless explicitly stated otherwise.

\begin{assumption}\label{ass:standing}
The standing assumptions are:
\begin{enumerate}[label=\normalfont (A\arabic*),ref=\normalfont (A\arabic*)]
\item\label{ass:domain} \emph{Domain.} The set $\Omega\subset\mathbb R^d$ is nonempty, bounded, open, and convex.

\item\label{ass:measures} \emph{Marginals.} The probability measures $\mu,\nu\in\mathscr P(\overline\Omega)$ are absolutely continuous with respect to Lebesgue measure $\mathcal L^d$ and have compact support contained strictly within $\Omega$.

\item\label{ass:cost} \emph{Cost structure.} The cost function is of the form $c(x,y)=h(x-y)$ for all $x,y\in\overline\Omega$, 
where $h:\mathbb R^d\to\mathbb R$ is strictly convex and even.

\item\label{ass:holder-cost} \emph{Cost regularity.} There exists $\alpha\in(0,1]$ such that $h\in C_{\mathrm{loc}}^{1,\alpha}(\mathbb R^d)$.
\end{enumerate}
\end{assumption}

In particular, Assumption \ref{ass:holder-cost} ensures that $\nabla h$ is bounded and $\alpha$-H\"older continuous on the compact set
\[
\overline\Omega-\overline\Omega:=\{x-y:x,y\in\overline\Omega\}.
\]

Unless otherwise specified, statements holding a.e.\ are understood with respect to the Lebesgue measure.

\begin{proposition}\label{prop: inverse gradient modulus}
Set $K:=\overline{\Omega}-\overline{\Omega}$. Then the restriction $\nabla h|_K:K\to\nabla h(K)$ is a homeomorphism. In particular, its inverse is uniformly continuous, and there exists a continuous, nondecreasing, concave function $\omega_h:[0,\infty)\to[0,\infty)$ with $\omega_h(0)=0$ such that
\begin{equation}\label{eq: inverse gradient modulus}
|u-v|\leq\omega_h\bigl(|\nabla h(u)-\nabla h(v)|\bigr)\qquad\forall\,u,v\in K.
\end{equation}
\end{proposition}

The existence of such a modulus $\omega_h$ follows from the standing assumptions and does not constitute an additional hypothesis on $h$.

\begin{proof}
Since $h\in C^1_{\mathrm{loc}}(\mathbb R^d)$ is strictly convex, its gradient is strictly monotone (see \cite[Theorem 2.14]{rockafellar1998variational}), namely
\[
\bigl(\nabla h(u)-\nabla h(v)\bigr)\cdot(u-v)>0
\qquad\forall\,u,v\in\mathbb R^d,\quad u\neq v.
\]
In particular, $\nabla h$ is injective. Since $K$ is compact and $\nabla h$ is continuous, its image $\nabla h(K)$ is also compact. The restriction $\nabla h|_K: K\to\nabla h(K)$ is therefore a continuous bijection between compact subsets of $\mathbb R^d$, and hence a homeomorphism. By the Heine--Cantor theorem, its inverse $(\nabla h|_K)^{-1}:\nabla h(K)\to K$ is uniformly continuous.

Define the minimal modulus of continuity of this inverse by
\[
\widetilde\omega_h(r):=\sup\bigl\{|u-v|:u,v\in K,\ |\nabla h(u)-\nabla h(v)|\leq r\bigr\}.
\]
Then $\widetilde\omega_h$ is bounded and nondecreasing, with $\widetilde\omega_h(0)=0$ and $\widetilde\omega_h(r)\to0$ as $r\downarrow0$. Following the construction in \cite[Section 2, Eq.(2.2)]{goldstein2018modulus}, we define its least concave majorant by
\[
\omega_h(r):=\inf\limits_{a,b\geq0}\bigl\{ar+b:\widetilde\omega_h(s)\leq as+b\quad\forall\,s\geq0\bigr\}.
\]
It is the pointwise infimum of all affine functions majorizing $\widetilde\omega_h$ on $[0,\infty)$. The family of such affine majorants is nonempty since $\widetilde\omega_h\leq\operatorname{diam}(K)$. As the pointwise infimum of nondecreasing affine functions, $\omega_h$ is concave and nondecreasing. Moreover, by construction, $\widetilde\omega_h\leq\omega_h\leq\operatorname{diam}(K)$. Its continuity on $(0,\infty)$ follows from concavity and finiteness, while continuity at the origin and $\omega_h(0)=0$ follow from \cite{goldstein2018modulus}. Thus, \eqref{eq: inverse gradient modulus} holds.
\end{proof}

\begin{remark}\label{rmk: inverse gradient power costs}
Consider the power cost $h(z)=\frac1p|z|^p$ with $p>1$. This function satisfies the standing assumptions with $\alpha=\min\{1,p-1\}$ and we have
\begin{equation*}
    \nabla h(z)=|z|^{p-2}z,\qquad (\nabla h)^{-1}(w)=|w|^{\frac{2-p}{p-1}}w,
\end{equation*}
where the inverse gradient is defined to be zero at the origin. An explicit choice of the modulus in \eqref{eq: inverse gradient modulus} is the following
\begin{equation}\label{eq: inverse gradient power modulus}
    \omega_h(r):= \frac{\operatorname{diam}(\Omega)^{2-p}}{p-1}\,r \; \text{ if } \,1<p\leq2, \qquad \text{ and } \qquad \omega_h(r):= 2^{\frac{p-2}{p-1}}r^{\frac1{p-1}} \; \text{ if } \, p>2.
\end{equation}
\end{remark}

\subsection{Kantorovich Duality and $c$-concavity}

For $\mu,\nu\in\mathscr{P}(\overline{\Omega})$, we denote by
\begin{equation*}
    \Pi(\mu,\nu):=\left\{\gamma\in\mathscr{P}(\overline{\Omega}\times\overline{\Omega}):(\pi_x)\sharp\gamma=\mu,\;(\pi_y)\sharp\gamma=\nu\right\}
\end{equation*}
the set of transport plans between $\mu$ and $\nu$. The Kantorovich problem is
\begin{equation}\label{eq: KP}
\tag{KP}
    \inf_{\gamma\in\Pi(\mu,\nu)}\int_{\overline{\Omega}\times\overline{\Omega}}c(x,y)\,\dd\gamma(x,y).
\end{equation}

For a function $\varphi:\overline{\Omega}\to\mathbb{R}\cup\{-\infty\}$, its $c$-transform is defined by
\begin{equation}\label{eq: c transform}
    \varphi^c(y):=\inf_{x\in\overline{\Omega}}\bigl\{c(x,y)-\varphi(x)\bigr\},
\end{equation}
and its double $c$-transform by
\begin{equation*}
    \varphi^{cc}(x):=\inf_{y\in\overline{\Omega}}\bigl\{c(x,y)-\varphi^c(y)\bigr\}.
\end{equation*}
A function $\varphi$ is called $c$-concave if $\varphi=\psi^c$ for some function $\psi$. We denote the set of such functions by $c\mathrm{-conc}(\overline{\Omega})$. Recall from \cite[Proposition 1.34]{santambrogio2015optimal} that
\begin{equation}\label{eq: cc characterization}
    \varphi^{cc}\geq\varphi, \qquad \text{ and we have } \quad \varphi^{cc}=\varphi \quad\Longleftrightarrow\quad \varphi\in c\mathrm{-conc}(\overline{\Omega}).
\end{equation}

Throughout the paper we write the Kantorovich dual problem in the single-potential form
\begin{equation}\label{eq: DP}
\tag{DP}
    \max_{\varphi\in c\mathrm{-conc}(\overline{\Omega})}\mathscr{E}(\varphi), \qquad \mathscr{E}(\varphi):= \int_{\overline{\Omega}}\varphi\,\dd\mu + \int_{\overline{\Omega}}\varphi^c\,\dd\nu.
\end{equation}
A maximizer of \eqref{eq: DP} is called an optimal \emph{Kantorovich potential} for the transport from $\mu$ to $\nu$.

The $c$-transform allows one to write the Kantorovich dual problem as a maximization over a single $c$-concave function. The following standard result \cite[Proposition 1.11]{santambrogio2015optimal} holds.

\begin{proposition}\label{prop:c-conc_kant}
Suppose that $\overline{\Omega}$ is compact and that $c$ is continuous. Then the Kantorovich dual problem \eqref{eq: DP intro} admits a maximizer $\varphi\in c\mathrm{-conc}(\overline{\Omega})$.
\end{proposition}

The second standard ingredient is strong Kantorovich duality. In our compact setting, continuity of $c$ implies the boundedness and uniform continuity required in the classical duality theorem \cite[Theorem 1.39]{santambrogio2015optimal}.

\begin{theorem}\label{thm: equiv DP KP}
The dual problem \eqref{eq: DP} admits a maximizer, and there is no duality gap:
\begin{equation*}
    \inf_{\gamma\in\Pi(\mu,\nu)} \int_{\overline{\Omega}\times\overline{\Omega}}c(x,y)\,\dd\gamma(x,y) = \max_{\varphi\in c\mathrm{-conc}(\overline{\Omega})}\mathscr{E}(\varphi).
\end{equation*}
Equivalently, the value of \eqref{eq: DP} coincides with the value of the Kantorovich problem \eqref{eq: KP}.
\end{theorem}

Proposition \ref{prop:c-conc_kant} and Theorem \ref{thm: equiv DP KP} justify the dual formulation used throughout the paper: solving \eqref{eq: DP} is equivalent, at the level of the optimal value, to solving the original Kantorovich problem \eqref{eq: KP}. The next result describes how a maximizer of the dual functional determines the corresponding optimal transport map \cite[Theorem 1.17]{santambrogio2015optimal}.

\begin{theorem}\label{thm: plan - map}
The Kantorovich problem \eqref{eq: KP} admits a unique optimal transport plan $\gamma$. Moreover, $\gamma$ is induced by a transport map $\mathsf{T}$, and is such that $\gamma=(\mathrm{id},\mathsf{T})\sharp\mu$ where $\mathsf{T}\sharp\mu=\nu$. And for every optimal Kantorovich potential $\varphi$, the optimal transport map is given $\mu$-a.e.\ by
\begin{equation}\label{eq: optimal map potential}
\mathsf{T}(x)=x-(\nabla h)^{-1}(\nabla\varphi(x)).
\end{equation}
In particular, the optimal transport map is unique $\mu$-a.e., and shall be denoted by $\mathsf T_{\mu \sto \nu}$.
\end{theorem}

The formula in \eqref{eq: optimal map potential} can be associated with an arbitrary $c$-concave function, not necessarily an optimal Kantorovich potential. More precisely, for $\varphi\in c\mathrm{-conc}(\overline{\Omega})$, we define
\begin{equation}\label{def: transport map generated}
\mathsf{T}_{\varphi}(x):=x-(\nabla h)^{-1}(\nabla\varphi(x))
\end{equation}
at every point where $\varphi$ is differentiable. The following properties will be used repeatedly throughout the paper and are taken from \cite{gangbo1995quelques,gangbo1996geometry,santambrogio2015optimal}. We give a short proof, since some of the ideas will be used throughout the paper.

\begin{theorem}\label{thm: c conc prop}
The following statements hold.
\begin{enumerate}[label=(\roman*)]

\item\label{item 1} Any $c$-concave function $\phi$ is Lipschitz continuous on $\overline{\Omega}$ and inherits a modulus of continuity from the cost:
\begin{equation*}
|\phi(x)-\phi(x')|\leq\sup_{y\in\overline{\Omega}}|c(x,y)-c(x',y)|.
\end{equation*}
In particular, $\phi$ is differentiable a.e. and
\begin{equation*}
\operatorname{Lip}(\phi)\leq\sup_{(x,y)\in\overline{\Omega}^2}|\nabla_xc(x,y)|=:L_c.
\end{equation*}

\item\label{item semiconcavity} Set $K:=\overline{\Omega}-\overline{\Omega}$ and $H:=[\nabla h]_{C^{0,\alpha}(K)}$. Then every $c$-concave function $\phi$ is uniformly semiconcave on $\Omega$ with modulus of order $r^\alpha$. More precisely, there exists $C_\alpha>0$, depending only on $\alpha$, such that
\begin{equation*}
\lambda\phi(x)+(1-\lambda)\phi(x')-\phi\bigl(\lambda x+(1-\lambda)x'\bigr)\leq C_\alpha H\lambda(1-\lambda)|x-x'|^{1+\alpha}
\end{equation*}
for every $x,x'\in\Omega$ and $\lambda\in[0,1]$.

\item\label{item 2} Any $c$-concave function $\phi$ satisfies
\begin{equation*}
\phi(x)+\phi^c(y)\leq c(x,y)\qquad\forall\,x,y\in\overline{\Omega}.
\end{equation*}
Moreover, for a.e. $x\in\overline{\Omega}$, there exists a unique point $y=\mathsf T_\phi(x)$ such that
\begin{equation*}
\phi(x)+\phi^c(y)=c(x,y).
\end{equation*}
Likewise, for a.e. $y\in\overline{\Omega}$, there exists a unique point $x=\mathsf T_{\phi^c}(y)$ such that
\begin{equation*}
\phi(x)+\phi^c(y)=c(x,y).
\end{equation*}

\item\label{item 3} The contact relation is reciprocal: if $\phi(x)+\phi^c(y)=c(x,y)$, then $y$ is a minimizer in the $cc$-transform defining $\phi(x)$ and $x$ is a minimizer in the $c$-transform defining $\phi^c(y)$. Whenever both associated minimizers are unique,
\begin{equation*}
\mathsf T_{\phi^c}\bigl(\mathsf T_\phi(x)\bigr)=x,\qquad \mathsf T_\phi\bigl(\mathsf T_{\phi^c}(y)\bigr)=y.
\end{equation*}
In particular, if $\mathsf T_\phi\sharp\mu=\nu$, then these identities hold $\mu$-a.e. and $\nu$-a.e., respectively.

\end{enumerate}
\end{theorem}

\begin{remark}\label{rmk: reciprocity not inverse}
For a general $c$-concave function $\phi$, the reciprocity of the contact relation does not imply that the associated contact maps are inverse to one another. More precisely, if $\phi(x)+\phi^c(y)=c(x,y)$, then $y$ is a minimizer in the $cc$-transform defining $\phi(x)=\phi^{cc}(x)$ and $x$ is a minimizer in the $c$-transform defining $\phi^c(y)$. However, uniqueness of the minimizer in the former does not imply uniqueness in the latter. Thus, even if $y=\mathsf T_\phi(x)$ is uniquely determined by the $cc$-transform at $x$, it does not follow that $x$ is the unique minimizer in the $c$-transform at $y$. Consequently, the compositions $\mathsf T_{\phi^c}\circ\mathsf T_\phi$ and $\mathsf T_\phi\circ\mathsf T_{\phi^c}$ need not be well-defined almost everywhere for a general $c$-concave $\phi$, and even after choosing single-valued measurable selections of the contact relations, they need not coincide with the identity almost everywhere.
\end{remark}

\begin{proof}[Proof of Theorem \ref{thm: c conc prop}]
Since $\phi$ is $c$-concave, $\phi=\phi^{cc}$ and hence
\begin{equation*}
\phi(x)=\inf_{y\in\overline{\Omega}}\{c(x,y)-\phi^c(y)\}.
\end{equation*}
For two families $(a_y)_y$ and $(b_y)_y$, one has $|\inf_y a_y-\inf_y b_y|\leq\sup_y|a_y-b_y|$. Applying this with $a_y=c(x,y)-\phi^c(y)$ and $b_y=c(x',y)-\phi^c(y)$ yields
\begin{equation*}
|\phi(x)-\phi(x')|\leq\sup_{y\in\overline{\Omega}}|c(x,y)-c(x',y)|.
\end{equation*}
Since $c(x,y)=h(x-y)$ and $\nabla h$ is bounded on the compact set $K=\overline{\Omega}-\overline{\Omega}$, item \ref{item 1} follows, together with a.e. differentiability from Rademacher's theorem.

For item \ref{item semiconcavity}, fix $y\in\overline{\Omega}$ and set $u_y(x):=h(x-y)-\phi^c(y)$. Since
\begin{equation*}
|\nabla u_y(x)-\nabla u_y(x')|\leq H|x-x'|^\alpha,
\end{equation*}
the functions $u_y$ are semiconcave with a common modulus of order $r^\alpha$; see \cite[Proposition 2.1.2]{cannarsa2004semiconcave}. Because $\phi=\inf_yu_y$ and the infimum of functions sharing the same semiconcavity modulus preserves that modulus, \cite[Proposition 2.1.5]{cannarsa2004semiconcave} gives
\begin{equation*}
\lambda\phi(x)+(1-\lambda)\phi(x')-\phi\bigl(\lambda x+(1-\lambda)x'\bigr)\leq C_\alpha H\lambda(1-\lambda)|x-x'|^{1+\alpha}.
\end{equation*}

The inequality in item \ref{item 2} follows from the definition of the $c$-transform. Since $\overline\Omega$ is compact and the functions involved are continuous, the infima defining $\phi^c$ and $\phi^{cc}$ are attained. Let $x\in\Omega$ be a differentiability point of $\phi$ and let $y\in\overline\Omega$ be a contact point, so that $\phi(x)+\phi^c(y)=c(x,y)$. We denote by $\partial_1 c$ and $\partial_2 c$ the partial derivatives with respect to the first and second variables, respectively. By the definition of the $c$-transform, we have $\phi(z)\leq c(z,y)-\phi^c(y)$ for every $z\in\overline\Omega$, with equality at $z=x$. Thus, the function $z\mapsto c(z,y)-\phi^c(y)$ touches $\phi$ from above at $x$. Equivalently, the function $z\mapsto c(z,y)-\phi^c(y)-\phi(z)$ attains its minimum at the interior point $x$ where it is differentiable. The first-order optimality condition therefore gives
\begin{equation}\label{eq:contact-gradient-first}
\nabla\phi(x)=\partial_1c(x,y)=\nabla h(x-y).
\end{equation}
Strict convexity of $h$ implies that $\nabla h$ is injective, so the contact point $y=\mathsf T_\phi(x)$ is unique. In particular, if $\mu\ll\mathcal L^d$ and a measurable map $\mathsf T$ satisfies the contact relation $\mu$-almost everywhere, then
\begin{equation*}
\nabla\phi(x)=\partial_1c(x,\mathsf T(x))\qquad\text{for $\mu$-almost every }x.
\end{equation*}
Similarly, if $\phi^c$ is differentiable at a contact point $y$, then $z\mapsto c(x,z)-\phi(x)$ touches $\phi^c$ from above at $y$, giving
\begin{equation}\label{eq:contact-gradient-second}
\nabla\phi^c(y)=\partial_2c(x,y)=-\nabla h(x-y).
\end{equation}
Again, strict convexity of $h$ implies uniqueness of the contact point $x=\mathsf T_{\phi^c}(y)$. Since both $\phi$ and $\phi^c$ are Lipschitz, these uniqueness statements hold at Lebesgue-almost every point of their respective domains.

Finally, the equality $\phi(x)+\phi^c(y)=c(x,y)$ means simultaneously that $y$ realizes the infimum defining $\phi^{cc}(x)=\phi(x)$ and that $x$ realizes the infimum defining $\phi^c(y)$. Whenever the corresponding minimizers are unique, they are inverse to one another. If $\mathsf T_\phi\sharp\mu=\nu$, the exceptional set on which $\mathsf T_{\phi^c}$ is not uniquely defined is $\nu$-negligible; pulling it back through $\mathsf T_\phi$ gives the first inverse identity $\mu$-a.e., and the second follows analogously.
\end{proof}

\begin{remark}\label{rmk: infimum in c transform}
Item \ref{item 2} may equivalently be expressed in terms of the minimizers appearing in the $c$- and $cc$-transforms. For a.e. $y\in\overline{\Omega}$, the infimum defining $\phi^c(y)$ is attained at the unique point $\mathsf{T}_{\phi^c}(y)\in\overline{\Omega}$, and
\begin{equation*}
\phi^c(y)=c(\mathsf{T}_{\phi^c}(y),y)-\phi(\mathsf{T}_{\phi^c}(y)).
\end{equation*}
Likewise, for a.e. $x\in\overline{\Omega}$, the infimum defining $\phi^{cc}(x)=\phi(x)$ is attained at the unique point $\mathsf{T}_\phi(x)\in\overline{\Omega}$, and
\begin{equation*}
\phi(x)=c(x,\mathsf{T}_\phi(x))-\phi^c(\mathsf{T}_\phi(x))=\phi^{cc}(x).
\end{equation*}
Thus $\mathsf{T}_\phi$ and $\mathsf{T}_{\phi^c}$ are the maps defined a.e. by the unique minimizers of the $cc$- and $c$-transforms, respectively. Whenever the corresponding minimizers are unique at both points of a contact pair, the reciprocity statement in item \ref{item 3} shows that the two maps are inverses of one another at that pair.
\end{remark}

Every $c$-concave function $\varphi$ generates an a.e.-defined map $\mathsf{T}_\varphi$ and, since $\mu\ll\mathcal{L}^d$, a corresponding pushforward measure $\mathsf{T}_\varphi\sharp\mu$. Likewise, $\mathsf{T}_{\varphi^c}$ is defined $\nu$-a.e. and induces the measure $(\mathsf{T}_{\varphi^c})\sharp\nu$. These constructions lead naturally to the transport defect $\mu-(\mathsf{T}_{\varphi^c})\sharp\nu$, whose variational interpretation will be established in \S \ref{sec: Kant functional}, after developing the differentiation properties of the $c$-transform. There we show that this signed measure represents the first variation of the Kantorovich functional and that its vanishing characterizes optimal Kantorovich potentials.

\subsection{The Kantorovich Dual Problem}\label{sec:main prob}

Fix $1\leq s<1+\alpha/2$. We shall consider the set of centered $c$-concave states
\begin{equation}\label{set Kant potential}
\mathfrak X:=\left\{\varphi\in H^s(\Omega)\cap C^0(\overline\Omega):\ \varphi=\varphi^{cc}\ \text{on }\overline\Omega,\quad \frac1{|\Omega|}\int_\Omega\varphi\,\dd x=0\right\}
\end{equation}
We shall later show in Proposition \ref{prop:c-concave-frac_sobolev} that, under the standing assumptions, the $H^s$ regularity in \eqref{set Kant potential} is automatically satisfied by every centered $c$-concave function for $1\leq s<1+\alpha/2$. We include it explicitly here because $H^s(\Omega)$ is the Hilbert space used in the regularized variational formulation.

The functional $\mathscr E$ is invariant under addition of constants. Indeed, if $a\in\mathbb R$, then
\begin{equation*}
(\varphi+a)^c=\varphi^c-a,
\end{equation*}
and, since $\mu$ and $\nu$ are probability measures, $\mathscr E(\varphi+a)=\mathscr E(\varphi)$. Thus every $c$-concave admissible function may be centered by subtracting its Lebesgue mean without changing its energy, so that
\begin{equation}\label{eq: equivalence centered dual}
\max_{\varphi\in c\mathrm{-conc}(\overline\Omega)}\mathscr E(\varphi)=\max_{\varphi\in\mathfrak X}\mathscr E(\varphi).
\end{equation}
The maximizers in $\mathfrak X$ are precisely the centered optimal Kantorovich potentials. The set $\mathfrak X$ will serve as the state space for the dual-ascent dynamics.

\begin{remark}
A set analogous to $\mathfrak X$, denoted by $K_0$, was introduced in \cite{brenier1991polar} and subsequently used in \cite{gangbo1994elementary}. It plays the same structural role: it combines the geometric admissibility condition with the regularity required by the dynamics and a normalization removing the invariance under additive constants.
\end{remark}

\section{Regularization and PDE}\label{sec:PDE}

\subsection{Ern-Guermond Mollifications}\label{sec: mollification}

A key technical ingredient in both the algorithm and its analysis is the use of mollification operators adapted to bounded domains. Standard convolution mollifiers require an extension outside $\Omega$, which is particularly inconvenient for measures that may charge the boundary. Therefore, we use the mollification operator introduced by Ern and Guermond in \cite{ern2016mollification}, whose construction remains entirely inside the domain. In this section, we collect some basic estimates and properties of this operator tailored to our setting.

Let $\Omega \subset \mathbb{R}^d$ be a bounded Lipschitz domain. Note that in the bounded setting this is equivalent to the strongly Lipschitz condition adopted in \cite{ern2016mollification}, so the results quoted there apply without change. Let $\rho\in C^{\infty}_{c}(\mathbb{R}^{d})$ be a standard mollification kernel whose support is the unit ball. We also assume that {$\rho \geq 0$} and the normalization condition
\begin{equation}\int_{\mathbb{R}^{d}}{\rho(x)\,\dd x} = \int_{B(0,1)}{\rho(x)\;\dd x} =1.
\end{equation}

The main idea is to use a smooth mapping ${\vartheta}_{\delta}:\Omega \longrightarrow \Omega$ that is close to the identity and pushes points away from the boundary for all $x\in \Omega$. More precisely, we have the following definition.

\begin{definition}[Shrinking maps]
\label{def: transversal_mapping}
Let $\Omega\subset\mathbb R^d$ be a bounded Lipschitz domain. Following \cite[Section 2.1 and Lemma 2.1]{ern2016mollification}, fix a smooth outward transversal vector field $j\in C^\infty(\mathbb R^d;\mathbb R^d)$ to $\partial\Omega$ and define
\[
\vartheta_\delta(x):=x-\delta j(x),\qquad x\in\overline\Omega.
\]
There exist constants $r>0$, $\delta_0\in(0,1]$, and $C>0$ such that, for every $0<\delta\leq\delta_0$,
\[
\vartheta_\delta(\overline\Omega)+\delta r\,\overline{B}(0,1)\subset\Omega,\qquad \|D\vartheta_\delta-I\|_{L^\infty(\Omega)}\leq C\delta,
\]
where the closed-ball inclusion follows from \cite[Lemma 2.1(iii)]{ern2016mollification} upon reducing $r$. Moreover, since $j$ is smooth on $\mathbb R^d$ and $\Omega$ is bounded, $j$ is Lipschitz on $\overline\Omega$. Hence, reducing $\delta_0$ if necessary, we have
\begin{equation}\label{eq:shrinking-map-lipschitz}
\frac12|x-y|\leq|\vartheta_\delta(x)-\vartheta_\delta(y)|\leq\frac32|x-y| \quad \text{ for all } x,y\in\overline\Omega \text{ and } 0<\delta\leq\delta_0.
\end{equation}
% for all $x,y\in\overline\Omega$ and $0<\delta\leq\delta_0$. 
In particular, $\vartheta_\delta$ is a bi-Lipschitz homeomorphism from $\overline\Omega$ onto its image in $\Omega$.
\end{definition}

We can now define the mollification operator $\mathsf{K}_\delta$. For any $f\in L^{1}(\Omega)$ and $x\in \Omega$,
\begin{equation}\label{def: mollification}
\begin{aligned}
    \mathsf{K}_\delta f(x) &:= \int_{B(0,1)}{\rho(z)\,f\left({\vartheta}_{\delta}(x) + \delta \, r\, z \right)\,\dd z} \\
    &= \frac{1}{(\delta \, r)^d}\int_{\overline{\Omega}} {\rho\left(\frac{y-{\vartheta}_{\delta}(x)}{\delta\, r}\right)f(y)\,\dd y}.
\end{aligned}
\end{equation}

The following properties of $\mathsf{K}_\delta$, established in \cite{ern2016mollification}, will be useful for the subsequent analysis.

\begin{proposition}\label{prop: mollification smooth}
Let $\Omega$ be a bounded Lipschitz domain in $\mathbb R^d$. Then $\mathsf K_\delta$ is linear and satisfies:
\begin{enumerate}[label=(\roman*),ref=(\roman*)]
\item\label{prop: smooth_boundary} For every $f\in L^1(\Omega)$, $\mathsf K_\delta f\in C^\infty(\overline\Omega)$, in the sense that $\mathsf K_\delta f\in C^\infty(\Omega)$ and all its derivatives extend continuously to $\overline\Omega$.
\item\label{prop: bounded_linear} $\mathsf K_\delta:H^1(\Omega)\to H^1(\Omega)$ is uniformly bounded for $0<\delta\leq\delta_0$.
\item\label{prop: convergence} For every $f\in H^1(\Omega)$, we have $\mathsf K_\delta f\longrightarrow f$ in $H^1(\Omega)$ as $\delta\downarrow0$.
\item\label{prop: mollification approximation rate} There exists a constant $C>0$, independent of $\delta$, such that
\begin{equation}\label{eq: Kdelta uniform approximation}
\|\mathsf K_\delta f-f\|_{L^\infty(\Omega)}\leq C\delta\|\nabla f\|_{L^\infty(\Omega)}\qquad\forall\,f\in W^{1,\infty}(\Omega).
\end{equation}
\end{enumerate}
\end{proposition}

\begin{proof}
Linearity follows directly from the definition of $\mathsf K_\delta$. Item \ref{prop: smooth_boundary} follows from \cite[Lemma 3.1]{ern2016mollification}. Items \ref{prop: bounded_linear} and \ref{prop: convergence} follow from \cite[Lemma 3.2, Theorem 3.3, and Corollary 3.4]{ern2016mollification}. 
Finally, item \ref{prop: mollification approximation rate} follows from \cite[Theorem 3.5, Eq. (3.9)]{ern2016mollification}, applied with $s=1$ and $p=\infty$.
\end{proof}

The next result provides quantitative bounds for the mollification operator.

\begin{proposition}\label{prop: infty_bound}
Let $0<\delta\leq\delta_0$. The following estimates hold.

\begin{enumerate}[label=(\roman*),ref=(\roman*)]
\item For every $p\in[1,\infty]$, there exists a constant $C_p>0$, independent of $\delta$, such that
\begin{equation}\label{eq: Kdelta Lp C0}
\|\mathsf K_\delta f\|_{C^0(\overline\Omega)}\leq C_p\,\delta^{-d/p}\|f\|_{L^p(\Omega)}\qquad\forall\,f\in L^p(\Omega).
\end{equation}
\item There exists a constant $C>0$, independent of $\delta$, such that
\begin{equation}\label{eq: Kdelta H1 gradient}
\|\nabla\mathsf K_\delta f\|_{C^0(\overline\Omega)}\leq C\,\delta^{-d/2}\|\nabla f\|_{L^2(\Omega)}\qquad\forall\,f\in H^1(\Omega).
\end{equation}
\item For every $1\leq s$, there exists $C_s>0$, independent of $\delta$, such that
\begin{equation}\label{eq: Kdelta Hs W1infty sharp}
\|\mathsf K_\delta f\|_{W^{1,\infty}(\Omega)}\leq C_s\,\delta^{-d/2}\|f\|_{H^s(\Omega)}\qquad\forall\,f\in H^s(\Omega).
\end{equation}
\end{enumerate}

\end{proposition}

\begin{proof}
Let $p\in[1,\infty]$ and let $q$ be its conjugate exponent. By the definition of $\mathsf K_\delta$ and H\"older's inequality, for every $x\in\Omega$,
\begin{align*}
|\mathsf K_\delta f(x)| &\leq\frac{1}{(\delta r)^d}\int_\Omega\rho\left(\frac{y-\vartheta_\delta(x)}{\delta r}\right)|f(y)|\,\dd y\\
&\leq(\delta r)^{-d/p}\|\rho\|_{L^q(\mathbb R^d)}\|f\|_{L^p(\Omega)}.
\end{align*}
This proves \eqref{eq: Kdelta Lp C0} with $C_p=r^{-d/p}\|\rho\|_{L^q(\mathbb R^d)}$, including the cases $p=1$ and $p=\infty$. The estimate extends to $\overline\Omega$ by Proposition \ref{prop: mollification smooth}.

To prove \eqref{eq: Kdelta H1 gradient}, first let $f$ be smooth. Differentiating the representation \eqref{def: mollification} gives
\begin{equation*}
\nabla\mathsf K_\delta f(x)=D\vartheta_\delta(x)^{\top}\mathsf K_\delta(\nabla f)(x).
\end{equation*}
By \eqref{eq:shrinking-map-lipschitz} and the derivative bound in Definition \ref{def: transversal_mapping}, we have $\|D\vartheta_\delta\|_{L^\infty(\Omega)}\leq3/2$ for $0<\delta\leq\delta_0$. Applying \eqref{eq: Kdelta Lp C0} with $p=2$ to $\nabla f$, we obtain
\begin{equation*}
\|\nabla\mathsf K_\delta f\|_{C^0(\overline\Omega)}\leq\frac32 C_2\,\delta^{-d/2}\|\nabla f\|_{L^2(\Omega)}.
\end{equation*}
The estimate extends to every $f\in H^1(\Omega)$ by density. Finally, combining \eqref{eq: Kdelta Lp C0} with $p=2$ and \eqref{eq: Kdelta H1 gradient}, and using the continuous embedding $H^s(\Omega)\hookrightarrow H^1(\Omega)$ for $s\geq1$, yields \eqref{eq: Kdelta Hs W1infty sharp}.
\end{proof}

Finally, we show that the adjoint of the mollification operator is injective, since we will need the result in \S \ref{sec: comp OT}.

\begin{proposition}\label{prop:EG-adjoint-injective}
Fix $0<\delta\leq\delta_0$ and $s\geq0$. Let $\sigma\in\mathcal M(\overline\Omega)$. If
\begin{equation}\label{eq: Kstar annihilation}
\left\langle\sigma,\mathsf K_\delta \mathsf h\right\rangle_{\mathcal M(\overline\Omega)}=0\qquad\forall\,\mathsf h\in C^\infty_c(\Omega),
\end{equation}
then $\sigma=0$. Equivalently, the adjoint map
\begin{equation*}
\mathsf K_\delta^*:\mathcal M(\overline\Omega)\longrightarrow H^s(\Omega)^*,\qquad \langle\mathsf K_\delta^*\sigma,\mathsf h\rangle:=\langle\sigma,\mathsf K_\delta \mathsf h\rangle,
\end{equation*}
is injective.
\end{proposition}

\begin{proof}
Assume \eqref{eq: Kstar annihilation} and
set $\eta:=(\vartheta_\delta)\sharp\sigma$. Since $\vartheta_\delta(\overline\Omega)$ is a compact subset of $\Omega$, the measure $\eta$ is compactly supported in $\Omega$. Using the definition of $\mathsf K_\delta$ from \eqref{def: mollification} in \eqref{eq: Kstar annihilation} and applying Fubini's theorem yields
\begin{equation*}
\int_\Omega\mathsf h(y)(\rho_\delta*\eta)(y)\,\dd y=0
\qquad\forall\,\mathsf h\in C_c^\infty(\Omega),
\end{equation*}
where $\rho_\delta(x):=(\delta r)^{-d}\rho(x/(\delta r))$. Hence $\rho_\delta*\eta=0$ in $\mathcal D'(\Omega)$ and we also have 
\begin{equation*}
\operatorname{supp}(\rho_\delta*\eta)
\subset\vartheta_\delta(\overline\Omega)+\delta r\overline B(0,1)
\subset\Omega.
\end{equation*}
Extending $\eta$ by zero to $\mathbb R^d$, we obtain $\rho_\delta*\eta=0$ in $\mathcal D'(\mathbb R^d)$. Taking Fourier transforms gives 
\begin{equation*}
\widehat{\rho_\delta}(\xi)\widehat\eta(\xi)=0
\qquad\forall\,\xi\in\mathbb R^d.
\end{equation*}
Since $\widehat{\rho_\delta}(0)=1$ and $\widehat{\rho_\delta}$ is continuous, it does not vanish on some ball $B(0,R)$. Hence $\widehat\eta=0$ on $B(0,R)$. As $\eta$ is a compactly supported distribution, its Fourier transform extends to an entire function on $\mathbb C^d$ (see \cite[Theorem 7.1.14]{hormander2015analysis}). In particular, $\widehat\eta$ is real analytic on $\mathbb R^d$ and, since it vanishes on a nonempty open subset of $\mathbb R^d$, it must vanish identically on $\mathbb R^d$ (see \cite{mityagin2020zero}). By injectivity of the Fourier transform on tempered distributions, $\eta=0$.

Finally, $\vartheta_\delta:\overline\Omega\to\vartheta_\delta(\overline\Omega)$ is a homeomorphism, so its inverse $\vartheta_\delta^{-1}$ is continuous on $\vartheta_\delta(\overline\Omega)$. Recall that the definition $\eta=(\vartheta_\delta)\sharp\sigma$ gives
\begin{equation*}
\int_{\vartheta_\delta(\overline\Omega)}F(y)\,\dd\eta(y)
=\int_{\overline\Omega}F(\vartheta_\delta(x))\,\dd\sigma(x)
\qquad\forall\,F\in C(\vartheta_\delta(\overline\Omega)).
\end{equation*}
Given $\phi\in C^0(\overline\Omega)$, choose $F:=\phi\circ\vartheta_\delta^{-1}$, which is continuous on $\vartheta_\delta(\overline\Omega)$. Since $\vartheta_\delta^{-1}(\vartheta_\delta(x))=x$, we obtain
\begin{equation*}
\int_{\overline\Omega}\phi(x)\,\dd\sigma(x)
=\int_{\overline\Omega}\phi\bigl(\vartheta_\delta^{-1}(\vartheta_\delta(x))\bigr)\,\dd\sigma(x)
=\int_{\vartheta_\delta(\overline\Omega)}\phi\bigl(\vartheta_\delta^{-1}(y)\bigr)\,\dd\eta(y)=0.
\end{equation*}
As this holds for every $\phi\in C^0(\overline\Omega)$, we conclude that $\sigma=0$.
\end{proof}

\subsection{The Regularized Riesz Problem}

In this subsection, we collect some properties of the regularized Riesz problem that will be needed in \S \ref{sec: comp OT}. We begin with its definition.

\begin{definition}[Regularized Riesz problem]\label{def: mollified elliptic}
Fix $0<\delta\leq\delta_0$ and $1\leq s<1+\alpha/2$. For every $\sigma\in\mathcal M(\overline\Omega)$, define $\mathrm P_{\delta,s}[\sigma]\in H^s(\Omega)$ as the Riesz representative of the regularized functional
\begin{equation*}
\psi\longmapsto\left\langle\sigma,\mathsf K_\delta\psi\right\rangle_{\mathcal M(\overline\Omega)}.
\end{equation*}
More precisely, $\mathrm P_{\delta,s}[\sigma]$ is required to satisfy
\begin{equation}\label{eq: regularized Riesz problem}
    \left\langle\mathrm P_{\delta,s}[\sigma],\psi\right\rangle_{H^s(\Omega)}=\left\langle\sigma,\mathsf K_\delta\psi\right\rangle_{\mathcal M(\overline\Omega)}\qquad\forall\,\psi\in H^s(\Omega),
\end{equation}
where $\langle\cdot,\cdot\rangle_{H^s(\Omega)}$ denotes the $H^s$ inner product defined in \S \ref{sec:notation}, and $\langle\cdot,\cdot\rangle_{\mathcal M(\overline\Omega)}$ is the duality product between $\mathcal M(\overline\Omega)$ and $C^0(\overline\Omega)$. Equivalently, if the adjoint  $\mathsf K_\delta^*:\mathcal M(\overline\Omega)\longrightarrow H^s(\Omega)^*$ is defined by
\begin{equation}\label{eq: definition Kstar Hs}
\left\langle\mathsf K_\delta^*\sigma,\psi\right\rangle_{H^s(\Omega)^*,H^s(\Omega)}:=\left\langle\sigma,\mathsf K_\delta\psi\right\rangle_{\mathcal M(\overline\Omega)},
\end{equation}
then
\begin{equation*}
\mathcal R_s\mathrm P_{\delta,s}[\sigma]=\mathsf K_\delta^*\sigma\qquad\text{in }H^s(\Omega)^*,
\end{equation*}
where $\mathcal R_s:H^s(\Omega)\to H^s(\Omega)^*$ is the Riesz isomorphism associated with the chosen inner product. 
This expression is well-defined even when $\sigma$ charges $\partial\Omega$, since $\mathsf K_\delta\psi$ extends continuously to $\overline\Omega$ by Proposition \ref{prop: mollification smooth}. No trace of $\psi$ on $\partial\Omega$ is required.
\end{definition}

We next establish existence, uniqueness, stability, and nondegeneracy of the regularized Riesz representative.

\begin{proposition}
\label{prop: existence uniqueness}
Fix $0<\delta\leq\delta_0$ and $1\leq s<1+\alpha/2$. For every $\sigma\in\mathcal M(\overline\Omega)$, there exists a unique solution $\mathrm P_{\delta,s}[\sigma]\in H^s(\Omega)$ of \eqref{eq: regularized Riesz problem}. Moreover, there exists a constant $C_{\delta,s}>0$ such that
\begin{equation}\label{eq: Pdelta Hs estimate}
\|\mathrm P_{\delta,s}[\sigma]\|_{H^s(\Omega)}=\|\mathsf K_\delta^*\sigma\|_{H^s(\Omega)^*}\leq C_{\delta,s}\|\sigma\|_{\mathcal M(\overline\Omega)}\qquad\forall\,\sigma\in\mathcal M(\overline\Omega).
\end{equation}
In particular, the map $\sigma\longmapsto\mathrm P_{\delta,s}[\sigma]$ is linear and bounded from $\mathcal M(\overline\Omega)$ into $H^s(\Omega)$. Furthermore, the following energy identity holds:
\begin{equation}\label{eq: Riesz energy identity}
\left\langle\sigma,\mathsf K_\delta\mathrm P_{\delta,s}[\sigma]\right\rangle_{\mathcal M(\overline\Omega)}=\|\mathrm P_{\delta,s}[\sigma]\|_{H^s(\Omega)}^2.
\end{equation}
In particular, $\sigma=0\;\Longleftrightarrow\;\mathrm P_{\delta,s}[\sigma]=0\;\Longleftrightarrow\;\left\langle\sigma,\mathsf K_\delta\mathrm P_{\delta,s}[\sigma]\right\rangle_{\mathcal M(\overline\Omega)}=0$.
\end{proposition}

An important consequence of this proposition is the positive definiteness of the quadratic form
\[
\sigma\longmapsto\left\langle\sigma,\mathsf K_\delta\mathrm P_{\delta,s}[\sigma]\right\rangle_{\mathcal M(\overline\Omega)}
\]
on $\mathcal M(\overline\Omega)$. In particular, the regularization preserves the nondegeneracy of the measure-valued first variation: its associated energy vanishes if and only if $\sigma=0$. This property will be instrumental in identifying the stationary states of the regularized ascent dynamics and establishing its long-time convergence.

\begin{proof}
For $\sigma\in\mathcal M(\overline\Omega)$, define $\ell_{\delta,\sigma}(\psi):=\left\langle\sigma,\mathsf K_\delta\psi\right\rangle_{\mathcal M(\overline\Omega)}$ for all $\psi\in H^s(\Omega)$. 
By \eqref{eq: Kdelta Lp C0} in Proposition \ref{prop: infty_bound}, applied with $p=2$, and the continuous embedding $H^s(\Omega)\hookrightarrow L^2(\Omega)$, we have
\[
|\ell_{\delta,\sigma}(\psi)|\leq\|\sigma\|_{\mathcal M(\overline\Omega)}\|\mathsf K_\delta\psi\|_{C^0(\overline\Omega)}\leq C_{\delta,s}\|\sigma\|_{\mathcal M(\overline\Omega)}\|\psi\|_{H^s(\Omega)}.
\]
Thus $\ell_{\delta,\sigma}\in H^s(\Omega)^*$ and, by definition of the dual norm,
\begin{equation}\label{eq: regularized functional norm}
\|\ell_{\delta,\sigma}\|_{H^s(\Omega)^*}=\sup_{\substack{\psi\in H^s(\Omega)\\\|\psi\|_{H^s(\Omega)}\leq1}}|\ell_{\delta,\sigma}(\psi)|\leq C_{\delta,s}\|\sigma\|_{\mathcal M(\overline\Omega)}.
\end{equation}
Since $H^s(\Omega)$ is a Hilbert space, the Riesz representation theorem gives a unique $\mathrm P_{\delta,s}[\sigma]\in H^s(\Omega)$ such that
\[
\left\langle\mathrm P_{\delta,s}[\sigma],\psi\right\rangle_{H^s(\Omega)}=\ell_{\delta,\sigma}(\psi)\qquad\forall\,\psi\in H^s(\Omega).
\]
By the definition of the adjoint operator in \eqref{eq: definition Kstar Hs}, we have $\ell_{\delta,\sigma}=\mathsf K_\delta^*\sigma$. Since the Riesz isomorphism $\mathcal R_s$ is isometric, i.e.\ $\|\mathcal R_s f\|_{H^s(\Omega)^*}=\|f\|_{H^s(\Omega)}$ for every $f\in H^s(\Omega)$, we obtain
\[
\|\mathrm P_{\delta,s}[\sigma]\|_{H^s(\Omega)}=\|\ell_{\delta,\sigma}\|_{H^s(\Omega)^*}=\|\mathsf K_\delta^*\sigma\|_{H^s(\Omega)^*}\leq C_{\delta,s}\|\sigma\|_{\mathcal M(\overline\Omega)},
\]
which proves \eqref{eq: Pdelta Hs estimate}. Linearity follows from the linear dependence of $\ell_{\delta,\sigma}$ on $\sigma$ and uniqueness of the Riesz representative. Taking $\psi=\mathrm P_{\delta,s}[\sigma]$ in \eqref{eq: regularized Riesz problem} yields \eqref{eq: Riesz energy identity}. 

Finally, due to the inclusion $C^\infty_c(\Omega) \subset H^s(\Omega)$ the injectivity of $\mathsf K_\delta^*$ was established in Proposition \ref{prop:EG-adjoint-injective}. Since $\mathcal R_s\mathrm P_{\delta,s}[\sigma]=\mathsf K_\delta^*\sigma$, we can use \eqref{eq: Riesz energy identity} to conclude the last statement of the proposition. 
\end{proof}

\begin{remark}\label{rmk:regularized-Riesz-strong}
Let $P:=\mathrm P_{\delta,s}[\sigma]$. Recall that $\mathsf K_\delta$ admits the integral-kernel representation
\begin{equation*}
\mathsf K_\delta\psi(x)=\int_\Omega k_\delta(x,y)\psi(y)\,\dd y,\qquad k_\delta(x,y):=\frac1{(\delta r)^d}\rho\left(\frac{y-\vartheta_\delta(x)}{\delta r}\right).
\end{equation*}
Setting $\eta:=(\vartheta_\delta)\sharp\sigma$, define $f_{\delta,\sigma}(y):=\int_{\overline\Omega}k_\delta(x,y)\,\dd\sigma(x)=(\rho_\delta*\eta)(y)\in C_c^\infty(\Omega).$ By Fubini's theorem, the right-hand side of \eqref{eq: regularized Riesz problem} becomes
\begin{equation*}
\langle\sigma,\mathsf K_\delta\psi\rangle_{\mathcal M(\overline\Omega)}=\int_\Omega f_{\delta,\sigma}\psi\,\dd x.
\end{equation*}
Thus, identifying the adjoint regularization with a measure on $\overline\Omega$, we have $\mathsf K_\delta^*\sigma=f_{\delta,\sigma}\mathcal L^d\llcorner\Omega$. This means that even if $\sigma$ charges $\partial\Omega$, its regularization is supported strictly inside $\Omega$ and contributes only to the interior forcing term, without introducing a separate boundary component.\\
\textbullet\, For $s=1$, the variational problem \eqref{eq: regularized Riesz problem} is the weak formulation of the Neumann problem
\begin{equation*}
    P-\Delta P=f_{\delta,\sigma} \text{ in }\Omega, \quad \text{ with } \quad \partial_{\mathbf n}P=0 \text{ on }\partial\Omega
\end{equation*}
where the boundary condition is understood in the weak Neumann-trace sense. Thus, the Riesz isomorphism $\mathcal R_1$ corresponds to the Neumann realization of $I-\Delta$.\\
\textbullet\, For $1<s<1+\alpha/2$, write $\beta:=s-1\in(0,1/2)$ and introduce the unnormalized regional fractional Laplacian
\begin{equation*}
\mathscr L_{\Omega,\beta}v(x):=\int_\Omega\frac{v(x)-v(y)}{|x-y|^{d+2\beta}}\,\dd y,
\end{equation*}
whose integral is absolutely convergent for sufficiently smooth $v$. By symmetry,
\begin{equation*}
\iint_{\Omega\times\Omega}\frac{(v(x)-v(y))(w(x)-w(y))}{|x-y|^{d+2\beta}}\,\dd x\,\dd y=2\int_\Omega(\mathscr L_{\Omega,\beta}v)w\,\dd x.
\end{equation*}
For sufficiently regular $P$ and $\psi$, the scalar product defining \eqref{eq: regularized Riesz problem} can be written as
\begin{equation*}
\langle P,\psi\rangle_{H^s(\Omega)}=\int_\Omega P\psi\,\dd x+\int_\Omega\bigl[\nabla P+2\mathscr L_{\Omega,\beta}(\nabla P)\bigr]\cdot\nabla\psi\,\dd x,
\end{equation*}
where $\mathscr L_{\Omega,\beta}$ acts componentwise. Formally integrating by parts gives the nonlocal Neumann problem
\begin{equation*}
    P-\Delta P-2\operatorname{div}\bigl(\mathscr L_{\Omega,\beta}(\nabla P)\bigr)=f_{\delta,\sigma} \; \text{ in }\Omega, \quad \text{ with } \quad \bigl[\nabla P+2\mathscr L_{\Omega,\beta}(\nabla P)\bigr]\cdot\mathbf n=0 \; \text{ on }\partial\Omega.
\end{equation*}
\end{remark}

\section{Differentiation, Regularity, and Dual Optimization} \label{sec:opt}

\subsection{Gangbo-type Differentiation Results} \label{sec:differentiation}

In the sequel, we shall need differentiation formulas for the $c$- and $cc$-transforms under additive perturbations. This first lemma is a particular case of a differentiation result for the $c$-transform due to Gangbo (see Lemma 4.5 in \cite{gangbo1995quelques}). We give the proof for the reader's convenience, before we present an analogous result for the $cc$-transform in Lemma \ref{lem: diff 2} below.

\begin{lemma}\label{lem: diff 1}
Let $\varphi$ be $c$-concave, and let $\mathsf h\in C^0(\overline\Omega)$. For $\varepsilon\in\mathbb R$, set
\begin{equation*}
\varphi_\varepsilon(x):=(\varphi^c+\varepsilon\mathsf h)^c(x)=\inf_{y\in\overline\Omega}\{c(x,y)-\varphi^c(y)-\varepsilon\mathsf h(y)\}.
\end{equation*}
Then
\begin{equation}\label{eq: nice bound}
|\varphi_\varepsilon(x)-\varphi(x)|\leq|\varepsilon|\,\|\mathsf h\|_{C^0(\overline\Omega)}\qquad\forall\,x\in\overline\Omega.
\end{equation}
Moreover, at every $x\in\overline\Omega$ for which the minimizer $\mathsf T_\varphi(x)$ is unique,
\begin{equation}\label{eq: two sided diff c}
\lim_{\varepsilon\to0}\frac{(\varphi^c+\varepsilon\mathsf h)^c(x)-\varphi(x)}{\varepsilon}=-\mathsf h(\mathsf T_\varphi(x)).
\end{equation}
In particular, \eqref{eq: two sided diff c} holds for a.e. $x\in\Omega$.
\end{lemma}

\begin{proof}
Since $\varphi=\varphi^{cc}$, we have
\begin{equation}\label{eq:cc-transform_def}
\varphi(x)=\min_{y\in\overline\Omega}\{c(x,y)-\varphi^c(y)\}.
\end{equation}
On the other hand, we have the inequalities
\begin{equation*}
c(x,y)-\varphi^c(y)-|\varepsilon|\|\mathsf h\|_{C^0(\overline\Omega)} \leq c(x,y)-\varphi^c(y)-\varepsilon\mathsf h(y) \leq c(x,y)-\varphi^c(y)+|\varepsilon|\|\mathsf h\|_{C^0(\overline\Omega)}.
\end{equation*}
The estimate \eqref{eq: nice bound} follows immediately from taking the infimum over \(y \in \overline \Omega\).

Fix $x$ such that the minimizer in the definition of $\varphi^{cc}(x)$ is unique, and write $y_0:=\mathsf T_\varphi(x)$. For every $\varepsilon\neq0$, let $y_\varepsilon$ be a minimizer in the definition of $\varphi_\varepsilon(x)$ which exists due to compactness of \(\overline{\Omega}\) and  of the cost. We first claim that
\begin{equation*}
y_\varepsilon\longrightarrow y_0\qquad\text{as }\varepsilon\to0.
\end{equation*}
Indeed, if $\varepsilon_n\to0$, compactness of $\overline\Omega$ yields, after extraction of a subsequence, $y_{\varepsilon_n}\to\bar y$. By \eqref{eq: nice bound} and continuity,
\begin{equation*}
\varphi(x)=c(x,\bar y)-\varphi^c(\bar y),
\end{equation*}
so $\bar y$ is a minimizer in \eqref{eq:cc-transform_def}. Uniqueness gives $\bar y=y_0$, and the claim follows.

Using $y_0$ as a competitor in the perturbed problem and the minimality of $\varphi(x)$ gives
\begin{equation*}
-\varepsilon\mathsf h(y_\varepsilon)\leq\varphi_\varepsilon(x)-\varphi(x)\leq-\varepsilon\mathsf h(y_0).
\end{equation*}
If $\varepsilon>0$, division by $\varepsilon$ yields
\begin{equation*}
-\mathsf h(y_\varepsilon)\leq\frac{\varphi_\varepsilon(x)-\varphi(x)}{\varepsilon}\leq-\mathsf h(y_0),
\end{equation*}
whereas if $\varepsilon<0$ the inequalities are reversed:
\begin{equation*}
-\mathsf h(y_0)\leq\frac{\varphi_\varepsilon(x)-\varphi(x)}{\varepsilon}\leq-\mathsf h(y_\varepsilon).
\end{equation*}
Since $y_\varepsilon\to y_0$ and $\mathsf h$ is continuous, both cases give
\begin{equation*}
\lim_{\varepsilon\to0}\frac{\varphi_\varepsilon(x)-\varphi(x)}{\varepsilon}=-\mathsf h(y_0).
\end{equation*}
Finally, by Theorem \ref{thm: c conc prop}\,\ref{item 2}, the minimizer defining \(\varphi^{cc}(x)\) is unique for a.e.\ \(x\in\Omega\), so the differentiation formula holds almost everywhere.
\end{proof}

This lemma yields an analogous result when applied to $\varphi^{c}$ instead of $\varphi$. In this case, and noting that $\varphi^{cc}=\varphi$, one has
\begin{equation}\label{eq: nice bound 2}
    |(\varphi^{cc} + \varepsilon \mathsf{h})^{c}(y) - \varphi^{c}(y)| \leq |\varepsilon|\, \max\limits_{x\in \overline{\Omega}} |\mathsf{h}(x)|, \quad \forall\, y\in \overline{\Omega}.
\end{equation}
and
\begin{equation}\label{eq: diff 1 phi cc}
\lim_{\varepsilon\to0}\frac{(\varphi+\varepsilon\mathsf h)^c(y)-\varphi^c(y)}{\varepsilon}=-\mathsf h(\mathsf T_{\varphi^c}(y))
\end{equation}
for a.e. $y\in \overline{\Omega}$ where $\mathsf{T}_{\varphi^{c}}$ is the unique minimizer in the $c$-transform.

\begin{corollary}
\label{cor: moving c transform quotient}
Let $(\varphi_k)_k$ and $(\mathsf h_k)_k$ be sequences in $C^0(\overline\Omega)$ such that $\varphi_k\to \varphi$ and $\mathsf h_k\to\mathsf h$ in $C^0(\overline\Omega)$, and let $\varepsilon_k\downarrow0$. Fix $y\in\overline\Omega$ and assume that the minimizer of $x\mapsto c(x,y)-\varphi(x)$ is unique, denoted by $x_y$. Then
\begin{equation}\label{eq: moving c transform quotient}
\frac{(\varphi_k+\varepsilon_k\mathsf h_k)^c(y)-\varphi_k^c(y)}{\varepsilon_k}\longrightarrow-\mathsf h(x_y).
\end{equation}
\end{corollary}

\begin{proof}
Choose
\begin{equation*}
a_k\in\argmin_{x\in\overline\Omega}\{c(x,y)-\varphi_k(x)\},\qquad b_k\in\argmin_{x\in\overline\Omega}\{c(x,y)-\varphi_k(x)-\varepsilon_k\mathsf h_k(x)\}.
\end{equation*}
Since $\varphi_k\to \varphi$ and $\varphi_k+\varepsilon_k\mathsf h_k\to \varphi$ uniformly, compactness of $\overline\Omega$ and uniqueness of the limiting minimizer imply $a_k,b_k\to x_y$. By minimality,
\begin{equation*}
-\mathsf h_k(b_k)\leq\frac{(\varphi_k+\varepsilon_k\mathsf h_k)^c(y)-\varphi_k^c(y)}{\varepsilon_k}\leq-\mathsf h_k(a_k).
\end{equation*}
Passing to the limit proves the assertion.
\end{proof}

The next result records the stability of the $c$-transform with respect to the uniform norm.

\begin{proposition}[Stability of the $c$-transform]\label{prop: stability}
Let $f,g\in C^0(\overline{\Omega})$. Then
\begin{equation}\label{eq:nice bound c}
\|f^c-g^c\|_{C^0(\overline{\Omega})}\leq\|f-g\|_{C^0(\overline{\Omega})}.
\end{equation}
Moreover,
\begin{equation*}
\|f^{cc}-g^{cc}\|_{C^0(\overline{\Omega})}\leq\|f-g\|_{C^0(\overline{\Omega})}.
\end{equation*}
In particular, if $\varphi$ is $c$-concave and $\mathsf h\in C^0(\overline{\Omega})$, then
\begin{equation}\label{eq: nice bound cc}
\|(\varphi+\varepsilon\mathsf h)^{cc}-\varphi\|_{C^0(\overline\Omega)}\leq|\varepsilon|\,\|\mathsf h\|_{C^0(\overline\Omega)}\qquad\forall\,\varepsilon\in\mathbb R.
\end{equation}
\end{proposition}

\begin{proof}
Set $M:=\|f-g\|_{C^0(\overline{\Omega})}$. Since $g(x)-M\leq f(x)\leq g(x)+M$ for every $x\in\overline{\Omega}$, we have
\[
c(x,y)-g(x)-M\leq c(x,y)-f(x)\leq c(x,y)-g(x)+M\qquad\forall\,x,y\in\overline{\Omega}.
\]
Taking the infimum over $x\in\overline{\Omega}$ yields
\[
g^c(y)-M\leq f^c(y)\leq g^c(y)+M\qquad\forall\,y\in\overline{\Omega}.
\]
Hence $|f^c(y)-g^c(y)|\leq M$ for every $y\in\overline{\Omega}$, which proves \eqref{eq:nice bound c}. Applying this estimate twice gives
\[
\|f^{cc}-g^{cc}\|_{C^0(\overline{\Omega})}\leq\|f^c-g^c\|_{C^0(\overline{\Omega})}\leq\|f-g\|_{C^0(\overline{\Omega})}.
\]
Finally, taking $f=\varphi+\varepsilon\mathsf h$ and $g=\varphi$, and using $\varphi^{cc}=\varphi$ by $c$-concavity, we obtain \eqref{eq: nice bound cc}.
\end{proof}

Lemma \ref{lem: diff 1} provides the two-sided differentiation formula
\begin{equation}\label{eq: lem: diff 1}
\lim_{\varepsilon\to0}\frac{(\varphi^c+\varepsilon\mathsf h)^c(x)-\varphi(x)}{\varepsilon}=-\mathsf h(\mathsf T_\varphi(x))
\end{equation}
for a.e. $x\in\overline{\Omega}$. The corresponding statement for the double $c$-transform is much more subtle, since the minimizer in the reverse $c$-transform need not be unique at the point $\mathsf T_\varphi(x)$. As a consequence, the double $c$-transform may introduce a nontrivial first-order correction to the additive perturbation. It is this possible first-order contribution that will later give rise to the restoration defect $\mathsf R_\delta$ in the continuum dynamics of Theorem \ref{thm: continuum limit dynamics - main}.

\begin{lemma}\label{lem: diff 2}
Let $\varphi$ be $c$-concave, and let $\mathsf h\in C^0(\overline\Omega)$. For every $x\in\overline\Omega$ at which $\mathsf T_\varphi(x)$ is uniquely defined, let
\begin{equation*}
\mathcal A_\varphi(x):=\argmin_{z\in\overline\Omega}\left\{c\bigl(z,\mathsf T_\varphi(x)\bigr)-\varphi(z)\right\}
\end{equation*}
denote the corresponding reverse contact fiber. Then
\begin{equation}\label{eq: diff cc positive bounds}
\mathsf h(x)\leq\liminf_{\varepsilon\downarrow0}\frac{(\varphi+\varepsilon\mathsf h)^{cc}(x)-\varphi(x)}{\varepsilon}\leq\limsup_{\varepsilon\downarrow0}\frac{(\varphi+\varepsilon\mathsf h)^{cc}(x)-\varphi(x)}{\varepsilon}\leq\max_{z\in\mathcal A_\varphi(x)}\mathsf h(z),
\end{equation}
and
\begin{equation}\label{eq: diff cc negative bounds}
\min_{z\in\mathcal A_\varphi(x)}\mathsf h(z)\leq\liminf_{\varepsilon\uparrow0}\frac{(\varphi+\varepsilon\mathsf h)^{cc}(x)-\varphi(x)}{\varepsilon}\leq\limsup_{\varepsilon\uparrow0}\frac{(\varphi+\varepsilon\mathsf h)^{cc}(x)-\varphi(x)}{\varepsilon}\leq\mathsf h(x).
\end{equation}
In particular, if $\mathsf h$ is constant on $\mathcal A_\varphi(x)$, then the full two-sided derivative exists and
\begin{equation}\label{eq: diff cc two sided}
\lim_{\varepsilon\to0}\frac{(\varphi+\varepsilon\mathsf h)^{cc}(x)-\varphi(x)}{\varepsilon}=\mathsf h(x).
\end{equation}
This applies, in particular, whenever $\mathcal A_\varphi(x)=\{x\}$.
\end{lemma}

\begin{proof}
We first prove \eqref{eq: diff cc positive bounds}. Since $f\leq f^{cc}$ for every function $f$, for every $\varepsilon>0$ we have
\begin{equation}\label{eq: proof lw bd}
\frac{(\varphi+\varepsilon\mathsf h)^{cc}(x)-\varphi(x)}{\varepsilon}\geq\mathsf h(x).
\end{equation}
Fix $x$ such that $y:=\mathsf T_\varphi(x)$ is uniquely defined. Since $\varphi=\varphi^{cc}$,
\begin{equation*}
\varphi(x)= c(x,y)-\varphi^c(y).
\end{equation*}
By definition of the $c$-transform,
\begin{equation*}
(\varphi+\varepsilon\mathsf h)^{cc}(x)\leq c(x,y)-(\varphi+\varepsilon\mathsf h)^c(y),
\end{equation*}
and therefore
\begin{equation}\label{eq: proof up bd}
\frac{(\varphi+\varepsilon\mathsf h)^{cc}(x)-\varphi(x)}{\varepsilon}\leq\frac{\varphi^c(y)-(\varphi+\varepsilon\mathsf h)^c(y)}{\varepsilon}.
\end{equation}

We next identify the limit of the right-hand side. The minimizers in the definition of $\varphi^c(y)$ are the elements of $\mathcal A_\varphi(x)$. Since $\overline\Omega$ is compact and $\mathsf h$ is continuous, there exists $z_\ast\in\mathcal A_\varphi(x)$ such that
\begin{equation*}
\mathsf h(z_\ast)=\max_{z\in\mathcal A_\varphi(x)}\mathsf h(z).
\end{equation*}
For each $\varepsilon>0$, let $z_\varepsilon$ be a minimizer in the definition of $(\varphi+\varepsilon\mathsf h)^c(y)$. Using $z_\ast$ as a competitor gives
\begin{equation*}
(\varphi+\varepsilon\mathsf h)^c(y)\leq c(z_\ast,y)-\varphi(z_\ast)-\varepsilon\mathsf h(z_\ast)=\varphi^c(y)-\varepsilon\max_{z\in\mathcal A_\varphi(x)}\mathsf h(z).
\end{equation*}
On the other hand, since $\varphi^c(y)\leq c(z_\varepsilon,y)-\varphi(z_\varepsilon)$,
\begin{equation*}
(\varphi+\varepsilon\mathsf h)^c(y)=c(z_\varepsilon,y)-\varphi(z_\varepsilon)-\varepsilon\mathsf h(z_\varepsilon)\geq\varphi^c(y)-\varepsilon\mathsf h(z_\varepsilon).
\end{equation*}
Putting both inequalities together, we infer
\begin{equation}\label{eq: envelope bounds}
-\mathsf h(z_\varepsilon)\leq\frac{(\varphi+\varepsilon\mathsf h)^c(y)-\varphi^c(y)}{\varepsilon}\leq-\max_{z\in\mathcal A_\varphi(x)}\mathsf h(z).
\end{equation}

We claim that every accumulation point of $z_\varepsilon$ as $\varepsilon\downarrow0$ belongs to $\mathcal A_\varphi(x)$. Indeed, let $\varepsilon_n\downarrow0$ and, after extraction, suppose that $z_{\varepsilon_n}\to\bar z\in\overline\Omega$. By stability of the $c$-transform,
\begin{equation*}
(\varphi+\varepsilon_n\mathsf h)^c(y)\longrightarrow\varphi^c(y),
\end{equation*}
and passing to the limit in
\begin{equation*}
(\varphi+\varepsilon_n\mathsf h)^c(y)=c(z_{\varepsilon_n},y)-\varphi(z_{\varepsilon_n})-\varepsilon_n\mathsf h(z_{\varepsilon_n})
\end{equation*}
gives
\begin{equation*}
\varphi^c(y)=c(\bar z,y)-\varphi(\bar z).
\end{equation*}
Thus, $\bar z\in\mathcal A_\varphi(x)$.

Let $(\varepsilon_n)_n$ be any sequence with $\varepsilon_n\downarrow0$. After extraction, we may assume that $z_{\varepsilon_n}\to\bar z\in\mathcal A_\varphi(x)$. Passing to the limit in \eqref{eq: envelope bounds} yields
\begin{equation*}
-\mathsf h(\bar z)\leq\liminf_{n\to\infty}\frac{(\varphi+\varepsilon_n\mathsf h)^c(y)-\varphi^c(y)}{\varepsilon_n}\leq\limsup_{n\to\infty}\frac{(\varphi+\varepsilon_n\mathsf h)^c(y)-\varphi^c(y)}{\varepsilon_n}\leq-\max_{z\in\mathcal A_\varphi(x)}\mathsf h(z).
\end{equation*}
Since $\bar z\in\mathcal A_\varphi(x)$, one has $\mathsf h(\bar z)\leq\max_{\mathcal A_\varphi(x)}\mathsf h$, and therefore
\begin{equation*}
-\mathsf h(\bar z)\geq-\max_{z\in\mathcal A_\varphi(x)}\mathsf h(z).
\end{equation*}
The preceding chain of inequalities forces equality throughout. Since the original sequence $(\varepsilon_n)_n$ was arbitrary,
\begin{equation*}
\lim_{\varepsilon\downarrow0}\frac{(\varphi+\varepsilon\mathsf h)^c(y)-\varphi^c(y)}{\varepsilon}=-\max_{z\in\mathcal A_\varphi(x)}\mathsf h(z).
\end{equation*}
Equivalently,
\begin{equation}\label{eq: reverse envelope positive}
\lim_{\varepsilon\downarrow0}\frac{\varphi^c(y)-(\varphi+\varepsilon\mathsf h)^c(y)}{\varepsilon}=\max_{z\in\mathcal A_\varphi(x)}\mathsf h(z).
\end{equation}
Combining \eqref{eq: proof lw bd}, \eqref{eq: proof up bd}, and \eqref{eq: reverse envelope positive} proves \eqref{eq: diff cc positive bounds}.

We now prove \eqref{eq: diff cc negative bounds}. Write $\varepsilon=-\eta$ with $\eta>0$ and apply \eqref{eq: diff cc positive bounds} to the perturbation $-\mathsf h$. This gives
\begin{equation*}
-\mathsf h(x)\leq\liminf_{\eta\downarrow0}\frac{(\varphi-\eta\mathsf h)^{cc}(x)-\varphi(x)}{\eta}\leq\limsup_{\eta\downarrow0}\frac{(\varphi-\eta\mathsf h)^{cc}(x)-\varphi(x)}{\eta}\leq-\min_{z\in\mathcal A_\varphi(x)}\mathsf h(z).
\end{equation*}
Since
\begin{equation*}
\frac{(\varphi-\eta\mathsf h)^{cc}(x)-\varphi(x)}{-\eta}=-\frac{(\varphi-\eta\mathsf h)^{cc}(x)-\varphi(x)}{\eta},
\end{equation*}
negating the preceding inequalities and using
\begin{equation*}
-\limsup a_\eta=\liminf(-a_\eta),\qquad -\liminf a_\eta=\limsup(-a_\eta),
\end{equation*}
yields \eqref{eq: diff cc negative bounds}.

Finally, by Theorem \ref{thm: c conc prop}\,\ref{item 3}, one has $x\in\mathcal A_\varphi(x)$. If $\mathsf h$ is constant on $\mathcal A_\varphi(x)$, its common value is therefore $\mathsf h(x)$, and both \eqref{eq: diff cc positive bounds} and \eqref{eq: diff cc negative bounds} reduce to
\begin{equation*}
\lim_{\varepsilon\downarrow0}\frac{(\varphi+\varepsilon\mathsf h)^{cc}(x)-\varphi(x)}{\varepsilon}=\mathsf h(x)=\lim_{\varepsilon\uparrow0}\frac{(\varphi+\varepsilon\mathsf h)^{cc}(x)-\varphi(x)}{\varepsilon}.
\end{equation*}
The full two-sided limit \eqref{eq: diff cc two sided} exists, and the case $\mathcal A_\varphi(x)=\{x\}$ follows immediately.
\end{proof}

\subsection{Regularity of \(c\)-concave Functions}

We provide uniform fractional Sobolev bounds and gradient translation estimates for centered \(c\)-concave functions. Besides being of independent interest, these estimates provide the compactness needed in the discrete-to-continuum analysis of \S \ref{sec:main} and the convergence analysis. The proof is based on proving higher Besov regularity for the centered \(c\)-concave functions by combining the pointwise upper bound on the second difference quotients which comes from semiconcavity (Theorem \ref{thm: c conc prop}\ref{item semiconcavity}), with an integrated lower bound which comes from the Lipschitz property  (Theorem \ref{thm: c conc prop}\ref{item 1}) and the finite perimeter of \(\Omega\).

\begin{proposition}
\label{prop:c-concave-frac_sobolev}
Set \(\Omega_z:=\{y\in\Omega:y+z\in\Omega\}\) for any \(z \in \mathbb{R}^d\),  and  let \(s \in [1,1+\alpha/2)\), where \(\alpha\) is as in \ref{ass:holder-cost}. Then there exist \(C_0=C_0(d,\Omega,h,\alpha)>0\) and \(C_s=C_s(d,\Omega,h,\alpha,s)>0\) such that every \(c\)-concave function \(\varphi\) with zero average satisfies
\begin{equation}
\label{eq:conjugate-gradient-translation}
\int_{\Omega_z}|\nabla\varphi(y+z)-\nabla\varphi(y)|\,\dd y \leq C_0|z|^\alpha \quad \forall z \in \mathbb{R}^d\qquad \text{ and } \qquad \|\varphi\|_{H^s(\Omega)}\leq C_s.
\end{equation}
\end{proposition}

\begin{proof}
From \ref{ass:holder-cost}, set
\begin{equation*}
K:=\overline{\Omega}-\overline{\Omega},\qquad L_c:=\|\nabla h\|_{C^0(K)}<+\infty,\qquad H:=[\nabla h]_{C^{0,\alpha}(K)}<+\infty.
\end{equation*}
By item \ref{item 1} of Theorem \ref{thm: c conc prop}, every $c$-concave function $\varphi$ satisfies $\operatorname{Lip}(\varphi)\leq L_c$. Since $\varphi$ has zero mean, the Poincar\'e inequality gives
\begin{equation}\label{eq:uniform-L2-frac}
\|\varphi\|_{L^2(\Omega)}\leq C_\Omega\|\nabla\varphi\|_{L^2(\Omega)}\leq C_\Omega|\Omega|^{1/2}L_c.
\end{equation}
Together with $\|\nabla\varphi\|_{L^2(\Omega)}\leq|\Omega|^{1/2}L_c$, this proves the Sobolev bound for $s=1$. Now we show the fractional bound for $1<s<1+\alpha/2<2$.

Since $\Omega$ is bounded and convex, it is a bounded Lipschitz domain. We may therefore apply the difference characterization of fractional Sobolev spaces in \cite[Proposition 2.4, Equation (2.2)]{brezis2018gagliardo} with difference order $M=2$ and exponent $p=2$. We keep their notational convention and write for \(z \in \mathbb{R}^d\),
\begin{equation*}
\Delta_z f(x):=f(x+z)-f(x),\qquad \Delta_z^2f(x):=f(x+2z)-2f(x+z)+f(x).
\end{equation*}
We have the equivalence
\begin{equation}\label{eq:BM-characterization}
\|f\|_{H^s(\Omega)}\asymp\|f\|_{L^2(\Omega)}+\left(\int_{\mathbb R^d}\int_{\Omega_{2z}}\frac{|\Delta_z^2f(x)|^2}{|z|^{d+2s}}\,\dd x\,\dd z\right)^{1/2},
\end{equation}
where we have used the convexity of $\Omega$, to note that requiring $x,x+2z\in\Omega$ will automatically have the segment between those points contained in \(\Omega\). To show the fractional Sobolev regularity in \eqref{eq:conjugate-gradient-translation}, we estimate \(\Delta^2_z \varphi\). The gradient translation estimate in \eqref{eq:conjugate-gradient-translation} will arise as a consequence of our estimates.

By applying item \ref{item semiconcavity} of Theorem \ref{thm: c conc prop} with $x'=x+2z$ and $\lambda=1/2$, there exists $C_\alpha>0$, depending only on $\alpha$, such that
\begin{equation}\label{eq:one-sided-difference}
\Delta_z^2\varphi(x)\leq C_\alpha H|z|^{1+\alpha}
\end{equation}
for every $x \in \Omega_{2z}$.

On the other hand, we can write $\Delta_z^2\varphi(x)=F_z(x+z)-F_z(x)$ for $F_z(x):=\varphi(x+z)-\varphi(x)$. A change of variables and the Lipschitz estimate $|F_z(x)|\leq L_c|z|$ yield
\begin{align}
\int_{\Omega_{2z}}\Delta_z^2\varphi(x)\,\dd x &=\int_{\Omega_{2z}+z}F_z(x)\,\dd x-\int_{\Omega_{2z}}F_z(x)\,\dd x \notag\\
&\geq-L_c|z|\,|(\Omega_{2z}+z)\mathbin{\triangle}\Omega_{2z}|,
\label{eq:integrated-second-order-difference_lowerbound}
\end{align}
where $\triangle$ denotes the symmetric difference of sets: $A\mathbin{\triangle}B:=(A\setminus B)\cup(B\setminus A)$.

Since \(\Omega\) is bounded and convex, it has finite perimeter. We use the notation \(P(E):=|D\chi_E|(\mathbb R^d)\) to denote the perimeter of a measurable set $E$. Writing \(\Omega_{2z} = \Omega \cap (\Omega-2z)\), we may apply the standard $BV$ translation estimate \cite[Remark 3.25]{ambrosio2000functions} to derive
\begin{equation}
\label{eq:symmetric-difference-bound}
|(\Omega_{2z}+z)\mathbin{\triangle}\Omega_{2z}| \leq |z|P(\Omega_{2z}) \leq |z|\bigl(P(\Omega)+P(\Omega-2z)\bigr) =2P(\Omega)|z|,
\end{equation}
where we used subadditivity of perimeter under intersections and its invariance under translations. Combining \eqref{eq:integrated-second-order-difference_lowerbound}, \eqref{eq:symmetric-difference-bound}, and \eqref{eq:one-sided-difference} with the equality \(|a| = 2a_+-a\) we obtain
\begin{equation}\label{eq:integrated-second-difference}
\int_{\Omega_{2z}}|\Delta_z^2\varphi(x)|\,\dd x\leq 2|\Omega|C_\alpha H |z|^{1+\alpha}+2L_cP(\Omega)|z|^2 \leq C|z|^{1+\alpha},
\end{equation}
where in the last inequality, we used that \(\Omega_{2z}=\emptyset\) whenever \(2|z| \geq \operatorname{diam}(\Omega)\) and \(C\) is a constant depending only on \(\Omega,h,\alpha\).

Suppose that \(0<\alpha<1\). By the second-difference characterization of Besov spaces \cite[Equations (2.1),(2.2)]{devore1993besov}, we have
\begin{equation*}
\|f\|_{B^{1+\alpha}_{1,\infty}(\Omega)} \asymp \|f\|_{L^1(\Omega)} +\sup_{z\neq0}\frac{1}{|z|^{1+\alpha}} \int_{\Omega_{2z}}|\Delta_z^2f(x)|\,\dd x.
\end{equation*}
Thus, \eqref{eq:uniform-L2-frac} and \eqref{eq:integrated-second-difference} give \(\|\varphi\|_{B^{1+\alpha}_{1,\infty}(\Omega)}\leq C\).

Now the gradient translation estimate in \eqref{eq:conjugate-gradient-translation} follows from standard Besov space results. Since \(\Omega\) is a bounded Lipschitz domain, we can apply \cite[Theorem 6.1]{devore1993besov} to find a Besov extension \(\widetilde\varphi\) to \(\mathbb{R}^d\) and then apply \cite[Proposition 2.4]{brasco2017higher} to get
\begin{align*}
\int_{\Omega_z}|\nabla\varphi(y+z)-\nabla\varphi(y)|\,\dd y &=\int_{\Omega_z}|\nabla\widetilde\varphi(y+z)-\nabla\widetilde\varphi(y)|\,\dd y \leq\int_{\mathbb R^d}|\nabla\widetilde\varphi(y+z)-\nabla\widetilde\varphi(y)|\,\dd y\\
&\leq C|z|^\alpha \|\widetilde\varphi\|_{B^{1+\alpha}_{1,\infty}(\mathbb R^d)} \leq C|z|^\alpha\|\varphi\|_{B^{1+\alpha}_{1,\infty}(\Omega)}\leq C_0|z|^\alpha,
\end{align*}
where \(C_0\) depends only on \(d,\Omega,h,\alpha\). This proves the gradient translation estimate in \eqref{eq:conjugate-gradient-translation} for \(0<\alpha<1\).

To prove the estimate for $\alpha=1$, we note that \eqref{eq:integrated-second-difference} gives a uniform bound on $\|\Delta_z^2\varphi/|z|^2\|_{L^1(\Omega_{2z})}$. We claim that this implies $\nabla\varphi\in BV(\Omega;\mathbb R^d)$. Indeed, fix a unit vector $e\in\mathbb R^d$ and a test function $\eta\in C_c^\infty(\Omega)$. By uniform convergence of the smooth difference quotients, the set convergence $\chi_{\Omega_{2te}}\to\chi_\Omega$ in $L^1$, and a change of variables, we obtain
\begin{equation}\label{eq:bv_second_der}
\int_\Omega\varphi\,\partial_e^2\eta\,\dd x=\lim_{t\downarrow0}\int_{\Omega_{2te}}\varphi(x)\frac{\Delta_{-te}^2\eta(x)}{t^2}\,\dd x=\lim_{t\downarrow0}\int_{\Omega_{2te}}\frac{\Delta_{te}^2\varphi(x)}{t^2}\eta(x)\,\dd x.
\end{equation}

On the other hand, due to \eqref{eq:integrated-second-difference} and the compact support of \(\eta\), we have the estimate
\begin{equation}
\left|\int_{\Omega_{2te}}\frac{\Delta_{te}^2\varphi(x)}{t^2}\eta(x)\,\dd x\right|\leq C \|\eta\|_{L^\infty(\Omega)}.
\end{equation}
Combined with \eqref{eq:bv_second_der}, we have \(\partial^2_e \varphi\) is a finite signed Radon measure on \(\Omega\). Since \(\nabla \varphi\) is bounded in \(L^\infty\), this ensures that \(\nabla \varphi \in BV(\Omega;\mathbb R ^d)\). Applying again the standard $BV$ translation estimate \cite[Remark 3.25]{ambrosio2000functions}, as we did for \eqref{eq:symmetric-difference-bound}, gives the required result for \(\alpha=1\)
\[
\int_{\Omega_z}|\nabla\varphi(y+z)-\nabla\varphi(y)|\,\dd y\leq |z||D^2\varphi|(\Omega) \leq C_0 |z|.
\]

Now it remains to prove the \(H^s\) estimate. Observing that by the Lipschitz bounds, we have \(|\Delta_z^2 \varphi|\leq 2L_c |z|\), we may compute using \eqref{eq:integrated-second-difference}
\begin{equation}
\label{eq:L2-second-difference}
\int_{\Omega_{2z}}|\Delta_z^2\varphi(x)|^2\,\dd x \leq2L_c|z|\int_{\Omega_{2z}}|\Delta_z^2\varphi(x)|\,\dd x\leq C|z|^{2+\alpha}.
\end{equation}

Finally, using \eqref{eq:L2-second-difference} in \eqref{eq:BM-characterization} and passing to polar coordinates, we obtain
\begin{equation*}
\int_{\mathbb R^d}\int_{\Omega_{2z}}\frac{|\Delta_z^2\varphi(x)|^2}{|z|^{d+2s}}\,\dd x\,\dd z\leq C\int_{|z|\leq\operatorname{diam}(\Omega)/2}|z|^{2+\alpha-d-2s}\,\dd z\leq C\int_0^{\operatorname{diam}(\Omega)/2}r^{1+\alpha-2s}\,\dd r.
\end{equation*}
The last integral is finite precisely when $s<1+\alpha/2$. Together with \eqref{eq:uniform-L2-frac} and \eqref{eq:BM-characterization}, this gives the required estimate.
\end{proof}

\begin{remark}\label{rmk:alternative_sobolev_geometry}
The Sobolev regularity of the state and the Hilbert realization of the measure-valued first variation should be distinguished. The range $\;1\leq s<1+\frac{\alpha}{2}\;$ used throughout this work is dictated by the fractional Sobolev regularity of centered $c$-concave functions. In contrast, a general finite measure acts directly as a continuous functional on $H^s(\Omega)$ only when $s>d/2$ through the embedding $H^s(\Omega)\hookrightarrow C^0(\overline\Omega)$. These two requirements are not compatible for $d\geq3$. In general, we would like to have a continuity estimate of the form
\begin{equation*}
\bigl|\langle\sigma_{\varphi^c},\mathsf h\rangle\bigr|\leq C\|\mathsf h\|_{H^s(\Omega)} \qquad \text{ for every } \mathsf h \in C^\infty(\overline\Omega).
\end{equation*}
However, a Dirac mass shows that such an estimate cannot be expected when $s\leq d/2$. 

If we were to run our ascent algorithm with \(s>d/2\) for $d\geq 3$, this would require the admissible $c$-concave iterates to be in at least $H^{3/2}(\Omega)$, which would exclude transport maps like the Caffarelli counterexample \cite{caffarelli1992regularity}. The role of the mollifications is precisely to permit the variational construction to be carried out in every dimension. For every $s$ in the state-regularity range, the regularized functional
\begin{equation*}
\mathsf h\longmapsto\left\langle\sigma_{\varphi^c},\mathsf K_\delta \mathsf h\right\rangle_{\mathcal M(\overline\Omega)}
\end{equation*}
is continuous on $H^s(\Omega)$ and therefore has an $H^s$ Riesz representative. This provides the additional regularity of the ascent direction required in the discrete-to-continuum analysis.
\end{remark}

\subsection{Properties of Kantorovich's Functional}\label{sec: Kant functional}

We now record two properties of the Kantorovich functional $\mathscr E$ defined in \eqref{eq: DP} that will be used in the construction and analysis of the dual-ascent dynamics. Recall from \eqref{eq: equivalence centered dual} that
\begin{equation*}
\eqref{eq: KP}=\max_{\varphi\in\mathfrak X}\mathscr E(\varphi) :=\int_{\overline\Omega}\varphi(x)\,\dd\mu(x)+\int_{\overline\Omega}\varphi^c(y)\,\dd\nu(y),
\end{equation*}
and that the maximizers in $\mathfrak X$ are the centered optimal Kantorovich potentials.

The two properties of interest are the concavity of the Kantorovich functional $\mathscr E$ and its first-variation formula (see \cite[Theorem 1(i) and Lemma 3]{jacobs2020fast}, \cite[Lemma 2.4]{gangbo1994elementary} for the underlying differentiation argument in the Legendre-transform setting, and \cite{gangbo1995quelques}). For completeness, we provide a proof adapted to our setting and notation.

\begin{theorem}\label{thm: grad flow}
The following statements hold.
\begin{enumerate}[label=(\roman*)]
\item\label{E concave} The functional $\mathscr E:C^0(\overline\Omega)\to\mathbb R$ is concave.
\item\label{first var} 
Let $\varphi$ be $c$-concave. Then, for every $\mathsf h\in C^0(\overline\Omega)$, the two-sided directional derivative
\begin{equation*}
\delta\mathscr E(\varphi;\mathsf h):=\lim_{\varepsilon\to0}\frac{\mathscr E(\varphi+\varepsilon\mathsf h)-\mathscr E(\varphi)}{\varepsilon}
\end{equation*}
exists and is given by
\begin{equation}\label{eq:first var}
\delta\mathscr E(\varphi;\mathsf h)=\int_{\overline\Omega}\mathsf h\,\dd\mu-\int_{\overline\Omega}\mathsf h\bigl(\mathsf T_{\varphi^c}(y)\bigr)\,\dd\nu(y)=\int_{\overline\Omega}\mathsf h\,\dd\bigl(\mu-\mathsf T_{\varphi^c}\sharp\nu\bigr).
\end{equation}
\end{enumerate}
\end{theorem}

\begin{proof}
We prove the two statements separately.

To prove \ref{E concave}, let $\varphi_1,\varphi_2\in C^0(\overline\Omega)$, $t\in[0,1]$, and set $\varphi_t:=t\varphi_1+(1-t)\varphi_2$. For every $y\in\overline\Omega$,
\begin{align*}
\varphi_t^c(y)&=\inf_{x\in\overline\Omega}\{c(x,y)-t\varphi_1(x)-(1-t)\varphi_2(x)\}\\
&=\inf_{x\in\overline\Omega}\{t[c(x,y)-\varphi_1(x)]+(1-t)[c(x,y)-\varphi_2(x)]\}\\
&\geq t\varphi_1^c(y)+(1-t)\varphi_2^c(y).
\end{align*}
Plugging this into the energy gives
\begin{equation*}
\mathscr E(\varphi_t)\geq t\mathscr E(\varphi_1)+(1-t)\mathscr E(\varphi_2),
\end{equation*}
which proves concavity.

We next prove \ref{first var}. For $\varepsilon\neq0$,
\begin{equation*}
\frac{\mathscr E(\varphi+\varepsilon\mathsf h)-\mathscr E(\varphi)}{\varepsilon}=\int_{\overline\Omega}\mathsf h\,\dd\mu+\int_{\overline\Omega}\frac{(\varphi+\varepsilon\mathsf h)^c(y)-\varphi^c(y)}{\varepsilon}\,\dd\nu(y).
\end{equation*}
By Lemma \ref{lem: diff 1}, for a.e. $y\in\Omega$,
\begin{equation*}
\lim_{\varepsilon\to0}\frac{(\varphi+\varepsilon\mathsf h)^c(y)-\varphi^c(y)}{\varepsilon}=-\mathsf h\bigl(\mathsf T_{\varphi^c}(y)\bigr).
\end{equation*}
Since $\nu\ll\mathcal L^d$, the same convergence holds for $\nu$-a.e. $y$. Stability of the $c$-transform \eqref{eq: nice bound 2} also gives
\begin{equation*}
\left|\frac{(\varphi+\varepsilon\mathsf h)^c(y)-\varphi^c(y)}{\varepsilon}\right|\leq\|\mathsf h\|_{C^0(\overline\Omega)}\qquad\forall\,\varepsilon\neq0,\quad\forall\,y\in\overline\Omega.
\end{equation*}
This allows us to apply the dominated convergence theorem to yield
\begin{equation*}
\delta\mathscr E(\varphi;\mathsf h)=\int_{\overline\Omega}\mathsf h\,\dd\mu-\int_{\overline\Omega}\mathsf h\bigl(\mathsf T_{\varphi^c}(y)\bigr)\,\dd\nu(y).
\end{equation*}
By the definition of pushforward measure, this is   \eqref{eq:first var}.
\end{proof}

\begin{corollary}[Critical points]\label{cor: critical iff optimal}
Let $\varphi\in\mathfrak X$. Then the following are equivalent:
\begin{equation*}
\delta\mathscr E(\varphi;\mathsf h)=0\quad\forall\,\mathsf h\in C^0(\overline\Omega),\qquad \mathsf T_{\varphi^c}\sharp\nu=\mu,\qquad \varphi\text{ is a maximizer of }\mathscr E\text{ on }\mathfrak X.
\end{equation*}
For every such $\varphi$, one also has $\mathsf T_\varphi\sharp\mu=\nu$.
\end{corollary}

\begin{proof}
By Theorem \ref{thm: c conc prop}\,\ref{item 2} and the absolute continuity of $\mu$ and $\nu$, the contact maps $\mathsf T_\varphi$ and $\mathsf T_{\varphi^c}$ are uniquely defined $\mu$-a.e.\ and $\nu$-a.e., respectively. Hence the pushforwards $\mathsf T_{\varphi^c}\sharp\nu$ and $\mathsf T_\varphi\sharp\mu$ are well-defined.

By Theorem \ref{thm: grad flow}\,\ref{first var}, we have
\begin{equation*}
\delta\mathscr E(\varphi;\mathsf h)=\int_{\overline\Omega}\mathsf h\,\dd\bigl(\mu-\mathsf T_{\varphi^c}\sharp\nu\bigr).
\end{equation*}
So the first variation vanishes for every $\mathsf h\in C^0(\overline\Omega)$ if and only if $\mathsf T_{\varphi^c}\sharp\nu=\mu$.

If the first variation vanishes, concavity of $\mathscr E$ implies that $\varphi$ is a global maximizer of $\mathscr E$ on $C^0(\overline\Omega)$. In particular, it will be a maximizer on $\mathfrak X$.

Conversely, let $\varphi\in\mathfrak X$ be a maximizer of $\mathscr E$ on $\mathfrak X$. By \eqref{eq: equivalence centered dual}, $\varphi$ also maximizes the Kantorovich dual problem \eqref{eq: DP}, and is therefore an optimal Kantorovich potential. 
Since for every $f\in C^0(\overline\Omega)$ the pair $(f,f^c)$ is dual admissible, one has $\mathscr E(f)\leq\mathscr E(\varphi)$. Thus, for every $\mathsf h\in C^0(\overline\Omega)$, the function $\varepsilon\mapsto\mathscr E(\varphi+\varepsilon\mathsf h)$ has a maximum at $\varepsilon=0$. Its two-sided derivative exists by Theorem \ref{thm: grad flow}\,\ref{first var}, and we conclude $\delta\mathscr E(\varphi;\mathsf h)=0$. Finally, since $\varphi$ is an optimal Kantorovich potential and $\mu\ll\mathcal L^d$, the optimal-map characterization (Theorem \ref{thm: plan - map}) yields $\mathsf T_\varphi\sharp\mu=\nu$.
\end{proof}

Corollary \ref{cor: critical iff optimal} identifies the states for which the associated contact maps are optimal transport maps. For an optimal Kantorovich potential $\varphi$, the pushforward identities $\mathsf T_\varphi\sharp\mu=\nu$ and $\mathsf T_{\varphi^c}\sharp\nu=\mu$, together with the absolute continuity of $\mu$ and $\nu$, ensure that both compositions are well-defined almost everywhere with respect to the corresponding measures. Hence Theorem \ref{thm: c conc prop}\,\ref{item 3} yields
\[
\mathsf T_{\varphi^c}\circ\mathsf T_\varphi=\operatorname{Id}\qquad\mu\text{-a.e.},\qquad \mathsf T_\varphi\circ\mathsf T_{\varphi^c}=\operatorname{Id}\qquad\nu\text{-a.e.}
\]
Thus, at optimality, the associated contact maps are almost-everywhere inverses of one another.

\section{Discrete-to-continuum Analysis of the Dual-Ascent Dynamics}
\label{sec:main}

In this section, we study the discrete-to-continuum limit of the iterative scheme underlying the dual-ascent dynamics. The analysis is abstract with respect to the choice of the ascent operator $\mathbf G_\delta$: we assume only the boundedness and continuity properties stated below and postpone its optimal-transport specific construction to \S \ref{sec: comp OT}. 

Fix $0<\delta\leq\delta_0$ and $1\leq s<1+\alpha/2$. Recall from \eqref{set Kant potential} the state space
\begin{equation}\label{set Kant potential 2}
\mathfrak X:=\left\{\varphi\in H^s(\Omega)\cap C^0(\overline\Omega):\ \varphi=\varphi^{cc}\ \text{on }\overline\Omega,\quad \frac1{|\Omega|}\int_\Omega\varphi\,\dd x=0\right\}.
\end{equation}
Thus $\mathfrak X$ consists of centered $c$-concave states endowed with the $H^s$ regularity used in the regularized variational formulation.

The discrete-to-continuum analysis is developed for general update operators $\mathbf G_\delta$ satisfying the following structural assumptions, which will be invoked as needed in the subsequent results.
\newpage
\begin{assumption}\label{ass:prop_G}
Properties of the update operator are as follows.
\begin{enumerate}[label=\normalfont (G\arabic*),ref=\normalfont (G\arabic*)]
\item\label{ass:prop_G1} \emph{Well-definedness.} The operator $\mathbf G_\delta$ maps $\mathfrak X$ into $C^0(\overline\Omega)$:
\[
\mathbf G_\delta:\mathfrak X\longrightarrow C^0(\overline\Omega).
\]
\item\label{ass:prop_G2} \emph{Uniform boundedness.} There exists a constant $C_\delta>0$ such that
\[
\sup_{\varphi\in\mathfrak X}\|\mathbf G_\delta[\varphi]\|_{C^0(\overline\Omega)}\leq C_\delta.
\]
\item\label{ass:prop_G3} \emph{Continuity.} If $(f_k)_k\subset\mathfrak X$, $f\in\mathfrak X$, and $f_k\to f$ in $C^0(\overline\Omega)$, then
\[
\mathbf G_\delta[f_k]\longrightarrow\mathbf G_\delta[f]\qquad\text{in }C^0(\overline\Omega).
\]
\end{enumerate}
\end{assumption}

Assumptions \ref{ass:prop_G1}--\ref{ass:prop_G2} suffice to establish the uniform estimates and compactness of the time interpolants, while Assumption \ref{ass:prop_G3} is additionally invoked to identify the limiting evolution equations.

\begin{definition}[Centered $c$-transform]\label{def: centered c transform}
For $f\in L^\infty(\overline\Omega)$, define
\begin{equation*}
\mathscr C (f):=f-\fint_\Omega f(x)\,\dd x, \quad \text{ where } \quad \fint_\Omega f(x)\,\dd x:=\frac1{|\Omega|}\int_\Omega f(x)\,\dd x, 
\end{equation*}
Note that we have the estimate
\begin{equation}\label{eq: centering_estimate}
    \|\mathscr C(f)\|_{L^\infty(\overline\Omega)}\leq 2 \|f\|_{L^\infty(\overline\Omega)}
\end{equation}
\end{definition}

\begin{lemma}\label{lem: centered c involution}
If $\varphi\in\mathfrak X$, then $\mathscr C(\varphi^c)\in\mathfrak X$.
Moreover, if $\psi=\mathscr C(\varphi^c)$, then $\varphi=\mathscr C(\psi^c)$.
\end{lemma}

\begin{proof}
Set $a:=\fint_\Omega\varphi^c(x)\,\dd x$ and define $\mathcal{N}(f) := \mathscr C(f^c)$ for every $f\in C^{0}(\overline{\Omega})$. Then $\mathcal N(\varphi)=\varphi^c-a$. Since $\varphi^c$ is $c$-concave, Theorem \ref{thm: c conc prop} implies $\varphi^c\in C^{0,1}(\overline\Omega)$, and subtraction of a constant preserves both properties. Applying Proposition \ref{prop:c-concave-frac_sobolev} yields $\mathcal N(\varphi)\in H^s(\Omega)$, so $\mathcal N(\varphi) = \mathscr C(\varphi^c)\in\mathfrak X$.

Since $\varphi^{cc}=\varphi$, we have $(\mathcal N(\varphi))^c=(\varphi^c-a)^c=\varphi^{cc}+a=\varphi+a$. Using the zero-mean normalization of $\varphi$, we get $\mathcal N(\mathcal N(\varphi)) = \mathscr C(\mathcal N(\varphi)^c) =\mathscr C(\varphi+a)=\varphi$. So if $\psi=\mathcal N(\varphi)$, then $\varphi=\mathcal N(\psi)=\mathscr C(\psi^c)$.
\end{proof}

In addition to $\Phi_n$ introduced in Algorithm \ref{alg G}, we define $\Psi_n := \mathscr C(\Phi_n^c)$, that is
\begin{equation*}
\Psi_n =\Phi_n^c-\fint_\Omega\Phi_n^c(x)\,\dd x.
\end{equation*}

We now introduce the abstract iterative scheme whose continuum limit will be analyzed below.

\begin{algorithm}[H]
\textbf{Input:} Time step $\tau>0$ and initial potential $\Phi_0\in\mathfrak X$.

\textbf{For} $n=0,1,2,\ldots$, perform the following steps:
\[
\begin{aligned}
\Phi_{n+\frac12}&:=\bigl(\Phi_n+\tau\,\mathbf G_\delta[\Phi_n]\bigr)^{cc}, &&\text{(Update and restoration)}\\[5pt]
\Phi_{n+1}&:=\Phi_{n+\frac12}-\fint_\Omega\Phi_{n+\frac12}\,\dd x, &&\text{(Centering)}
\end{aligned}
\]
\caption{Abstract iterative scheme with $c$-concavity restoration.}
\label{alg G}
\end{algorithm}

\subsection{Strategy and Proof Outline}\label{sec:strategy}

Our analysis relies on four time interpolants that ultimately have comparable limits. For an arbitrary time horizon $T>0$, initial condition $\Phi_0 \in \mathfrak{X}$, and time step $\tau>0$, let $\Phi_n$ be generated by the discrete scheme in Algorithm \ref{alg G}. For $t\in[n\tau,(n+1)\tau)$, where $n=\lfloor t/\tau\rfloor$, we consider the four interpolants summarized in Table \ref{table interp}. Since $\Phi_n,\Psi_n\in\mathfrak X$, all interpolants have zero spatial mean for every $t\in[0, T]$.

\begin{table}[H]
\centering
\renewcommand{\arraystretch}{1.5}
\begin{tabularx}{\textwidth}{@{}p{0.42\textwidth}p{0.28\textwidth}X@{}}
\toprule
\textbf{Interpolating functions} & \textbf{Properties} & \textbf{Limit/topology} \\
\midrule

$\displaystyle \varphi_\tau(t)=\Phi_n+\frac{t-n\tau}{\tau}(\Phi_{n+1}-\Phi_n)$
& Continuous in $t$\newline Not necessarily $c$-concave
& $\overline\varphi$ in $C^0([0,T]\times\overline\Omega)$ \\

\addlinespace[6pt]

$\widehat\varphi_\tau(t)=\Phi_n$
& Discontinuous in $t$\newline $c$-concave for every $t$
& $\overline\varphi$ in $L^\infty([0,T];C^0(\overline\Omega))$ \\

\addlinespace[6pt]

$\displaystyle \psi_\tau(t)=\Psi_n+\frac{t-n\tau}{\tau}(\Psi_{n+1}-\Psi_n)$
& Continuous in $t$\newline Not necessarily $c$-concave
& $\overline\psi=\mathscr C(\overline\varphi^c)$ \newline in $C^0([0,T]\times\overline\Omega)$ \\

\addlinespace[6pt]

$\widehat\psi_\tau(t)=\Psi_n$
& Discontinuous in $t$\newline $c$-concave for every $t$
& $\overline\psi$ in $L^\infty([0,T];C^0(\overline\Omega))$ \\

\bottomrule
\end{tabularx}
\caption{Interpolating functions used in Theorem \ref{thm: continuum limit dynamics - main}. The iterates $\Phi_n$ are generated by Algorithm \ref{alg G}, and $\Psi_n=\mathscr C(\Phi_n^c)$.}
\label{table interp}
\end{table}

We will show that the piecewise-linear and piecewise-constant interpolants $\varphi_\tau$ and $\widehat\varphi_\tau$ converge to the same limit $\overline\varphi$, while the corresponding centered $c$-transformed interpolants $\psi_\tau$ and $\widehat\psi_\tau$ converge to $\overline\psi=\mathscr C(\overline\varphi^c)$, where the $c$-transform is taken in the spatial variable
\[
\overline\varphi^c(t,y):=(\overline\varphi(t))^c(y).
\]

The key result here is that the limiting functions $\overline\varphi$ and $\overline \psi$ end up in our admissible set $\mathfrak{X}$, and their continuum dynamics will play a key role in the convergence analysis.

For later use, we recall the contact sets associated with a $c$-concave function
\begin{equation*}
\Pi_\varphi(x):=\argmin_{y\in\overline\Omega}\left\{c(x,y)-\varphi^c(y)\right\} \qquad \text{ for } \varphi\in\mathfrak X \text{ and } x\in \overline{\Omega}.
\end{equation*}
If $y\in\Pi_\varphi(x)$, define the corresponding reverse contact fiber by
\begin{equation}\label{eq: reverse contact fiber general}
\mathcal A_\varphi(x;y):=\argmin_{z\in\overline\Omega}\left\{c(z,y)-\varphi(z)\right\}.
\end{equation}
By the reciprocity of the contact relation established in Theorem \ref{thm: c conc prop}, every $y\in\Pi_\varphi(x)$ satisfies $x\in\mathcal A_\varphi(x;y)$. Indeed, if $y\in\Pi_\varphi(x)$, then $\varphi(x)+\varphi^c(y)=c(x,y)$, and Theorem \ref{thm: c conc prop}\,\ref{item 3} implies
\begin{equation*}
x\in\argmin_{z\in\overline\Omega}\{c(z,y)-\varphi(z)\}=\mathcal A_\varphi(x;y).
\end{equation*}
Whenever $\Pi_\varphi(x)=\{\mathsf T_\varphi(x)\}$ is a singleton, we use the abbreviated notation
\begin{equation}\label{eq: reverse contact fiber}
\mathcal A_\varphi(x):=\mathcal A_\varphi\bigl(x;\mathsf T_\varphi(x)\bigr).
\end{equation}
The reverse contact fiber need not reduce to $\{x\}$.

The goal in the remainder of this section is to prove the following. 

\begin{theorem}[Continuum limit of the interpolated dynamics]\label{thm: continuum limit dynamics - main}
Let $(\varphi_\tau)_{\tau>0},(\psi_\tau)_{\tau>0},(\widehat\varphi_\tau)_{\tau>0},(\widehat\psi_\tau)_{\tau>0}$ be the interpolants defined in Table \ref{table interp}. Assume \ref{ass:prop_G1}--\ref{ass:prop_G3} for the operator $\mathbf G_\delta$. Then there exist a subsequence $\tau_k\downarrow0$, functions $\overline\varphi,\overline\psi\in C^{0,1}([0,\infty)\times\overline\Omega)$, and a function $\mathsf R_\delta\in L^\infty([0,\infty)\times\Omega)$ such that the following properties hold.

\begin{enumerate}[label=\textbullet]

\item\label{item: main convergence} For every $T>0$,
\begin{equation*}
\varphi_{\tau_k}\longrightarrow\overline\varphi,\qquad \psi_{\tau_k}\longrightarrow\overline\psi\qquad\text{in }C^0([0,T]\times\overline\Omega),
\end{equation*}
while
\begin{equation*}
\widehat\varphi_{\tau_k}\longrightarrow\overline\varphi,\qquad \widehat\psi_{\tau_k}\longrightarrow\overline\psi\qquad\text{in }L^\infty([0,T];C^0(\overline\Omega)).
\end{equation*}
Moreover, $\overline\varphi(t),\overline\psi(t)\in\mathfrak X$ for every $t\geq0$, and $\overline\psi(t)=\mathscr C(\overline\varphi^c(t))$ and $\overline\varphi(t)=\mathscr C(\overline\psi^c(t))$.

\medskip
\medskip
\item\label{item: main generalized phi dynamics} The restoration defect satisfies $\;0\leq \mathsf R_\delta(t,x)\leq2C_\delta\,$ 
for a.e. $(t,x)\in(0,\infty)\times\Omega$, and
\begin{equation*}
\partial_t\overline\varphi(t) = \mathscr C\left(\mathbf G_\delta[\overline\varphi(t)]+\mathsf R_\delta(t)\right)
\end{equation*}
for a.e. $(t,x)\in(0,\infty)\times\Omega$. The function $\mathsf R_\delta$ may depend on the chosen subsequence.

\medskip
\item\label{item: main general psi dynamics} For every $1\leq p<\infty$, $\overline\psi\in C^1([0,\infty);L^p(\Omega))$ 
 and its time derivative satisfies
\begin{equation}\label{eq: main centered psi operator}
\partial_t\overline\psi(t)=-\mathscr C\left(\mathbf G_\delta[\mathscr C(\overline\psi^c(t))]\circ\mathsf T_{\overline\psi(t)}\right)\qquad\text{in }L^p(\Omega),\quad\forall\,t>0.
\end{equation}
The same identity holds at $t=0$ with the one-sided right derivative.
\end{enumerate}
\end{theorem}

The proof of Theorem \ref{thm: continuum limit dynamics - main} proceeds in several steps. We first establish compactness of the time interpolants and identify their continuum limits. We then derive the limiting evolution equations, accounting for the possible first-order contribution of the double $c$-transform through a restoration defect. Finally, we discuss the interpretation of this defect as a constraint reaction enforcing $c$-concavity, establish a sufficient condition for its vanishing in the quadratic-cost setting, and provide an example demonstrating that it cannot generally be omitted from the continuum dynamics.

\subsection{Construction of the Interpolant Limits}\label{sec: dyn}

We establish the compactness of the time interpolants as $\tau\to0$.

\begin{lemma}[Invariance of the state space]\label{lem: invariance X}
Assume \ref{ass:prop_G1} and let $\Phi_0\in\mathfrak X$. Then every iterate $\Phi_n$ generated by Algorithm \ref{alg G} belongs to $\mathfrak X$.
\end{lemma}

\begin{proof}
Assume $\Phi_n\in\mathfrak X$. Since $\mathbf G_\delta[\Phi_n]\in C^0(\overline\Omega)$, the function $\Phi_n+\tau\mathbf G_\delta[\Phi_n]$ is continuous, and therefore
\begin{equation*}
\Phi_{n+\frac12}:=\bigl(\Phi_n+\tau\mathbf G_\delta[\Phi_n]\bigr)^{cc}
\end{equation*}
is $c$-concave. Subtraction of a constant preserves $c$-concavity, so $\Phi_{n+1}$ is $c$-concave and has mean zero.
Proposition \ref{prop:c-concave-frac_sobolev} then gives $\Phi_{n+1}\in H^s(\Omega)$, while $c$-concavity gives continuity on $\overline\Omega$ (item \ref{item 1} Theorem \ref{thm: c conc prop}). Hence $\Phi_{n+1}\in\mathfrak X$, and the conclusion follows by induction.
\end{proof}

For $\tau>0$, define the piecewise-linear interpolation $\varphi_\tau:[0,\infty)\to C^0(\overline\Omega)$ by
\begin{equation}\label{eq: interpo}
\varphi_\tau(t):=\Phi_n+\frac{t-n\tau}{\tau}\bigl(\Phi_{n+1}-\Phi_n\bigr)\qquad\text{for }t\in[n\tau,(n+1)\tau).
\end{equation}

\begin{proposition}\label{prop: interp 1}
Assume \ref{ass:prop_G1}--\ref{ass:prop_G2}. The family $(\varphi_\tau)_{\tau>0}$ satisfies the uniform estimates
\begin{equation}\label{eq:uniform-estimate-phi}
    \|\varphi_\tau(t)\|_{C^0(\overline\Omega)}\leq L_c\operatorname{diam}(\Omega) \qquad \text{ and } \qquad |\varphi_\tau(t,x)-\varphi_\tau(s,y)|\leq2C_\delta|t-s|+L_c|x-y|
\end{equation}
for every $\tau>0$, $s,t\geq0$ and $x,y\in\overline\Omega$. Furthermore, for every $T>0$, there exists a subsequence $\tau_k\downarrow0$ and a function $\overline\varphi\in C^{0,1}([0,T]\times\overline\Omega)$ such that
\[
\varphi_{\tau_k}\longrightarrow\overline\varphi\qquad\text{in }C^0([0,T]\times\overline\Omega),
\]
and the limiting function satisfies
\begin{equation}\label{eq: limit Lip estimate}
\|\overline \varphi(t)\|_{C^0(\overline\Omega)}\leq L_c\operatorname{diam}(\Omega) \qquad \text{ and } \qquad
|\overline\varphi(t,x)-\overline\varphi(s,y)|\leq2C_\delta|t-s|+L_c|x-y|
\end{equation}
for every $s,t\in[0,T]$ and $x,y\in\overline\Omega$.
\end{proposition}

\begin{proof}
We first establish the temporal Lipschitz estimate. Since $\Phi_{n+1}=\mathscr C(\Phi_{n+\frac12})$ and $\Phi_n=\mathscr C(\Phi_n)$, the linearity and boundedness of the centering operator give
\begin{equation}\label{eq:removing_mean}
\|\Phi_{n+1}-\Phi_n\|_{C^0(\overline\Omega)}=\|\mathscr C(\Phi_{n+\frac12}-\Phi_n)\|_{C^0(\overline\Omega)}\leq2\|\Phi_{n+\frac12}-\Phi_n\|_{C^0(\overline\Omega)}.
\end{equation}
Moreover, since $\Phi_n=\Phi_n^{cc}$, the nonexpansiveness of the double $c$-transform (Proposition \ref{prop: stability}) and Assumption \ref{ass:prop_G2} yield
\[
\begin{aligned}
\|\Phi_{n+\frac12}-\Phi_n\|_{C^0(\overline\Omega)}
&=\|(\Phi_n+\tau\mathbf G_\delta[\Phi_n])^{cc}-\Phi_n^{cc}\|_{C^0(\overline\Omega)}\;\leq\tau\|\mathbf G_\delta[\Phi_n]\|_{C^0(\overline\Omega)}\leq C_\delta\tau.
\end{aligned}
\]
Combining this estimate with \eqref{eq:removing_mean}, we obtain
\[
\|\Phi_{n+1}-\Phi_n\|_{C^0(\overline\Omega)}\leq2C_\delta\tau.
\]
Hence, by the definition \eqref{eq: interpo} of the piecewise-linear interpolant,
\begin{equation}\label{eq: bound phi dot}
\|\dot\varphi_\tau(t)\|_{C^0(\overline\Omega)}=\frac1\tau\|\Phi_{n+1}-\Phi_n\|_{C^0(\overline\Omega)}\leq2C_\delta
\end{equation}
for a.e.\ $t\geq0$. Integrating in time gives
\begin{equation}\label{eq:Lip_time}
\|\varphi_\tau(t)-\varphi_\tau(s)\|_{C^0(\overline\Omega)}\leq2C_\delta|t-s|\qquad\forall\,s,t\geq0.
\end{equation}

We next establish the spatial Lipschitz estimate. By Theorem \ref{thm: c conc prop}\,\ref{item 1}, every iterate $\Phi_n$ is $L_c$-Lipschitz. Since $\varphi_\tau(t)$ is a convex combination of two consecutive iterates, it inherits the same Lipschitz bound
\begin{equation}\label{eq:Lip_space}
|\varphi_\tau(t,x)-\varphi_\tau(t,y)|\leq L_c|x-y|\qquad\forall\,t\geq0,\ x,y\in\overline\Omega.
\end{equation}
Combining \eqref{eq:Lip_time} and \eqref{eq:Lip_space} yields the Lipschitz estimate in \eqref{eq:uniform-estimate-phi}.

Since every iterate has zero spatial mean, so does $\varphi_\tau(t)$ for every $t\geq0$. Using \eqref{eq:Lip_space}, we obtain
\[
\begin{aligned}
|\varphi_\tau(t,x)|
&=\left|\frac1{|\Omega|}\int_\Omega\bigl(\varphi_\tau(t,x)-\varphi_\tau(t,y)\bigr)\,\dd y\right|\;\leq\frac{L_c}{|\Omega|}\int_\Omega|x-y|\,\dd y\;\leq L_c\operatorname{diam}(\Omega)
\end{aligned}
\]
for every $t\geq0$ and $x\in\overline\Omega$. Taking the supremum over $x\in\overline\Omega$ gives the first estimate in \eqref{eq:uniform-estimate-phi}.

By \eqref{eq:uniform-estimate-phi}, the family $(\varphi_\tau)_{\tau>0}$ is uniformly bounded and equicontinuous on $[0,T]\times\overline\Omega$. The Arzel\`a--Ascoli theorem therefore yields a subsequence $\tau_k\downarrow0$ along which $\varphi_{\tau_k}$ converges uniformly to some $\overline\varphi$. Finally, passing to the limit in \eqref{eq:uniform-estimate-phi} 
gives \eqref{eq: limit Lip estimate}.
\end{proof}

Now we define the piecewise-constant interpolant 
\begin{equation}\label{eq: phi hat}
\widehat\varphi_\tau(t):=\Phi_n\qquad\text{for }t\in[n\tau,(n+1)\tau).
\end{equation}
We emphasize that $\widehat\varphi_\tau(t)\in\mathfrak X$ for every $t\geq0$. In particular, unlike the piecewise-linear interpolant $\varphi_\tau$, the piecewise-constant interpolant preserves $c$-concavity at every time. We next show that both interpolants converge to the same continuum limit.
\begin{proposition}\label{prop: piecewise interp 1}
Under the assumptions of Proposition \ref{prop: interp 1}, for every $T>0$ and along every subsequence for which $\varphi_{\tau_k}\to\overline\varphi$ uniformly on $[0,T]\times\overline\Omega$, we have
\[
\widehat\varphi_{\tau_k}\longrightarrow\overline\varphi\qquad\text{uniformly on }[0,T]\times\overline\Omega.
\]
\end{proposition}

\begin{proof}
For $t\in[n\tau,(n+1)\tau)$, the definitions of the interpolants in \eqref{eq: interpo} and \eqref{eq: phi hat}, together with the Lipschitz estimate \eqref{eq: limit Lip estimate}, give
\[
\begin{aligned}
\|\varphi_{\tau_k}(t)-\widehat\varphi_{\tau_k}(t)\|_{C^0(\overline\Omega)}
&=\|\varphi_{\tau_k}(t)-\varphi_{\tau_k}(n{\tau_k})\|_{C^0(\overline\Omega)}\;\leq2C_\delta(t-n{\tau_k})\leq2C_\delta{\tau_k}.
\end{aligned}
\]
For any $T>0$, taking the supremum over $t\in [0,T]$ yields
\[
\begin{aligned}
\sup_{t\in[0,T]}\|\widehat\varphi_{\tau_k}(t)-\overline\varphi(t)\|_{C^0(\overline\Omega)}
&\leq2C_\delta{\tau_k}+\|\varphi_{\tau_k}-\overline\varphi\|_{C^0([0,T]\times\overline\Omega)}\;\longrightarrow0,
\end{aligned}
\]
which proves the asserted uniform convergence.
\end{proof}

We next establish the corresponding estimates and convergence properties for the interpolants associated with the centered $c$-transformed iterates $\Psi_n=\mathscr C(\Phi_n^c)\in\mathfrak X$. Define the interpolants, for $t\in[n\tau,(n+1)\tau)$,
\begin{equation}\label{eq: hat psi and psi tau}
    \widehat\psi_\tau(t):=\Psi_n=\mathscr C(\Phi_n^c)=\mathscr C(\widehat\varphi_\tau^c(t)), \qquad \text{ and } \qquad \psi_\tau(t):=\Psi_n+\frac{t-n\tau}{\tau}(\Psi_{n+1}-\Psi_n).
\end{equation}

\begin{proposition}\label{prop: piecewise interp 2}
Under the assumptions of Proposition \ref{prop: interp 1}, 
the family $(\psi_\tau)_{\tau>0}$ satisfies the uniform estimates
\begin{equation}\label{eq:uniform-estimate-psi}
    \|\psi_\tau(t)\|_{C^0(\overline\Omega)}\leq L_c\operatorname{diam}(\Omega) \qquad \text{ and } \qquad |\psi_\tau(t,y)-\psi_\tau(s,y')|\leq2C_\delta|t-s|+L_c|y-y'|
\end{equation}
for every $\tau>0$, $s,t\geq0$ and $y,y'\in\overline\Omega$. 
Furthermore, for every $T>0$ and along every subsequence $\tau_k\to0$ for which $\varphi_{\tau_k}\to\overline\varphi$ uniformly on $[0,T]\times\overline\Omega$, we have
\[
\widehat\psi_{\tau_k}\longrightarrow\overline\psi,\qquad\psi_{\tau_k}\longrightarrow\overline\psi\qquad\text{uniformly on }[0,T]\times\overline\Omega,
\]
where $\overline\psi(t):=\mathscr C(\overline\varphi^c(t))$. Finally, $\overline\varphi(t),\overline\psi(t)\in\mathfrak X$ for every $t\in[0,T]$. We also have the estimates
\begin{equation}\label{eq: limit ctransform Lip}
\|\overline\psi(t)\|_{C^0(\overline\Omega)}\leq L_c\operatorname{diam}(\Omega) \qquad \text{ and } \qquad 
|\overline\psi(t,y)-\overline\psi(s,y')|\leq2C_\delta|t-s|+L_c|y-y'|
\end{equation}
for every $s,t\in[0,T]$ and $y,y'\in\overline\Omega$.
\end{proposition}

\begin{proof}
We first establish the temporal Lipschitz estimate for $\psi_\tau$. For $t\in[n\tau,(n+1)\tau)$, set
\[
G_\tau(t):=\mathbf G_\delta[\Phi_n],\qquad Q_\tau(t,y):=\frac{(\Phi_n+\tau G_\tau(t))^c(y)-\Phi_n^c(y)}{\tau}.
\]
Using Algorithm \ref{alg G}, the identities $(f-a)^c=f^c+a$ for constants $a\in\mathbb R$ and $f^{ccc}=f^c$, together with the invariance of $\mathscr C$ under addition of constants, we obtain
\[
\Psi_{n+1}=\mathscr C(\Phi_{n+1}^c)=\mathscr C(\Phi_{n+\frac12}^c)=\mathscr C\bigl((\Phi_n+\tau G_\tau(t))^c\bigr).
\]
Subtracting $\Psi_n=\mathscr C(\Phi_n^c)$ and dividing by $\tau$, we deduce from the second equation in \eqref{eq: hat psi and psi tau} 
and the linearity of $\mathscr C$ that
\begin{equation}\label{eq: discrete psi dynamics exact}
\dot\psi_\tau(t,y)=\frac{\Psi_{n+1}(y)-\Psi_n(y)}{\tau}=\mathscr C(Q_\tau(t))(y)=Q_\tau(t,y)-\fint_\Omega Q_\tau(t,z)\,\dd z
\end{equation}
for a.e.\ $t>0$ and every $y\in\overline\Omega$. By Proposition \ref{prop: stability} and Assumption \ref{ass:prop_G2}, we have
\begin{equation}\label{eq: Q tau bound}
\|Q_\tau(t)\|_{C^0(\overline\Omega)}\leq\|G_\tau(t)\|_{C^0(\overline\Omega)}\leq C_\delta\qquad\forall\,t\geq0.
\end{equation}
Combining \eqref{eq: discrete psi dynamics exact} and \eqref{eq: Q tau bound} with the boundedness of $\mathscr C$, we obtain
\begin{equation*}
\|\dot\psi_\tau(t)\|_{C^0(\overline\Omega)}\leq2C_\delta
\end{equation*}
for a.e.\ $t>0$. Integrating in time gives
\[
\|\psi_\tau(t)-\psi_\tau(s)\|_{C^0(\overline\Omega)}\leq2C_\delta|t-s|\qquad\forall\,s,t\geq0.
\]

We next establish the spatial Lipschitz estimate. Since $\Psi_n\in\mathfrak X$ for every $n\geq0$, each $\Psi_n$ is $L_c$-Lipschitz by Theorem \ref{thm: c conc prop}\,\ref{item 1}. Since $\psi_\tau(t)$ is a convex combination of two consecutive iterates, it inherits the same spatial Lipschitz bound
\[
|\psi_\tau(t,y)-\psi_\tau(t,y')|\leq L_c|y-y'|\qquad\forall\,t\geq0,\ y,y'\in\overline\Omega.
\]
Combining the temporal and spatial Lipschitz estimates yields the second estimate in \eqref{eq:uniform-estimate-psi}. 
Moreover, since every $\Psi_n$ has zero spatial mean, so does $\psi_\tau(t)$ for every $t\geq0$. Arguing as in the proof of Proposition \ref{prop: interp 1}, we obtain
\[
|\psi_\tau(t,y)|=\left|\fint_\Omega\bigl(\psi_\tau(t,y)-\psi_\tau(t,z)\bigr)\,\dd z\right|\leq L_c\operatorname{diam}(\Omega),
\]
which proves the first estimate in \eqref{eq:uniform-estimate-psi}. 

It remains to establish the convergence of the transformed interpolants and the admissibility of the limiting functions. Fix $T>0$ and consider a subsequence $\tau_k\to0$ along which $\varphi_{\tau_k}\to\overline\varphi$ uniformly on $[0,T]\times\overline\Omega$. By Proposition \ref{prop: piecewise interp 1}, we also have $\widehat\varphi_{\tau_k}\to\overline\varphi$ uniformly on $[0,T]\times\overline\Omega$. Since $\widehat\varphi_{\tau_k}(t)\in\mathfrak X$, in particular $\widehat\varphi_{\tau_k}(t)=\widehat\varphi_\tau(t)^{cc}$, the nonexpansiveness of the double $c$-transform (Proposition \ref{prop: stability}) gives
\[
\begin{aligned}
\|\overline\varphi^{cc}(t)-\overline\varphi(t)\|_{C^0(\overline\Omega)}
&\leq\|\overline\varphi^{cc}(t)-\widehat\varphi_{\tau_k}^{cc}(t)\|_{C^0(\overline\Omega)}+\|\widehat\varphi_{\tau_k}(t)-\overline\varphi(t)\|_{C^0(\overline\Omega)}\\
&\leq2\|\widehat\varphi_{\tau_k}(t)-\overline\varphi(t)\|_{C^0(\overline\Omega)}\longrightarrow0,
\end{aligned}
\]
proving that $\overline\varphi(t)$ is $c$-concave for every $t\in[0,T]$. Moreover, its spatial mean vanishes by uniform convergence, while Proposition \ref{prop:c-concave-frac_sobolev} ensures that $\overline\varphi(t)\in H^s(\Omega)$. Thus, $\overline\varphi(t)\in\mathfrak X$, and Lemma \ref{lem: centered c involution} gives $\overline\psi(t):=\mathscr C(\overline\varphi^c(t))\in\mathfrak X$.

Now we show that $\overline\psi(t)$ is the continuum limit of $\psi_{\tau_k}, \widehat \psi_{\tau_k}$.
Using the first equation in \eqref{eq: hat psi and psi tau}, the boundedness of the centering operator \eqref{eq: centering_estimate} and the stability of the $c$-transform in Proposition \ref{prop: stability}, we have
\[
\begin{aligned}
\|\widehat\psi_\tau(t)-\overline\psi(t)\|_{C^0(\overline\Omega)}
&=\|\mathscr C(\widehat\varphi_\tau^c(t)-\overline\varphi^c(t))\|_{C^0(\overline\Omega)}\;\leq2\|\widehat\varphi_\tau^c(t)-\overline\varphi^c(t)\|_{C^0(\overline\Omega)}\;\leq2\|\widehat\varphi_\tau(t)-\overline\varphi(t)\|_{C^0(\overline\Omega)}.
\end{aligned}
\]
Taking the supremum over $t\in[0,T]$ and using Proposition \ref{prop: piecewise interp 1} yields the uniform convergence of $\widehat\psi_\tau$ to $\overline\psi$ on $[0,T]\times\overline\Omega$.

On the other hand, for $t\in[n\tau,(n+1)\tau)$, the definitions in \eqref{eq: hat psi and psi tau}, 
together with the Lipschitz estimate in \eqref{eq:uniform-estimate-psi}, 
give
\[
\begin{aligned}
\|\psi_\tau(t)-\widehat\psi_\tau(t)\|_{C^0(\overline\Omega)}
&=\|\psi_\tau(t)-\psi_\tau(n\tau)\|_{C^0(\overline\Omega)}\;\leq2C_\delta(t-n\tau)\leq2C_\delta\tau.
\end{aligned}
\]
Taking the supremum over $t\in [0,T]$ and applying the triangle inequality yields 
\[
\begin{aligned}
\sup_{t\in[0,T]}\|\psi_\tau(t)-\overline\psi(t)\|_{C^0(\overline\Omega)}
&\leq2C_\delta\tau+\sup_{t\in[0,T]}\|\widehat\psi_\tau(t)-\overline\psi(t)\|_{C^0(\overline\Omega)}\;\longrightarrow0,
\end{aligned}
\]
which proves the uniform convergence of $\psi_\tau$ to $\overline\psi$ on $[0,T]\times\overline\Omega$. Finally, passing to the limit in \eqref{eq:uniform-estimate-psi} 
yields \eqref{eq: limit ctransform Lip}.
\end{proof}

\begin{proposition}[Global continuum limits]\label{prop: global limit}
Assume \ref{ass:prop_G1}--\ref{ass:prop_G2}. For every sequence of time steps tending to zero, there exists a subsequence $\tau_k\downarrow0$ and functions $\overline\varphi,\overline\psi\in C^{0,1}([0,\infty)\times\overline\Omega)$, with $\overline\psi(t)=\mathscr C(\overline\varphi^c(t))$, such that, for every $T>0$,
\[
\varphi_{\tau_k}\longrightarrow\overline\varphi,\qquad\widehat\varphi_{\tau_k}\longrightarrow\overline\varphi
\qquad\text{uniformly on }[0,T]\times\overline\Omega,
\]
and
\[
\psi_{\tau_k}\longrightarrow\overline\psi,\qquad\widehat\psi_{\tau_k}\longrightarrow\overline\psi
\qquad\text{uniformly on }[0,T]\times\overline\Omega.
\]
Moreover, $\overline\varphi(t),\overline\psi(t)\in\mathfrak X$ for every $t\geq0$, and
\begin{equation}\label{eq: global limit Lip estimates}
\begin{aligned}
|\overline\varphi(t,x)-\overline\varphi(s,y)|&\leq2C_\delta|t-s|+L_c|x-y|,\\
|\overline\psi(t,x)-\overline\psi(s,y)|&\leq2C_\delta|t-s|+L_c|x-y|
\end{aligned}
\end{equation}
for every $s,t\geq0$ and $x,y\in\overline\Omega$.
\end{proposition}

\begin{proof}
Applying Proposition \ref{prop: interp 1} successively on the intervals $[0,m]$, $m\in\mathbb N$, and extracting a diagonal subsequence, we obtain a sequence $\tau_k\downarrow0$ and a function $\overline\varphi\in C^0([0,\infty)\times\overline\Omega)$ such that $\varphi_{\tau_k}\to\overline\varphi$ uniformly on $[0,T]\times\overline\Omega$ for every $T>0$.

Along the same subsequence, Proposition \ref{prop: piecewise interp 1} gives the uniform convergence of $\widehat\varphi_{\tau_k}$ to $\overline\varphi$ on every $[0,T]\times\overline\Omega$. Furthermore, Proposition \ref{prop: piecewise interp 2} gives the uniform convergence of both $\psi_{\tau_k}$ and $\widehat\psi_{\tau_k}$ to $\overline\psi$, where $\overline\psi(t)=\mathscr C(\overline\varphi^c(t))$, on every $[0,T]\times\overline\Omega$, as well as the admissibility $\overline\varphi(t),\overline\psi(t)\in\mathfrak X$ for every $t\geq0$.

Finally, passing to the limit in the uniform joint Lipschitz estimates \eqref{eq:uniform-estimate-phi} 
and \eqref{eq:uniform-estimate-psi}
yields \eqref{eq: global limit Lip estimates} on every compact time interval. Since these estimates are independent of the time horizon $T$, they hold for every $s,t\geq0$, and consequently $\overline\varphi,\overline\psi\in C^{0,1}([0,\infty)\times\overline\Omega)$.
\end{proof}

\subsection{Convergence of the Contact Maps}

We deduce from the convergence results in \S\ref{sec: dyn} the corresponding convergence of the contact maps associated with the $c$-transform. At this stage, these maps are understood purely in terms of the contact relation and do not refer to an optimal transport problem. More precisely, if $f$ is $c$-concave, then a point $\mathsf T_f(x)\in\overline\Omega$ is any minimizer in
\begin{equation*}
f(x)=f^{cc}(x)=\min_{y\in\overline\Omega}\{c(x,y)-f^c(y)\}.
\end{equation*}

\begin{proposition}\label{prop: pointwise conv T}
Let $(f_n)_n$ and $f$ be $c$-concave functions on $\overline\Omega$ such that
\begin{equation*}
f_n\longrightarrow f\qquad\text{in }C^0(\overline\Omega).
\end{equation*}
Then, at every $x\in\overline\Omega$ for which the minimizer defining $\mathsf T_f(x)$ is unique, we have $\mathsf T_{f_n}(x)\longrightarrow\mathsf T_f(x)$. In particular,
\begin{equation*}
\mathsf T_{f_n}(x)\longrightarrow\mathsf T_f(x)\qquad\text{for a.e. }x\in\Omega.
\end{equation*}
\end{proposition}

\begin{proof}
Fix $x\in\overline\Omega$ such that the minimizer defining $\mathsf T_f(x)$ is unique. Since $\overline\Omega$ is compact, every subsequence of $(\mathsf T_{f_n}(x))_n$ admits a further subsequence, $(\mathsf T_{f_{n_k}}(x))_k$, converging to some $z\in\overline\Omega$. Since $f_{n_k}$ is $c$-concave and $\mathsf T_{f_{n_k}}(x)$ is a contact minimizer,
\begin{equation*}
f_{n_k}(x)=c\bigl(x,\mathsf T_{f_{n_k}}(x)\bigr)-f_{n_k}^c\bigl(\mathsf T_{f_{n_k}}(x)\bigr).
\end{equation*}
Applying the estimate in Proposition \ref{prop: stability}, we may also infer that
\begin{equation*}
f_{n_k}^c\longrightarrow f^c\qquad\text{in }C^0(\overline\Omega).
\end{equation*}
Passing to the limit and using the continuity of $c$ gives
\begin{equation*}
f(x)=c(x,z)-f^c(z).
\end{equation*}
Thus, $z$ is a minimizer in the definition of $f^{cc}(x)$. By uniqueness, $z=\mathsf T_f(x)$. Since every subsequence admits a further subsequence converging to $\mathsf T_f(x)$, the whole sequence converges. The almost-everywhere conclusion follows from Theorem \ref{thm: c conc prop}\,\ref{item 2}.
\end{proof}

In particular, applying Proposition \ref{prop: pointwise conv T} to the piecewise constant interpolants from Propositions \ref{prop: piecewise interp 1},  \ref{prop: piecewise interp 2} and \ref{prop: global limit}, we obtain, for every fixed $t\geq0$,
\begin{equation*}
\mathsf T_{\widehat\varphi_{\tau_k}(t)}(x)\longrightarrow\mathsf T_{\overline\varphi(t)}(x),\qquad \mathsf T_{\widehat\psi_{\tau_k}(t)}(y)\longrightarrow\mathsf T_{\overline\psi(t)}(y)=\mathsf T_{\overline\varphi^c(t)}(y),
\end{equation*}
at almost every point $x \in \Omega$ and $y \in \Omega$.

\subsection{Identification of the Continuum Limit}

Let $\tau_k\downarrow0$ be the sequence from Proposition \ref{prop: global limit}, and set
\begin{equation}\label{notation}
\widehat\varphi_k:=\widehat\varphi_{\tau_k},\qquad
G_k(t):=\mathbf G_\delta[\widehat\varphi_{\tau_k}(t)],\qquad\bar G(t):=\mathbf G_\delta[\overline\varphi(t)].
\end{equation}
Assumption \ref{ass:prop_G2} gives
\begin{equation}\label{eq: G uniform bound}
\|G_k(t)\|_{C^0(\overline\Omega)}\leq C_\delta\qquad\forall\,t\geq0,\ k\in\mathbb N.
\end{equation}
Furthermore, Assumption \ref{ass:prop_G3} and the uniform convergence of $\widehat\varphi_{k}$ imply that, for every $T>0$,
\begin{equation}\label{eq:abstract_conv_G}
\sup_{t\in[0,T]}\|G_k(t)-\bar G(t)\|_{C^0(\overline\Omega)}\longrightarrow0.
\end{equation}
Indeed, otherwise there would be times $t_k\in[0,T]$ along a subsequence, with $t_k\to t$, for which the differences stay bounded away from zero. But $\widehat\varphi_{\tau_k}(t_k)\to\overline\varphi(t)$ and $\overline\varphi(t_k)\to\overline\varphi(t)$ uniformly in space, so continuity of $\mathbf G_\delta$ at $\overline\varphi(t)\in\mathfrak X$ yields a contradiction.

\begin{proposition}[Continuum limit dynamics]\label{thm: continuum limit dynamics}
Let $\overline\varphi$ be a continuum limit obtained in Proposition \ref{prop: global limit} along a sequence $\tau_k\to0$. Then after passing to a further subsequence, there exists $\mathsf R_\delta\in L^\infty([0,\infty)\times\Omega)$ such that
\begin{equation*}
0\leq \mathsf R_\delta(t,x)\leq2C_\delta\qquad\text{ for a.e. }(t,x)\in(0,\infty)\times\Omega,
\end{equation*}
and
\begin{equation}\label{eq: generalized continuum dynamics}
\partial_t\overline\varphi=\mathscr C(\mathbf G_\delta[\overline\varphi]+\mathsf R_\delta) \qquad \text{ for a.e. } (t,x)\in(0,\infty)\times\Omega.
\end{equation}
\end{proposition}

\begin{proof}
For $t\in[n\tau_k,(n+1)\tau_k)$, define the discrete restoration defect by
\begin{equation}\label{eq:def restoration defect discrete}
R_k(t,x):=\frac{(\widehat\varphi_k+\tau_kG_k)^{cc}(t,x)-(\widehat\varphi_k(t,x)+\tau_kG_k(t,x))}{\tau_k}.
\end{equation}
Since $f\leq f^{cc}$ for every continuous function $f$,
\begin{equation}\label{eq:Rtau positive}
R_k(t,x)\geq0.
\end{equation}
Moreover, $\widehat\varphi_k(t)=\widehat\varphi_k(t)^{cc}$, and Proposition \ref{prop: stability} gives
\begin{equation*}
\|(\widehat\varphi_k+\tau_kG_k)^{cc}(t)-\widehat\varphi_k(t)\|_{C^0(\overline\Omega)}\leq\tau_k\|G_k(t)\|_{C^0(\overline\Omega)}.
\end{equation*}
Together with Assumption \ref{ass:prop_G2}, we get
\begin{equation}\label{eq:Rtau bound abstract}
0\leq R_k(t,x)\leq2\|G_k(t)\|_{C^0(\overline\Omega)}\leq2C_\delta.
\end{equation}

Thus, $R_k$ is uniformly bounded in $L^\infty((0,\infty) \times \Omega)$ and so we can find a subsequence (not relabeled) such that
\begin{equation*}
R_k\overset{*}{\rightharpoonup}\mathsf R_\delta\qquad\text{in }L^\infty((0,\infty)\times\Omega).
\end{equation*}
The weak-$*$ closedness of the interval $[0,2C_\delta]$ gives
\begin{equation}\label{eq:Rdelta bound abstract}
0\leq \mathsf R_\delta(t,x)\leq2C_\delta
\end{equation}
for a.e. $(t,x)\in(0,\infty)\times\Omega$.

We next derive the exact discrete evolution. For $t\in[n\tau_k,(n+1)\tau_k)$, \eqref{eq:def restoration defect discrete} gives
\begin{equation*}
\Phi_{n+\frac12}=\Phi_n+\tau_k\bigl(G_k(t)+R_k(t)\bigr).
\end{equation*}
Since $\Phi_n$ has zero spatial mean,
\begin{equation*}
\frac1{|\Omega|}\int_\Omega\Phi_{n+\frac12}(z)\,\dd z=\tau_k\frac1{|\Omega|}\int_\Omega\bigl(G_k(t,z)+R_k(t,z)\bigr)\,\dd z.
\end{equation*}
Using the normalization step in Algorithm \ref{alg G}, we obtain
\begin{equation}\label{eq: discrete generalized dynamics}
\dot\varphi_{\tau_k}(t,x)=G_k(t,x)+R_k(t,x)-\frac1{|\Omega|}\int_\Omega\bigl(G_k(t,z)+R_k(t,z)\bigr)\,\dd z
\end{equation}
for a.e. $t>0$ and every $x\in\overline\Omega$.

We now identify the limit using distributional convergence.
Let $\zeta\in C_c^\infty((0,\infty)\times\Omega)$. Since $\varphi_{\tau_k}\to\overline\varphi$ locally uniformly on $[0,\infty)\times\overline\Omega$,
\begin{equation*}
\int_0^\infty\int_\Omega\dot\varphi_{\tau_k}\zeta\,\dd x\,\dd t=-\int_0^\infty\int_\Omega\varphi_{\tau_k}\partial_t\zeta\,\dd x\,\dd t\longrightarrow-\int_0^\infty\int_\Omega\overline\varphi\,\partial_t\zeta\,\dd x\,\dd t.
\end{equation*}
Using \eqref{eq:abstract_conv_G} and weak-$*$ convergence of $R_k$ we have
\begin{equation*}
\int_0^\infty\int_\Omega (G_k+R_k)\zeta\,\dd x\,\dd t\longrightarrow\int_0^\infty\int_\Omega (\bar G + \mathsf R_\delta)\zeta\,\dd x\,\dd t.
\end{equation*}
The spatial average term also converges similarly due to \eqref{eq:abstract_conv_G} and weak-$*$ convergence of $R_k$.
Therefore, passing to the limit in \eqref{eq: discrete generalized dynamics} yields
\begin{equation*}
\partial_t\overline\varphi(t,x)=\bar G(t,x)+\mathsf R_\delta(t,x)-\frac1{|\Omega|}\int_\Omega\bigl(\bar G(t,z)+\mathsf R_\delta(t,z)\bigr)\,\dd z
\end{equation*}
in the sense of distributions on $(0,\infty)\times\Omega$ and this proves \eqref{eq: generalized continuum dynamics}.
\end{proof}

\begin{remark}\label{rmk: restoration defect}
The restoration defect $\mathsf R_\delta$ in Proposition \ref{thm: continuum limit dynamics} is obtained as a weak-$*$ limit of the nonnegative discrete restoration increments and may depend on the chosen subsequence. Nevertheless, its centered component is uniquely determined by the limiting trajectory $\overline\varphi$ as \eqref{eq: generalized continuum dynamics} gives
\[
\mathscr C(\mathsf R_\delta(t))=\partial_t\overline\varphi(t)-\mathscr C\bigl(\mathbf G_\delta[\overline\varphi(t)]\bigr)\qquad\text{for a.e. }t>0.
\]
Thus, if two subsequences yield the same limiting trajectory $\overline\varphi$ but different defects, then the defects differ only by a function of time.
\end{remark}

\begin{remark}\label{rmk:restoration-constraint-reaction}
The restoration defect $\mathsf R_\delta$ admits a natural interpretation as a constraint reaction enforcing $c$-concavity. Writing $g_n:=\mathbf G_\delta[\Phi_n]$, notice that the discrete iteration takes the form
\[
\Phi_{n+\frac12}=\Phi_n+\tau(g_n+R_n),\qquad R_n:=\frac{(\Phi_n+\tau g_n)^{cc}-(\Phi_n+\tau g_n)}{\tau}\geq0.
\]
Since the double $c$-transform gives the least $c$-concave majorant, $R_n$ is the pointwise smallest nonnegative correction restoring $c$-concavity of the discrete update. After centering and passing to the continuum limit, the evolution has the characteristic structure
\[
\underbrace{\partial_t\overline\varphi}_{\text{velocity}}=\underbrace{\mathscr C\bigl(\mathbf G_\delta[\overline\varphi]\bigr)}_{\text{driving force}}\;\;\;+\underbrace{\mathscr C(\mathsf R_\delta)}_{\text{constraint reaction}}.
\]
This structure is reminiscent of reflection mechanisms in constrained evolution equations, such as projected dynamical systems, where a reaction term compensates for the driving force to maintain the admissibility of the evolving state (see, e.g., \cite[Sections 2--3]{cojocaru2004existence} or \cite{moreau1977evolution}). In contrast to those frameworks, restoration here is not induced by a metric projection in the chosen Sobolev geometry, so no classical normal-cone characterization of the reaction follows directly.
\end{remark}

\begin{proposition}[Vanishing of the restoration defect]\label{prop:vanishing-restoration-defect}
Let $\overline\varphi$ and $\mathsf R_\delta$ be as in Proposition \ref{thm: continuum limit dynamics}, and set $\overline\psi(t):=\mathscr C(\overline\varphi(t)^c)$. Suppose that, for almost every $t>0$ and every $y\in\overline\Omega$, the reverse contact set
\begin{equation*}
\Pi_{\overline\psi(t)}(y)
=\argmin_{x\in\overline\Omega}\left\{c(x,y)-\overline\varphi(t,x)\right\}
\end{equation*}
is a singleton. Then $\mathsf R_\delta=0$ almost everywhere on $(0,\infty)\times\Omega$.

For the quadratic cost $c(x,y)=\frac12|x-y|^2$, setting $q(x):=\frac12|x|^2$, this uniqueness assumption holds whenever $q-\overline\varphi(t)$ is strictly convex on $\overline\Omega$ for almost every $t>0$. In particular, it holds if there exists $\lambda>0$ such that, for almost every $t>0$, $q-\overline\varphi(t)\in C^2(\Omega)$ and
\begin{equation}\label{eq:lower_hessian_bound}
    D^2(q-\overline\varphi(t))(x)\geq\lambda I
\qquad\forall\,x\in\Omega.
\end{equation}
\end{proposition}

The preceding proposition identifies uniqueness of the reverse contact minimizers as a sufficient geometric condition for the vanishing of the restoration defect. By reciprocity of the contact relation, this ensures that every reverse contact fiber $\mathcal A_{\overline\varphi(t)}(x;y)$, with $y\in\Pi_{\overline\varphi(t)}(x)$, reduces to the singleton $\{x\}$. This is consistent with the differentiation formula \eqref{eq: diff cc two sided} in Lemma \ref{lem: diff 2}; the double $c$-transform introduces no first-order correction at points with a unique forward contact minimizer and singleton reverse contact fiber. For the quadratic cost, the Hessian bounds defining the class $S_\lambda$ considered by Jacobs and Léger \cite[Proposition 1]{jacobs2020fast} imply \eqref{eq:lower_hessian_bound}, so no restoration defect arises under those assumptions.

\begin{proof}[\textit{Proof of Proposition \ref{prop:vanishing-restoration-defect}}]
Let $\widehat\varphi_k$, $G_k$ and $\bar G$ be as in \eqref{notation}, and let $R_k$ be the discrete restoration defect defined in \eqref{eq:def restoration defect discrete}. Recall that $\widehat\varphi_k\to\overline\varphi$ and $G_k\to\bar G$ locally uniformly in time with values in $C^0(\overline\Omega)$, by Proposition \ref{prop: global limit} and \eqref{eq:abstract_conv_G}, and that $R_k\overset{*}{\rightharpoonup}\mathsf R_\delta$ in $L^\infty((0,\infty)\times\Omega)$.

Fix $t>0$ such that $\Pi_{\overline\psi(t)}(y)$ is a singleton for every $y\in\overline\Omega$, and let $x\in\overline\Omega$. For brevity, write $f_k:=\widehat\varphi_k(t)$, $f:=\overline\varphi(t)$, $g_k:=G_k(t)$ and $g:=\bar G(t)$. Choose $y_k\in\Pi_{f_k}(x)$, so that
\begin{equation*}
f_k(x)+f_k^c(y_k)=c(x,y_k).
\end{equation*}
Taking $y_k$ as a competitor the double $c$-transform of $f_k+\tau_kg_k$ gives
\begin{equation*}
(f_k+\tau_kg_k)^{cc}(x)\leq c(x,y_k)-(f_k+\tau_kg_k)^c(y_k).
\end{equation*}
With the definition \eqref{eq:def restoration defect discrete} of $R_k$ and the preceding contact identity, we have
\begin{equation}\label{eq:restoration-increment-bound}
\begin{aligned}
0\leq R_k(t,x)
&=\frac{(f_k+\tau_kg_k)^{cc}(x)-f_k(x)}{\tau_k}-g_k(x)\\
&\leq\frac{c(x,y_k)-(f_k+\tau_kg_k)^c(y_k)-f_k(x)}{\tau_k}-g_k(x)\\
&=\frac{f_k^c(y_k)-(f_k+\tau_kg_k)^c(y_k)}{\tau_k}-g_k(x).
\end{aligned}
\end{equation}
By compactness of $\overline\Omega$, every subsequence of $(y_k)$ admits a convergent further subsequence (not relabeled), with $y_k\to y$. Since $f_k \to f$ uniformly and, by Proposition \ref{prop: stability}, $f_k^c \to f^c$ uniformly, the continuity of $c$ and $f^c$ lets the contact identity pass to the limit.
\begin{equation*}
f(x)+f^c(y)=c(x,y).
\end{equation*}
Thus $x\in\Pi_{\overline\psi(t)}(y)$, and by assumption $x$ is the unique minimizer of $w\mapsto c(w,y)-f(w)$.

To apply Corollary \ref{cor: moving c transform quotient} at the fixed point $y$, define
\begin{equation*}
\widetilde f_k(w):=f_k(w)+c(w,y)-c(w,y_k).
\end{equation*}
Since $c$ is uniformly continuous on $\overline\Omega\times\overline\Omega$ and $y_k\to y$, the difference $c(\cdot,y)-c(\cdot,y_k)$ converges uniformly to zero. Together with the uniform convergence of $f_k$ to $f$, this yields $\widetilde f_k\to f$ uniformly on $\overline\Omega$. Moreover, by the definition of the $c$-transform,
\begin{align*}
\widetilde f_k^c(y)
&=\inf_{w\in\overline\Omega}\left\{c(w,y)-\widetilde f_k(w)\right\}\\
&=\inf_{w\in\overline\Omega}\left\{c(w,y)-f_k(w)-c(w,y)+c(w,y_k)\right\}\;=\inf_{w\in\overline\Omega}\left\{c(w,y_k)-f_k(w)\right\}\;=f_k^c(y_k).
\end{align*}
Similarly, for the perturbed function, we obtain
\begin{align*}
(\widetilde f_k+\tau_kg_k)^c(y)
&=\inf_{w\in\overline\Omega}\left\{c(w,y)-\widetilde f_k(w)-\tau_kg_k(w)\right\}\\
&=\inf_{w\in\overline\Omega}\left\{c(w,y_k)-f_k(w)-\tau_kg_k(w)\right\}\;=(f_k+\tau_kg_k)^c(y_k).
\end{align*}
Since $\widetilde f_k\to f$ and $g_k\to g$ uniformly on $\overline\Omega$, and $x$ is the unique minimizer defining $f^c(y)$, Corollary \ref{cor: moving c transform quotient} yields
\begin{equation*}
\frac{(f_k+\tau_kg_k)^c(y_k)-f_k^c(y_k)}{\tau_k}=\frac{(\widetilde f_k+\tau_kg_k)^c(y)-\widetilde f_k^c(y)}{\tau_k}\longrightarrow-g(x).
\end{equation*}
Combining this with \eqref{eq:restoration-increment-bound} and $g_k(x)\to g(x)$ gives $R_k(t,x)\to0$ along the extracted subsequence. Since every subsequence admits a further subsequence along which this convergence holds, we conclude that $R_k(t,x)\to0$ along the entire sequence.

Since the uniqueness assumption holds for almost every $t>0$, we conclude that $R_k\to0$ almost everywhere on $(0,\infty)\times\Omega$. Together with the uniform bound \eqref{eq:Rtau bound abstract}, the dominated convergence theorem implies $R_k\overset{*}{\rightharpoonup}0$ in $L^\infty((0,\infty)\times\Omega)$. By uniqueness of the weak-$*$ limit, we obtain $\mathsf R_\delta=0$ almost everywhere. 

Finally, for the quadratic cost, we have
\begin{equation*}
c(x,y)-\overline\varphi(t,x)=(q-\overline\varphi(t))(x)-x\cdot y+q(y).
\end{equation*}
Strict convexity of $q-\overline\varphi(t)$ on the compact convex set $\overline\Omega$ ensures uniqueness of the minimizer for every $y\in\overline\Omega$. In particular, the lower Hessian bound $D^2(q-\overline\varphi(t))\geq\lambda I$ implies $\lambda$-strong convexity on $\Omega$ and, by continuity, on $\overline\Omega$. So the preceding conclusion applies.
\end{proof}

Finally, we conclude this section with an example of an explicit nonvanishing restoration defect.
\begin{example}\label{ex:nontrivial-restoration-defect}
Consider $\Omega=(0,1)$, the quadratic cost $c(x,y)=\frac12(x-y)^2$, and the centered $c$-concave initial function $\Phi_0(x)=\frac12x^2-\frac16$. Define an ascent operator by $\mathbf G_\delta[\varphi](x):=x$ for every $\varphi\in\mathfrak X$. Clearly, Assumptions \ref{ass:prop_G1}--\ref{ass:prop_G3} are satisfied.

We first show that, for every $\tau>0$,
\begin{equation*}
(\Phi_0+\tau\mathbf G_\delta[\Phi_0])^{cc}=\Phi_0+\tau.
\end{equation*}
Set $f_\tau(x):=\Phi_0(x)+\tau\mathbf G_\delta[\Phi_0](x)=\frac12x^2-\frac16+\tau x$. Since $y + \tau > 0$, 
\begin{align*}
f_\tau^c(y)
&=\inf_{x\in[0,1]}\left\{\frac12(x-y)^2-\frac12x^2+\frac16-\tau x\right\}\;=\frac12y^2+\frac16+\inf_{x\in[0,1]}\{-x(y+\tau)\}\;=\frac12y^2-y+\frac16-\tau,
\end{align*}
and since $1-x\geq0$,
\begin{align*}
f_\tau^{cc}(x)
&=\inf_{y\in[0,1]}\left\{\frac12(x-y)^2-\frac12y^2+y-\frac16+\tau\right\}\;=\frac12x^2-\frac16+\tau+\inf_{y\in[0,1]}\{y(1-x)\}\;=\Phi_0(x)+\tau.
\end{align*}
Thus the double $c$-transform replaces the nonconstant perturbation $\tau x$ by the constant perturbation $\tau$, which the centering step in Algorthim \ref{alg G} removes. This ensures $\Phi_n=\Phi_0$ for every $n\geq0$.
Therefore, the discrete restoration defect is given explicitly by
\begin{equation*}
\frac{(\Phi_n+\tau\mathbf G_\delta[\Phi_n])^{cc}-(\Phi_n+\tau\mathbf G_\delta[\Phi_n])}{\tau}=1-x.
\end{equation*}
Passing to the continuum limit, we obtain
\begin{equation*}
\overline\varphi(t,x)=\Phi_0(x),\qquad \mathsf R_\delta(t,x)=1-x.
\end{equation*}
In particular, $\mathscr C(\mathsf R_\delta)(t,x)=\frac12-x\not\equiv0$, and the continuum equation becomes
\begin{equation*}
\partial_t\overline\varphi=\mathscr C(\mathbf G_\delta[\overline\varphi])+\mathscr C(\mathsf R_\delta)=\left(x-\frac12\right)+\left(\frac12-x\right)=0.
\end{equation*}
Thus, the restoration contribution exactly compensates for the unconstrained update.
\end{example}

\indent In this example, although the centered ascent direction is nonzero, the initial $c$-concave function is a stationary state of the constrained dynamics. Indeed, the restoration contribution exactly compensates for the centered ascent direction, which would otherwise instantaneously violate $c$-concavity. This example demonstrates that the restoration defect is not merely an artifact of the compactness argument, but represents a genuine first-order correction to the unconstrained dynamics that is indispensable for preserving the geometric constraint imposed by $c$-concavity. A more detailed investigation of its structure and its relation to the contact geometry of $c$-concave functions is left for future work.

\subsection{Dynamics of the Centered Conjugate Trajectory}

We next identify the continuum evolution of $\overline\psi=\mathscr C(\overline\varphi^c)$ and establish its improved regularity in time. Unlike the equation for $\overline\varphi$, this evolution has no restoration defect.

\begin{theorem}[Continuum dynamics of the centered $c$-transform]\label{thm: continuum psi dynamics}
Assume \ref{ass:prop_G1}--\ref{ass:prop_G3}, and let $\overline \varphi, \overline \psi$ be as in Proposition \ref{prop: global limit}. Then, for every $1\leq p<\infty$, we have $\overline\psi\in C^1([0,\infty);L^p(\Omega))$. 
Moreover, for every $t>0$, the derivative $\partial_t\overline\psi(t)\in L^p(\Omega)$ is represented for almost every $y\in\Omega$ by
\begin{equation}\label{eq: centered psi closed dynamics}
\partial_t\overline\psi(t)=-\mathscr C\left(\mathbf G_\delta[\mathscr C(\overline\psi^c(t))]\circ\mathsf T_{\overline\psi(t)}\right)\qquad\text{in }L^p(\Omega),\quad\forall\,t>0.
\end{equation}
The same identity holds at $t=0$ with the one-sided right derivative. 
\end{theorem}

\begin{proof}
For $t\in[n\tau_k,(n+1)\tau_k)$ recall the notation $G_k(t):=\mathbf G_\delta[\widehat\varphi_{\tau_k}(t)]$ and
\begin{equation*}
Q_k(t,y):=\frac{(\widehat\varphi_{\tau_k}(t)+\tau_kG_k(t))^c(y)-\widehat\varphi_{\tau_k}^c(t,y)}{\tau_k}.
\end{equation*}
Applying Proposition \ref{prop: stability} and \ref{ass:prop_G2} gives
\begin{equation}\label{eq: Qk uniform bound}
|Q_k(t,y)|\leq\|G_k(t)\|_{C^0(\overline\Omega)}\leq C_\delta.
\end{equation}
To identify the continuum limit, we use a similar argument as in the proof of Proposition \ref{thm: continuum limit dynamics}. Let $\zeta\in C_c^\infty((0,\infty)\times\Omega)$, so by the locally uniform in time convergence of $\psi_{\tau_k}\to\overline\psi$ from Proposition \ref{prop: piecewise interp 2}, we have that
\begin{equation}\label{eq: time_deriv_psi}
\int_0^\infty\int_\Omega\dot \psi_{\tau_k}\zeta\,\dd x\,\dd t=-\int_0^\infty\int_\Omega\psi_{\tau_k}\partial_t\zeta\,\dd x\,\dd t\longrightarrow-\int_0^\infty\int_\Omega\overline\psi\,\partial_t\zeta\,\dd x\,\dd t.
\end{equation}
On the other hand, by \eqref{eq: discrete psi dynamics exact}, we have 
\[
\partial_t\psi_{\tau_k}=\mathscr C(Q_k)
\]

The functions $\widehat\varphi_{\tau_k}(t)$ and $G_k(t)$ converge locally uniformly in time to $\overline\varphi(t)$ and $\mathbf G_\delta[\overline\varphi(t)]$, respectively, by Proposition \ref{prop: global limit} and \eqref{eq:abstract_conv_G}. At every $y$ where the minimizer of $x\mapsto c(x,y)-\overline\varphi(t,x)$ is unique, Corollary \ref{cor: moving c transform quotient} yields the pointwise convergence
\begin{equation*}
Q_k(t,y)\longrightarrow-\mathbf G_\delta[\overline\varphi(t)]\bigl(\mathsf T_{\overline\psi(t)}(y)\bigr),
\end{equation*}
where we used the invariance of contact maps under addition of constants. By Theorem \ref{thm: c conc prop}\,\ref{item 2}, the required uniqueness holds for almost every $y\in\Omega$ at each fixed $t$. Therefore for any $T>0$, the uniform bound \eqref{eq: Qk uniform bound} and dominated convergence imply
$Q_k\longrightarrow -\mathbf G_\delta[\overline\varphi]\circ\mathsf T_{\overline\psi}$ in $L^1((0,T)\times\Omega)
$. Since $\mathscr C$ is a bounded linear operator on $L^1(\Omega)$ and $\zeta$ has compact support, we infer
\begin{equation}\label{eq: centered_QK-limit}
\int_0^\infty\int_\Omega\mathscr C(Q_k)\zeta\,\dd x\,\dd t \longrightarrow-\int_0^\infty\int_\Omega\mathscr C(\mathbf G_\delta[\overline\varphi]\circ\mathsf T_{\overline\psi})\zeta\,\dd x\,\dd t.
\end{equation}
Combining \eqref{eq: time_deriv_psi} and \eqref{eq: centered_QK-limit}, we have shown that the continuum limit of the evolution is
\begin{equation}\label{eq: psi distributional dynamics}
    \partial_t \overline \psi = - \mathscr C(\mathbf G_\delta[\overline\varphi]\circ\mathsf T_{\overline\psi}),
\end{equation}
and it holds for almost every $(t,y) \in (0,\infty) \times \Omega$.

We now improve the time regularity. Define, for every $t\geq0$,
\begin{equation*}
F(t):=-\mathscr C\left(\mathbf G_\delta[\overline\varphi(t)]\circ\mathsf T_{\overline\psi(t)}\right),
\end{equation*}
where the contact map is understood almost everywhere in space. By Assumptions \ref{ass:prop_G1}--\ref{ass:prop_G2}, $F(t)\in L^p(\Omega)$ for every $1\leq p<\infty$, with a bound uniform in $t$.

We claim that
\begin{equation}\label{eq: psi vector field continuity}
F\in C^0([0,\infty);L^p(\Omega))\qquad\forall\,1\leq p<\infty.
\end{equation}
Indeed, let $t_n\to t$. Since $\overline\psi(t_n)\to\overline\psi(t)$ uniformly on $\overline\Omega$ and these functions are $c$-concave, Proposition \ref{prop: pointwise conv T} gives
\begin{equation*}
\mathsf T_{\overline\psi(t_n)}(y)\longrightarrow\mathsf T_{\overline\psi(t)}(y)\qquad\text{for a.e. }y\in\Omega.
\end{equation*}
Similarly, Assumption \ref{ass:prop_G3} and the continuity of $\overline\varphi$ in $C^0(\overline\Omega)$ yield
\begin{equation*}
\mathbf G_\delta[\overline\varphi(t_n)]\longrightarrow\mathbf G_\delta[\overline\varphi(t)]\qquad\text{in }C^0(\overline\Omega).
\end{equation*}
Since $G_\delta[\overline\varphi(t)]$ is continuous by Assumption \ref{ass:prop_G1}, it follows that for almost every $y\in\Omega$
\begin{equation*}
\mathbf G_\delta[\overline\varphi(t_n)]\bigl(\mathsf T_{\overline\psi(t_n)}(y)\bigr)\longrightarrow\mathbf G_\delta[\overline\varphi(t)]\bigl(\mathsf T_{\overline\psi(t)}(y)\bigr).
\end{equation*}
These functions are uniformly bounded by $C_\delta$ by Assumption \ref{ass:prop_G2}. Since $\Omega$ is bounded, we may apply the dominated convergence theorem and the fact that $\mathscr C$ is bounded on $L^p(\Omega)$ to prove \eqref{eq: psi vector field continuity}.

Combining \eqref{eq: psi distributional dynamics} with \eqref{eq: psi vector field continuity}, we find that $\overline\psi$ has distributional time derivative equal to the continuous $L^p(\Omega)$-valued function $F$. Since $\overline\psi\in C^0([0,\infty);L^p(\Omega))$, the fundamental theorem of calculus for Banach-space-valued functions gives
\begin{equation}\label{eq: psi time integral formulation}
\overline\psi(t)=\overline\psi(0)+\int_0^tF(r)\,\dd r\qquad\text{in }L^p(\Omega),\quad\forall\,t\in[0,\infty).
\end{equation}
This ensures that $\overline\psi\in C^1([0,\infty);L^p(\Omega))$ and $\partial_t\overline\psi(t)=F(t)$ for every $t>0$, with the corresponding one-sided right derivative at $t=0$. Recalling that $\overline\varphi(t)=\mathscr C(\overline\psi^c(t))$, we obtain \eqref{eq: centered psi closed dynamics}.

\end{proof}

\begin{remark}\label{rmk: psi no restoration defect}
The centered conjugate evolution contains neither a restoration defect nor an unknown normalization multiplier. Indeed, applying one $c$-transform removes the $cc$-restoration by $f^{ccc}=f^c$, while applying $\mathscr C$ removes the additive normalization constant. Thus \eqref{eq: centered psi closed dynamics} is a closed evolution equation for $\overline\psi$, with an explicitly centered right-hand side so that the mean zero normalization is preserved for every $t\geq0$.
\end{remark}

\begin{remark}\label{rmk: psi spatial regularity limitation}
Under our standing assumptions, the improved time regularity does not necessarily extend to $\overline\psi\in C^1([0,\infty);C^0(\overline\Omega))$. By Theorem \ref{thm: c conc prop}, the contact set
\begin{equation*}
    \Pi_{\overline\psi(t)}(y) =\argmin_{x\in\overline\Omega}\left\{c(x,y)-\overline\varphi(t,x)\right\}
\end{equation*}
is a singleton for almost every $y\in\Omega$. At points of nondifferentiability and at boundary points, the contact set may contain several elements so $\mathbf G_\delta[\overline\varphi(t)]\circ\mathsf T_{\overline\psi(t)}$ need not admit a continuous representative on $\overline\Omega$.

If instead $\Pi_{\overline\psi(t)}(y)$ is a singleton for every $(t,y)\in[0,\infty)\times\overline\Omega$, then compactness of $\overline\Omega$ and continuity of the minimized objective imply that $(t,y)\mapsto\mathsf T_{\overline\psi(t)}(y)$ is jointly continuous. Together with Assumptions \ref{ass:prop_G1} and \ref{ass:prop_G3}, this yields continuity of the right-hand side of \eqref{eq: centered psi closed dynamics} as a $C^0(\overline\Omega)$-valued function of time. The integral formulation \eqref{eq: psi time integral formulation} then gives $\overline\psi\in C^1([0,\infty);C^0(\overline\Omega))$.

Thus, the uniqueness condition of Proposition \ref{prop:vanishing-restoration-defect}, which ensures vanishing of the defect, also yields $\overline\psi \in C^1([0,\infty);C^0(\overline\Omega))$, provided it holds at every time rather than almost every time. For the quadratic cost, this is ensured by strict convexity of $q-\overline\varphi(t)$ on $\overline\Omega$ for every $t\geq0$. In particular, the uniform lower Hessian bound \eqref{eq:lower_hessian_bound} in Proposition \ref{prop:vanishing-restoration-defect}, which is implied by the conditions of Jacobs and L\'eger \cite[Proposition 1]{jacobs2020fast}, suffices for both conclusions. Indeed, strong convexity with a uniform modulus is preserved under uniform limits, so by continuity of $\overline\varphi$ in time the condition extends from almost every $t>0$ to every $t\geq0$.
\end{remark}

\subsection{Energy Inequality}

We conclude with a first-order consistency result for the discrete ascent step and give a useful continuum energy inequality. Both statements concern the original Kantorovich functional $\mathscr E$, although the ascent operator is assumed only to satisfy the abstract conditions \ref{ass:prop_G1}--\ref{ass:prop_G3}.

\begin{lemma}\label{lem: energy consistency}
Assume \ref{ass:prop_G1}--\ref{ass:prop_G3}. Let $(f_k)_k\subset\mathfrak X$ and $f\in\mathfrak X$ satisfy $f_k\to f$ in $C^0(\overline\Omega)$, and let $\tau_k\downarrow0$. Then
\begin{equation}\label{eq: first order energy consistency}
\frac{\mathscr E(f_k+\tau_k\mathbf G_\delta[f_k])-\mathscr E(f_k)}{\tau_k}\longrightarrow\delta\mathscr E(f;\mathbf G_\delta[f]).
\end{equation}
Moreover, every continuum limit $\overline\varphi$ obtained in Proposition \ref{prop: global limit} satisfies
\begin{equation}\label{eq: general continuum energy inequality}
\mathscr E(\overline\varphi(b))-\mathscr E(\overline\varphi(a))\geq\int_a^b\delta\mathscr E\bigl(\overline\varphi(r);\mathbf G_\delta[\overline\varphi(r)]\bigr)\,\dd r\qquad\forall\,0\leq a\leq b.
\end{equation}
\end{lemma}

\begin{proof}
Set $G_k:=\mathbf G_\delta[f_k]$ and $G:=\mathbf G_\delta[f]$. By Assumption \ref{ass:prop_G3}, $G_k\to G$ uniformly on $\overline\Omega$. At every $y\in\Omega$ where the minimizer defining $f^c(y)$ is unique, Corollary \ref{cor: moving c transform quotient} gives
\begin{equation*}
\frac{(f_k+\tau_kG_k)^c(y)-f_k^c(y)}{\tau_k}\longrightarrow-G\bigl(\mathsf T_{f^c}(y)\bigr).
\end{equation*}
By Proposition \ref{prop: stability} and Assumption \ref{ass:prop_G2}, the quotients are uniformly bounded by $\|G_k\|_{C^0(\overline\Omega)}\leq C_\delta$. Moreover, by Theorem \ref{thm: c conc prop}\,\ref{item 2} and the absolute continuity of $\nu$, the required uniqueness holds for $\nu$-a.e. $y\in\Omega$. The dominated convergence theorem, together with the definition of $\mathscr E$ and the first variation formula \eqref{eq:first var}, yields \eqref{eq: first order energy consistency}.

We now apply this consistency result to the discrete interpolants. Fix a continuum limit $\overline\varphi$ and its associated subsequence $\tau_k\downarrow0$ as in Proposition \ref{prop: global limit}. For $r\in[n\tau_k,(n+1)\tau_k)$, set
\begin{equation*}
A_k(r):=\frac{\mathscr E(\Phi_n+\tau_k\mathbf G_\delta[\Phi_n])-\mathscr E(\Phi_n)}{\tau_k}.
\end{equation*}
Since $\widehat\varphi_{\tau_k}(r)\to\overline\varphi(r)$ in $C^0(\overline\Omega)$, applying \eqref{eq: first order energy consistency} with $f_k=\widehat\varphi_{\tau_k}(r)$ and $f=\overline\varphi(r)$ gives
\begin{equation*}
A_k(r)\longrightarrow\delta\mathscr E\bigl(\overline\varphi(r);\mathbf G_\delta[\overline\varphi(r)]\bigr)\qquad\forall\,r\geq0.
\end{equation*}
Furthermore, $|A_k(r)|\leq2\|\mathbf G_\delta[\Phi_n]\|_{C^0(\overline\Omega)}\leq2C_\delta$, since $\mu$ and $\nu$ are probability measures and the $c$-transform is nonexpansive in the uniform norm. By dominated convergence, $A_k$ converges to the indicated limit in $L^1(0,T)$ for every $T>0$.

For every continuous $f$, we have $f\leq f^{cc}$ and $(f^{cc})^c=f^c$, hence $\mathscr E(f^{cc})\geq\mathscr E(f)$. Since $\mathscr E$ is invariant under addition of constants, Algorithm \ref{alg G} yields
\begin{equation*}
\mathscr E(\Phi_{n+1})-\mathscr E(\Phi_n)\geq\mathscr E(\Phi_n+\tau_k\mathbf G_\delta[\Phi_n])-\mathscr E(\Phi_n)=\tau_k A_k(n\tau_k).
\end{equation*}
For $n_k:=\lfloor a/\tau_k\rfloor$ and $m_k:=\lfloor b/\tau_k\rfloor$, summation gives
\begin{equation*}
\mathscr E(\Phi_{m_k})-\mathscr E(\Phi_{n_k})\geq\int_{n_k\tau_k}^{m_k\tau_k}A_k(r)\,\dd r.
\end{equation*}
The left-hand side converges to $\mathscr E(\overline\varphi(b))-\mathscr E(\overline\varphi(a))$ by the uniform convergence of the interpolants and continuity of $\mathscr E$ in $C^0(\overline\Omega)$. The $L^1$ convergence of $A_k$, together with $n_k\tau_k\to a$ and $m_k\tau_k\to b$, gives \eqref{eq: general continuum energy inequality}.
\end{proof}

\section{Optimal Transport Dynamics and Convergence}\label{sec: comp OT}

We now specialize the abstract analysis of the previous section to the maximization of the Kantorovich dual functional. Fix $0<\delta\leq\delta_0$ (from Definition \ref{def: transversal_mapping}) and $1\leq s<1+\alpha/2$. We recall
\begin{equation}\label{max E in conv}
\mathscr E_*:=\max_{\varphi\in\mathfrak X}\mathscr E(\varphi) = \max_{\varphi\in\mathfrak X}\left[\int_{\overline\Omega}\varphi(x)\,\dd\mu(x)+\int_{\overline\Omega}\varphi^c(y)\,\dd\nu(y)\right],
\end{equation}
where
\begin{equation*}
\mathfrak X:=\left\{\varphi\in H^s(\Omega)\cap C^0(\overline\Omega):\ \varphi=\varphi^{cc}\ \text{on }\overline\Omega,\quad \frac1{|\Omega|}\int_\Omega\varphi\,\dd x=0\right\}.
\end{equation*}

In the preceding sections, we referred to $\mathsf T_f$ as the contact map to emphasize its variational characterization through the contact relation (see Remark \ref{rmk: infimum in c transform}) that is
\begin{equation*}
f(x)+f^c(\mathsf T_f(x))=c(x,\mathsf T_f(x))\qquad\text{for a.e. }x\in\Omega.
\end{equation*}
In this section, we refer to these maps as \emph{transport maps} to emphasize their role in the pushforward of measures, reserving the term \emph{optimal transport map} for a map inducing an optimal transport plan for the Kantorovich problem \eqref{eq: KP} between the prescribed marginals (see Theorem \ref{thm: plan - map}).

For $\varphi\in\mathfrak X$, set
\begin{equation*}
\sigma_{\varphi^c}:=\mu-\mathsf T_{\varphi^c}\sharp\nu.
\end{equation*}
We denote by $\mathrm P_{\delta,s}[\varphi^c]\in H^s(\Omega)$ the unique Riesz representative of the regularized transport defect from Definition \ref{def: mollified elliptic}, characterized by
\begin{equation}\label{eq: Hs Riesz representative}
\left\langle\mathrm P_{\delta,s}[\varphi^c],\mathsf h\right\rangle_{H^s(\Omega)}=\left\langle\sigma_{\varphi^c},\mathsf K_\delta \mathsf h\right\rangle_{\mathcal M(\overline\Omega)}\qquad\forall\,\mathsf h\in H^s(\Omega),
\end{equation}
where $\langle\cdot,\cdot\rangle_{H^s(\Omega)}$ is the $H^s$ inner product fixed previously. We then choose
\begin{equation}\label{eq:algo}
\mathbf G_\delta[\varphi]:=\mathsf K_\delta\mathrm P_{\delta,s}[\varphi^c].
\end{equation}

With this choice of $\mathbf G_\delta$, Algorithm \ref{alg G} becomes the regularized iterative scheme for the Kantorovich dual problem. Our aim is now to apply the abstract discrete-to-continuum analysis of \S \ref{sec:main} to this particular ascent operator and subsequently investigate the long-time behavior of the resulting continuum dynamics.

\begin{remark}\label{rmk:two moll}
The regularized ascent direction in \eqref{eq:algo} may be written as
\begin{equation*}
\mathbf G_\delta[\varphi]=\mathsf K_\delta\mathcal R_s^{-1}\mathsf K_\delta^*\bigl(\mu-\mathsf T_{\varphi^c}\sharp\nu\bigr),
\end{equation*}
where $\mathcal R_s:H^s(\Omega)\to H^s(\Omega)^*$ denotes the Riesz isomorphism associated with the chosen $H^s(\Omega)$ inner product. Thus, the construction involves three distinct ingredients. The adjoint mollifier $\mathsf K_\delta^*$ regularizes the measure-valued transport defect $\mu-\mathsf T_{\varphi^c}\sharp\nu$ and makes it admissible as an element of $H^s(\Omega)^*$. The inverse Riesz map $\mathcal R_s^{-1}$ produces its $H^s(\Omega)$ representative $\mathrm P_{\delta,s}[\varphi^c]$. Finally, the outer mollifier $\mathsf K_\delta$ regularizes the resulting ascent direction before it enters the discrete update.

The use of $\mathsf K_\delta$ together with its adjoint preserves the variational identity
\begin{equation*}
\left\langle\mu-\mathsf T_{\varphi^c}\sharp\nu,\mathsf K_\delta\mathrm P_{\delta,s}[\varphi^c]\right\rangle_{\mathcal M(\overline\Omega)}=\|\mathrm P_{\delta,s}[\varphi^c]\|_{H^s(\Omega)}^2,
\end{equation*}
which is the key structural relation behind the first-order consistency of the ascent step and the energy-dissipation inequality established below. These regularization mechanisms act only at the level of the dynamics and neither the primal problem \eqref{eq: KP} nor the dual problem \eqref{max E in conv} is modified. In the sequel, we show that, for each fixed \(0<\delta\leq\delta_0\), the regularized dynamics nevertheless converge to an optimal Kantorovich potential in the long-time limit.
\end{remark}

\subsection{Continuum limit}

We now verify Assumptions \ref{ass:prop_G1}-\ref{ass:prop_G3} for the operator $\mathbf G_\delta$ defined in \eqref{eq:algo}. Since $\mu$ and $\mathsf T_{\varphi^c}\sharp\nu$ are probability measures, we have $\|\sigma_{\varphi^c}\|_{\mathcal M(\overline\Omega)}\leq2$ and Proposition \ref{prop: existence uniqueness} yields
\begin{equation*}
\|\mathrm P_{\delta,s}[\varphi^c]\|_{H^s(\Omega)}\leq C_{\delta,s}\qquad\forall\,\varphi\in\mathfrak X.
\end{equation*}
Proposition \ref{prop: mollification smooth} and Proposition \ref{prop: infty_bound} give 
\begin{equation*}
\mathbf G_\delta[\varphi]\in C^\infty(\overline\Omega) \qquad \text{and}\qquad \sup_{\varphi\in\mathfrak X}\|\mathbf G_\delta[\varphi]\|_{C^0(\overline\Omega)}\leq C_{\delta,s},
\end{equation*}
verifying Assumptions \ref{ass:prop_G1} and \ref{ass:prop_G2}. It remains to verify Assumption \ref{ass:prop_G3}.
\begin{proposition}[Continuity of the regularized ascent direction]\label{thm: conv T}
Let $(f_\tau)_\tau\subset\mathfrak X$ and $f\in\mathfrak X$ satisfy
\begin{equation*}
f_\tau\longrightarrow f\qquad\text{in }C^0(\overline\Omega)
\end{equation*}
as $\tau\to0$. Then
\begin{equation*}
\mathrm P_{\delta,s}[f_\tau^c]\to\mathrm P_{\delta,s}[f^c]\ \text{in }H^s(\Omega)\qquad\text{and} \qquad \mathbf G_\delta[f_\tau]\longrightarrow\mathbf G_\delta[f]\qquad\text{in }C^0(\overline\Omega).
\end{equation*}
\end{proposition}

\begin{proof}
Set
\begin{equation*}
P_\tau:=\mathrm P_{\delta,s}[f_\tau^c],\qquad P:=\mathrm P_{\delta,s}[f^c],\qquad u_\tau:=P_\tau-P.
\end{equation*}
By subtracting the Riesz formulation \eqref{eq: Hs Riesz representative}, for every $\mathsf h\in H^s(\Omega)$, we have that \(u_\tau\) satisfies
\begin{equation*}\langle u_\tau,\mathsf h\rangle_{H^s(\Omega)} =\left\langle\mathsf T_{f^c}\sharp\nu-\mathsf T_{f_\tau^c}\sharp\nu,\mathsf K_\delta \mathsf h\right\rangle_{\mathcal M(\overline\Omega)}.
\end{equation*}
Using the Lipschitz continuity of \(\mathsf K_\delta \mathsf h\), we bound
\begin{equation}\label{eq: Hs difference Riesz}
\begin{aligned}
\left|\langle u_\tau,\mathsf h\rangle_{H^s(\Omega)}\right| &\leq\int_{\overline\Omega}\left|(\mathsf K_\delta \mathsf h)\bigl(\mathsf T_{f^c}(y)\bigr)-(\mathsf K_\delta \mathsf h)\bigl(\mathsf T_{f_\tau^c}(y)\bigr)\right|\,\dd\nu(y)\\
&\leq\|\nabla\mathsf K_\delta \mathsf h\|_{C^0(\overline\Omega)}\|\mathsf T_{f^c}-\mathsf T_{f_\tau^c}\|_{L^1(\Omega;\nu)}\\
&\leq C_\delta\|\mathsf h\|_{H^s(\Omega)}\|\mathsf T_{f^c}-\mathsf T_{f_\tau^c}\|_{L^1(\Omega;\nu)},
\end{aligned}
\end{equation}
where the last inequality follows from Proposition \ref{prop: infty_bound}.

Taking $\mathsf h=u_\tau$ in \eqref{eq: Hs difference Riesz} yields
\begin{equation*}\label{eq: Hs energy estimate diff}
\|\mathrm P_{\delta,s}[f_\tau^c]-\mathrm P_{\delta,s}[f^c]\|_{H^s(\Omega)} \leq C_\delta\|\mathsf T_{f_\tau^c}-\mathsf T_{f^c}\|_{L^1(\Omega;\nu)}.
\end{equation*}
Another application of Proposition \ref{prop: infty_bound}, gives
\begin{equation}\label{eq: G continuity quantitative}
\|\mathbf G_\delta[f_\tau]-\mathbf G_\delta[f]\|_{C^0(\overline\Omega)} \leq C_\delta\|\mathsf T_{f_\tau^c}-\mathsf T_{f^c}\|_{L^1(\Omega;\nu)}.
\end{equation}

It remains to show that the right-hand side tends to zero. By  Proposition \ref{prop: pointwise conv T} we have that
\begin{equation*}
\mathsf T_{f_\tau^c}(y)\longrightarrow\mathsf T_{f^c}(y) \qquad \text{ for a.e. } y \in \Omega.
\end{equation*}
Since $\nu\ll\mathcal L^d$, this convergence holds for $\nu$-a.e. $y \in \Omega$. Moreover, all transport maps are uniformly bounded since they take values in the compact set $\overline\Omega$. Dominated convergence theorem then gives
\begin{equation*}
\|\mathsf T_{f_\tau^c}-\mathsf T_{f^c}\|_{L^1(\Omega;\nu)}\longrightarrow0.
\end{equation*}
The conclusion follows from \eqref{eq: G continuity quantitative}.
\end{proof}

Thus, Assumptions \ref{ass:prop_G1}--\ref{ass:prop_G3} are satisfied by the operator \eqref{eq:algo} and the results of \S\ref{sec: dyn} apply. In particular, Theorem \ref{thm: continuum limit dynamics - main} yields continuum limits $\overline\varphi,\overline\psi$ satisfying the evolution equations with a possibly nonzero restoration defect $\mathsf R_\delta$.

\begin{lemma}\label{lem: OT energy consistency}
For the ascent operator $\mathbf G_\delta[\varphi]=\mathsf K_\delta\mathrm P_{\delta,s}[\varphi^c]$, the limit in Lemma \ref{lem: energy consistency} satisfies
\begin{equation*}
\delta\mathscr E\bigl(\varphi;\mathbf G_\delta[\varphi]\bigr) = \|\mathrm P_{\delta,s}[\varphi^c]\|_{H^s(\Omega)}^2.
\end{equation*}
Furthermore, we have the property that for any $\varphi\in\mathfrak X$,
\begin{equation}\label{eq: zero diss iff optimal}
\mathrm P_{\delta,s}[\varphi^c]=0\quad\Longleftrightarrow\quad\mathsf T_{\varphi^c}\sharp\nu=\mu\quad\Longleftrightarrow\quad\varphi\text{ is an optimal Kantorovich potential for \eqref{max E in conv}}.
\end{equation}
\end{lemma}

\begin{proof}
Combining the first variation formula \eqref{eq:first var} in Theorem \ref{thm: grad flow} with the energy identity \eqref{eq: Riesz energy identity} in Proposition \ref{prop: existence uniqueness}, applied to $\sigma_{\varphi^c}=\mu-\mathsf T_{\varphi^c}\sharp\nu$, yields
\begin{equation*}
\delta\mathscr E\bigl(\varphi;\mathbf G_\delta[\varphi]\bigr)
=\left\langle\sigma_{\varphi^c},\mathsf K_\delta\mathrm P_{\delta,s}[\varphi^c]\right\rangle_{\mathcal M(\overline\Omega)}
=\|\mathrm P_{\delta,s}[\varphi^c]\|_{H^s(\Omega)}^2.
\end{equation*}
The first equivalence in \eqref{eq: zero diss iff optimal} follows directly from the nondegeneracy statement in Proposition \ref{prop: existence uniqueness}, while the second equivalence follows from Corollary \ref{cor: critical iff optimal}.
\end{proof}

\subsection{Qualitative Convergence Analysis}\label{sec:conv}

We now exploit the variational structure of the continuum limit to study its long-time convergence qualitatively. In the sequel, an $\omega$-limit point of a continuum trajectory $\overline\varphi$ is a function $\varphi_\infty\in C^0(\overline\Omega)$ for which there exists a sequence $t_n\to\infty$ such that
\begin{equation*}
\overline\varphi(t_n)\longrightarrow\varphi_\infty
\qquad\text{in }C^0(\overline\Omega).
\end{equation*}
The main result of this subsection is the following convergence theorem.

\begin{theorem}[Long-time behavior of the continuum dynamics]\label{thm:long_time_behavior}
Let $\overline\varphi\in C^{0,1}([0,\infty)\times\overline\Omega)$ be a continuum limit trajectory obtained in Theorem \ref{thm: continuum limit dynamics - main}, with $\mathbf G_\delta$ defined by \eqref{eq:algo}. Define the quantities
\begin{equation*}
\mathsf E(t):= \mathscr {E}(\overline\varphi(t)),\qquad \mathsf D(t):=\|\mathrm P_{\delta,s}[\overline\varphi^c(t)]\|_{H^s(\Omega)}^2\qquad \mathrm{for}\; t\geq0.
\end{equation*}
Then the following hold.
\begin{enumerate}[label=(\roman*)]
\item\label{item 1 in main} The dual energy is non-decreasing and globally Lipschitz in time and satisfies
\begin{equation}\label{eq: continuum EDI}
\mathsf E(b)- \mathsf E(a)\geq\int_a^b \mathsf D(r)\,\dd r
\end{equation}
for every $0\leq a\leq b$. In particular, \(\mathsf D\) is continuous on \([0,\infty)\) and
\begin{equation}\label{eq: differential continuum EDI}
\mathsf E'(t)\geq \mathsf D(t)\qquad \text{ for a.e. } t>0.
\end{equation}
\item\label{item 3 in main} The trajectory $\{\overline\varphi(t):t\geq0\}$ is precompact in $C^0(\overline\Omega)$. More precisely, for every sequence $t_n\to\infty$, there exist a subsequence, not relabeled, and $\varphi_\infty\in\mathfrak X$ such that
\begin{equation*}
\overline\varphi(t_n)\longrightarrow\varphi_\infty\qquad\text{in }C^0(\overline\Omega).
\end{equation*}
\item\label{item 4 in main} The energy and dissipation converge
\begin{equation*}
\mathsf E(t)\longrightarrow\mathscr E_* \qquad \text{and} \qquad \mathsf D(t) \to 0 \qquad \text{as }t\to\infty.
\end{equation*}
So every $\omega$-limit point $\varphi_\infty$ is an optimal Kantorovich potential.

\end{enumerate}
\end{theorem}

\begin{proof}[Proof of Theorem \ref{thm:long_time_behavior}]
We prove the three statements separately.

\noindent
\noindent\textbf{Step 1.} (\textit{Energy-dissipation inequality}). 
Lemma \ref{lem: energy consistency} and Lemma \ref{lem: OT energy consistency} give
\begin{equation*}
\mathsf E(b)- \mathsf E(a)\geq\int_a^b\delta\mathscr E\bigl(\overline\varphi(r);\mathbf G_\delta[\overline\varphi(r)]\bigr)\,\dd r=\int_a^b \mathsf D(r)\,\dd r
\end{equation*}
for every \(0\leq a\leq b\). This proves \eqref{eq: continuum EDI} and the monotonicity of \(\mathsf E\).

To prove the regularity of \(\mathsf E\), we note that the dual functional is also Lipschitz with respect to the uniform norm:
\begin{equation}\label{eq: E Lipschitz C0}
|\mathscr E(f)-\mathscr E(g)|\leq2\|f-g\|_{C^0(\overline\Omega)}.
\end{equation}
Since \(\bar \varphi\) is Lipschitz, this proves that \(\mathsf E\) is globally Lipschitz in time. Proposition \ref{thm: conv T} also gives continuity of \(\mathsf D\). Since \(\mathsf E\) is Lipschitz, it is differentiable for almost every \(t>0\). At every point of differentiability, \eqref{eq: continuum EDI} gives
\begin{equation*}
\frac{\mathsf E(t+\varepsilon)- \mathsf E(t)}{\varepsilon}\geq\frac{1}{\varepsilon}\int_t^{t+\varepsilon} \mathsf D(r)\,\dd r \qquad(\varepsilon>0).
\end{equation*}
Letting \(\varepsilon\downarrow0\) and using continuity of \(\mathsf D\), we obtain \(\mathsf E'(t)\geq \mathsf D(t)\) for almost every \(t>0\).

\textbf{Step 2} (\textit{Precompactness of the trajectory}). 
For every $t\geq0$, Theorem \ref{thm: continuum limit dynamics - main} gives $\overline\varphi(t)\in\mathfrak X$ and \eqref{eq: limit Lip estimate} in Proposition \ref{prop: interp 1} ensures that the trajectory is uniformly bounded and equi-Lipschitz on $\overline\Omega$.  Therefore, the trajectory is precompact in $C^0(\overline\Omega)$ by the Arzelà--Ascoli theorem.

Let $t_n\to\infty$. After extraction of a further subsequence (not relabeled) there exists a $\varphi_\infty \in C^{0}(\overline \Omega)$ such that
\begin{equation*}
\overline\varphi(t_n)\longrightarrow\varphi_\infty\qquad\text{in }C^0(\overline\Omega).
\end{equation*}
The zero-average condition passes to the limit, while stability of the double $c$-transform gives $\varphi_\infty^{cc}=\varphi_\infty$, which means that \(\varphi_\infty\) is $c$-concave. Thanks to the higher \(H^s\) regularity from Proposition \ref{prop:c-concave-frac_sobolev}, we may conclude that $\varphi_\infty\in\mathfrak X$. This proves item \ref{item 3 in main}.

\noindent\textbf{Step 3} (\textit{Long-time convergence}).
Taking $a=0$ in \eqref{eq: continuum EDI} and using $\mathscr E(\overline\varphi(t))\leq\mathscr E_*$ gives
\begin{equation}\label{eq: D integrable}
\int_0^t \mathsf D(r)\,\dd r\leq \mathsf E(t)- \mathsf E(0)\leq\mathscr E_*- \mathsf E(0)
\end{equation}
Thus, we have $\mathsf D\in L^1(0,\infty)$.

By Step 2, the set
\begin{equation*}
\mathcal K:=\overline{\{\overline\varphi(t):t\geq0\}}^{\,C^0(\overline\Omega)}
\end{equation*}
is compact and contained in $\mathfrak X$. By Proposition \ref{thm: conv T}, the map \(\varphi\mapsto\|\mathrm P_{\delta,s}[\varphi^c]\|_{H^s(\Omega)}^2\) is continuous on the compact set \(\mathcal K\) and is therefore uniformly continuous. Since \(t\mapsto\overline\varphi(t)\) is globally Lipschitz in \(C^0(\overline\Omega)\), \(\mathsf D\) is uniformly continuous on \([0,\infty)\).

We claim that
\begin{equation}
\label{eq: D tends zero}
\mathsf D(t)\longrightarrow0\qquad\text{as }t\to\infty.
\end{equation}
Otherwise, there exist \(\varepsilon>0\) and \(t_n\to\infty\) such that \(\mathsf D(t_n)\geq\varepsilon\). Uniform continuity provides \(\eta>0\), independent of \(n\), such that \(\mathsf D(r)\geq\varepsilon/2\) for \(r\in[t_n,t_n+\eta]\). Thus, we get a contradiction through the computation
\begin{equation*}
\frac{\varepsilon\eta}{2}\leq\int_{t_n}^{t_n+\eta} \mathsf D(r)\,\dd r\leq\int_{t_n}^{\infty} \mathsf D(r)\,\dd r\longrightarrow0.
\end{equation*}

Let \(\varphi_\infty\) be any \(\omega\)-limit point, and choose \(t_n\to\infty\) such that \(\overline\varphi(t_n,\cdot)\to\varphi_\infty\) in \(C^0(\overline\Omega)\). Continuity of the Riesz representatives (Proposition \ref{thm: conv T}) and \eqref{eq: D tends zero} give
\begin{equation*}
\|\mathrm P_{\delta,s}[\varphi_\infty^c]\|_{H^s(\Omega)}^2=\lim_{n\to\infty} \mathsf D(t_n)=0.
\end{equation*}
Lemma \ref{lem: OT energy consistency} implies that \(\varphi_\infty\) is an optimal Kantorovich potential. 

Finally, by item \ref{item 1 in main}, the map $t\mapsto\mathscr E(\overline\varphi(t))$ is non-decreasing and bounded above by $\mathscr E_*$, and therefore converges to some $\ell\leq\mathscr E_*$. Choose $t_n\to\infty$. By Step 2, after extraction of a subsequence (not relabeled), $\overline\varphi(t_n)\to\varphi_\infty$ for some $\omega$-limit point. Continuity of $\mathscr E$ and optimality of $\varphi_\infty$ give
\begin{equation*}
\mathsf E(t_n)\longrightarrow\mathscr E(\varphi_\infty)=\mathscr E_*.
\end{equation*}
Hence $\ell=\mathscr E_*$,  proving item \ref{item 4 in main}.
\end{proof}

Although Theorem \ref{thm:long_time_behavior} does not exclude the possibility of distinct $\omega$-limit points of the continuum trajectory $\overline\varphi$, every such point $\varphi_\infty$ is an optimal Kantorovich potential for the transport from $\mu$ to $\nu$. Recalling that $\overline\psi(t)=\mathscr C(\overline\varphi^c(t))$, the continuity of the $c$-transform and of the centering operator implies that $\psi_\infty:=\mathscr C(\varphi_\infty^c)$ is the corresponding $\omega$-limit point of $\overline\psi$. By symmetry of the cost, both $\varphi_\infty^c$ and $\psi_\infty$ are optimal Kantorovich potentials for the reverse transport from $\nu$ to $\mu$. Hence, by Theorem \ref{thm: plan - map} and its analogue with $\mu$ and $\nu$ interchanged, we have
\begin{equation*}
\mathsf T_{\varphi_\infty}=\mathsf T_{\mu \sto \nu}\qquad\mu\text{-a.e.},\qquad\text{and}\qquad\mathsf T_{\psi_\infty}=\mathsf T_{\varphi_\infty^c}=\mathsf T_{\nu \sto \mu}\qquad\nu\text{-a.e.}
\end{equation*}
Thus, despite the possible nonuniqueness of the $\omega$-limit points, all such points induce the same optimal transport maps. Moreover, since transport maps are invariant under addition of constants to the corresponding $c$-concave functions, we have
\begin{equation*}
\mathsf T_{\overline\psi(t)}=\mathsf T_{\overline\varphi^c(t)}\qquad\text{a.e. in }\Omega,\quad\forall\,t\geq0.
\end{equation*}
The following corollary establishes convergence of the forward and reverse transport maps along the entire continuum trajectory.

\begin{corollary}\label{cor: long time transport maps}
Let $\mathsf T_{\mu \sto \nu}$ and $\mathsf T_{\nu \sto \mu}$ denote the $\mu$-a.e. and $\nu$-a.e. unique optimal transport maps from $\mu$ to $\nu$ and from $\nu$ to $\mu$, respectively. Then, as $t\to\infty$,
\begin{equation*}
\mathsf T_{\overline\varphi(t)}\longrightarrow\mathsf T_{\mu \sto \nu}\quad\text{in }L^1(\Omega;\mu),\qquad\text{and}\qquad \mathsf T_{\overline\psi(t)}\longrightarrow\mathsf T_{\nu \sto \mu}\quad\text{in }L^1(\Omega;\nu).
\end{equation*}
\end{corollary}

\begin{proof}
Suppose, by contradiction, that the first convergence statement fails. Then there exist $\varepsilon>0$ and a sequence $t_n\to\infty$ such that
\begin{equation}\label{eq: map contradiction sequence}
\|\mathsf T_{\overline\varphi(t_n)}-\mathsf T_{\mu \sto \nu}\|_{L^1(\mu)}\geq\varepsilon\qquad\forall\,n.
\end{equation}
By Theorem \ref{thm:long_time_behavior}, the trajectory is precompact in $C^0(\overline\Omega)$, and hence, after extracting a subsequence (not relabeled),
\begin{equation*}
\overline\varphi(t_n)\longrightarrow\varphi_\infty\qquad\text{in }C^0(\overline\Omega)
\end{equation*}
for some $\omega$-limit point $\varphi_\infty$. As observed above, $\varphi_\infty$ is an optimal Kantorovich potential and satisfies $\mathsf T_{\varphi_\infty}=\mathsf T_{\mu \sto \nu}$, $\mu$-a.e. \, By Proposition \ref{prop: pointwise conv T} and the absolute continuity of $\mu$, we obtain
\begin{equation*}
\mathsf T_{\overline\varphi(t_n)}(x)\longrightarrow\mathsf T_{\varphi_\infty}(x)=\mathsf T_{\mu \sto \nu}(x)\qquad\text{for }\mu\text{-a.e. }x\in\overline\Omega.
\end{equation*}
Since all transport maps take values in the bounded set $\overline\Omega$, the dominated convergence theorem yields $\|\mathsf T_{\overline\varphi(t_n)}-\mathsf T_{\mu \sto \nu}\|_{L^1(\mu)}\longrightarrow0$, contradicting \eqref{eq: map contradiction sequence} and proving the first convergence statement.

The second convergence statement follows by the same argument. Indeed, the continuity of the $c$-transform (Proposition \ref{prop: stability}) and of the centering operator ensures that, along any subsequence for which $\overline\varphi(t_n)\to\varphi_\infty$ in $C^0(\overline\Omega)$, we have
\begin{equation*}
\overline\psi(t_n)=\mathscr C(\overline\varphi^c(t_n))\longrightarrow\mathscr C(\varphi_\infty^c)=\psi_\infty\qquad\text{in }C^0(\overline\Omega).
\end{equation*}
The conclusion  follows from Proposition \ref{prop: pointwise conv T}, the absolute continuity of $\nu$, the identity $\mathsf T_{\psi_\infty}=\mathsf T_{\nu \sto \mu}$, $\nu$-a.e., and the dominated convergence theorem.
\end{proof}

\subsection{Quantitative Convergence Rates} \label{sec: quantitative rates}

In the previous subsection, we have established qualitative convergence of the transport maps. Now we will use finer estimates to give quantitative convergence rates. The main idea is to work with the centered conjugate trajectory \(\overline{\psi}(t):=\mathscr C(\overline\varphi^c(t))\), whose continuum equation contains no restoration defect, and use some standard PDE tools to analyze the continuum limit.

In this subsection, we impose the following additional assumption, beyond those stated in \S\ref{subsec:assumptions}.
\begin{enumerate}[label=\normalfont (A\arabic*),ref=\normalfont (A\arabic*)]\setcounter{enumi}{4}
    \item\label{ass:bounded-densities} \emph{Densities.}
    Assume that $\mu=\rho_\mu\dd x$ and $\nu=\rho_\nu\dd x$, with
    \begin{equation*}
        0\leq\rho_\mu,\rho_\nu\leq M \qquad\text{a.e. in }\Omega
    \end{equation*}
    for some $M<\infty$. No positive lower bound on the densities is imposed.
\end{enumerate}

We start by describing some notation and quantities we will use in this subsection. Set
\begin{equation*}
\mathsf e(t):=\mathscr E_*-\mathscr E(\overline{\varphi}(t)), \qquad P(t):=\mathrm P_{\delta,s}[\overline\varphi^c(t)] = \mathrm P_{\delta,s}[\overline \psi (t)]  ,\qquad \mathsf D(t):=\|P(t)\|_{H^s(\Omega)}^2,
\end{equation*}
with $\overline{\varphi}(t)$ as defined in Theorem \ref{thm:long_time_behavior}. We also recall $\overline\psi(t)=\mathscr C(\overline{\varphi}^{c}(t))$  and  $\overline\varphi(t)=\mathscr C(\overline{\psi}^{c}(t))$.

Denote the optimal transport maps by \(\mathsf T_{\mu \sto \nu}\) and \(\mathsf T_{\nu \sto \mu}\), as in Corollary \ref{cor: long time transport maps}. 
We also denote the intermediate marginals by \(\lambda_t:=(\mathsf T_{\overline{\psi}(t)})\sharp\nu\), \(\eta_t:=(\mathsf T_{\overline\varphi(t)})\sharp\mu\).
For \(1\leq q<\infty\), recall the $q$-Wasserstein distance from \eqref{eq: wasserstein distance}. In the sequel, we will measure errors with the following quantities:
\begin{equation*}
\begin{aligned}
    \mathbb M_q(t)&:=\|\mathsf T_{\overline\varphi(t)}- \mathsf T_{\mu \sto \nu}\|_{L^q(\Omega;\mu)}+\|\mathsf T_{\overline{\psi}(t)}- \mathsf T_{\nu \sto \mu}\|_{L^q(\Omega;\nu)},\\
\mathbb W_q(t)&:=W_q(\nu,\eta_t)+W_q(\mu,\lambda_t).
\end{aligned}
\end{equation*}
We will establish convergence rates for these quantities which, by uniqueness of transport maps (see the discussion above Corollary \ref{cor: long time transport maps}), do not depend on the choice of optimal Kantorovich potentials.

Finally, in order to describe the rates, let \(\omega_h\) be the inverse-gradient modulus from Proposition \ref{prop: inverse gradient modulus}, and set
\begin{equation}
\label{eq:rates-common-parameters}
\kappa:=\frac{\alpha}{1+\alpha},\qquad \mathsf B_\delta(t):=\min\left\{\delta+\frac1{1+t} \, , \,\frac1{\log(2+t)}\right\}\qquad(t>0).
\end{equation}
The main theorem of this section is below.

\begin{theorem}[Quantitative Rates]\label{thm:mollified-Hs-rates}
Let \(0<\delta\leq\delta_0\), with \(\delta_0\) as in Definition \ref{def: transversal_mapping}. There is a constant \(C_s>0\), independent of \(t\) and \(\delta\), such that, for every \(t>0\),
\begin{equation}
\label{eq:energy and maps-rate}
\mathsf e(t)\leq C_s \mathsf B_\delta(t).
\end{equation}
More generally, for every \(1\leq q<\infty\),
\begin{equation}
\label{eq:rates-general-Lq-maps}
\mathbb W_q(t)\leq\mathbb M_q(t)\leq C_{s,q}[\,\omega_h(C_s \mathsf B_\delta(t)^\kappa)\,]^{1/q}.
\end{equation}
All constants depend only on the fixed problem data and the displayed indices.
\end{theorem}

Before we prove this theorem, we need some additional results. The first one allows us to approximate the Lipschitz test functions in the Kantorovich--Rubinstein duality by suitable polynomials. This is a standard approach to obtaining upper bounds on Wasserstein metrics (see \cite{kongvaliant,rigolletweed}). However, since our regularized Riesz problem requires test functions of the form \(\mathsf K_\delta w\), we have to modify the argument to ensure the approximants can be constructed in this form. This lemma is a key ingredient in obtaining a logarithmic rate that is independent of the mollification scale \(\delta\).

\begin{lemma}[Quantitative approximation by mollified functions]\label{lem:quantitative-mollified-approximation}
Let $\delta_0$ be as in Definition \ref{def: transversal_mapping}. For every $0<\delta\leq\delta_0$, Lipschitz function $f:\overline \Omega\subset \mathbb R^d\to\mathbb R$, and integer $N\ge d$, there exists $w_{\delta,N}\in C^\infty(\overline\Omega)$ with zero mean such that
\begin{equation}
\label{eq:quantitative-mollified-approximation}
\|\mathscr C(f)-\mathscr C(\mathsf K_\delta w_{\delta,N})\|_{L^\infty(\Omega)}\leq\frac{C}{N}\operatorname{Lip}(f),\qquad
\|w_{\delta,N}\|_{H^s(\Omega)}\leq Ce^{cN}\operatorname{Lip}(f),
\end{equation}
where $C,c>0$ are constants independent of $\delta,N,f$.
\end{lemma}

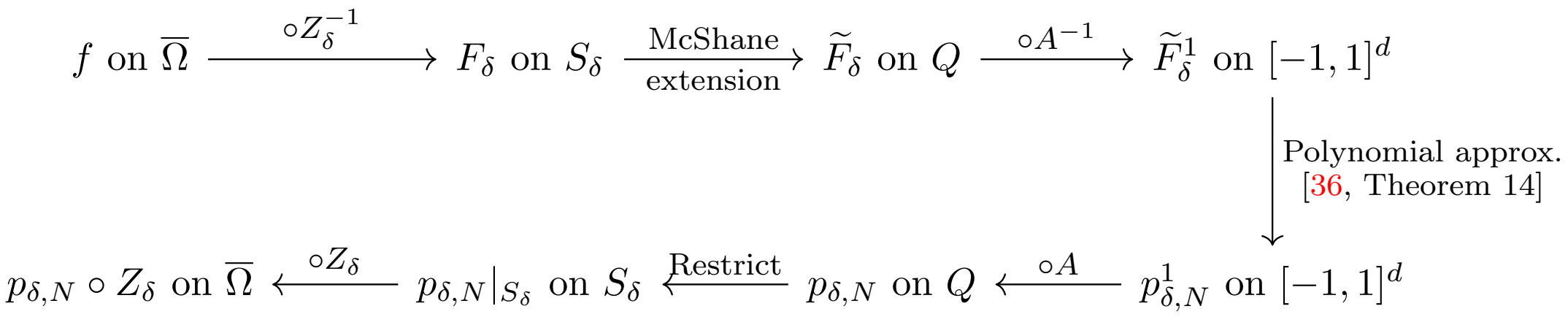
\begin{figure}[htbp]
\centering
\begin{tikzcd}[
    column sep=3em,
    row sep=3.5em,
    cells={nodes={font=\small}}
]
f\ \text{on }\overline\Omega
    \arrow[r, "\circ Z_\delta^{-1}"]
&
F_\delta\ \text{on }S_\delta
    \arrow[r, "\text{McShane}", "\text{extension}"']
&
\widetilde F_\delta\ \text{on }Q
    \arrow[r, "\circ A^{-1}"]
&
\widetilde F_\delta^1\ \text{on }[-1,1]^d
    \arrow[d, "\substack{\text{Polynomial approx.}\\\text{\cite[Theorem 14]{korda2025convergence}}}"]
\\
p_{\delta,N}\circ Z_\delta\ \text{on }\overline\Omega
&
p_{\delta,N}|_{S_\delta}\ \text{on }S_\delta
    \arrow[l, "\circ Z_\delta"']
&
p_{\delta,N}\ \text{on }Q
    \arrow[l, "\text{Restrict}"']
&
p_{\delta,N}^1\ \text{on }[-1,1]^d
    \arrow[l, "\circ A"']
\end{tikzcd}
\caption{Outline of the construction in Lemma \ref{lem:quantitative-mollified-approximation}. The map $A$ is an affine rescaling from $Q$ onto \([-1,1]^d\). 
}
\label{fig:mollified-approximation-diagram}
\end{figure}

As illustrated in Figure \ref{fig:mollified-approximation-diagram}, the construction consists of transferring $f$ to a fixed reference cube, approximating it by a polynomial, and pulling the approximation back to $\Omega$, where it is realized through the mollification operator.

\begin{proof}
Since $\mathscr C(f)$ and $\operatorname{Lip}(f)$ are invariant under the addition of constants to $f$, we may assume that $\int_\Omega f\,\dd x=0$. Write $L:=\operatorname{Lip}(f)$. By this normalization, we have\begin{equation*}
|f(x)|=\left|\frac{1}{|\Omega|}\int_\Omega(f(x)-f(y))\,\dd y\right|\leq\frac{L}{|\Omega|}\int_\Omega|x-y|\,\dd y\leq L\operatorname{diam}(\Omega), \qquad \forall\, x\in\overline\Omega.
\end{equation*}
This gives the uniform bound
\begin{equation}\label{eq:oscillation_f}
\|f\|_{L^\infty(\Omega)}\leq L\operatorname{diam}(\Omega).
\end{equation}
\noindent
    \textbf{Step 1} (\textit{Rescaling and Lipschitz extension}). 
    Recall from Definition \ref{def: transversal_mapping} that, for every $0<\delta\leq\delta_0$, the shrinking map $\vartheta_\delta$ satisfies $\vartheta_\delta(\overline\Omega)\subset\Omega$ and the uniform bi-Lipschitz estimate \eqref{eq:shrinking-map-lipschitz}.
    Define the scaling map
    \begin{equation*}
    Z_\delta(x):=(e^{\vartheta_{\delta,1}(x)},\ldots,e^{\vartheta_{\delta,d}(x)}),\qquad S_\delta:=Z_\delta(\overline\Omega),
    \end{equation*}
    where $\vartheta_{\delta,i}$ denotes the $i$-th component of $\vartheta_{\delta}$.
    Since $\vartheta_\delta(\overline\Omega)\subset\Omega$ and $\Omega$ is bounded, there exists a fixed cube $Q:=[a,b]^d\subset(0,\infty)^d$, independent of $\delta$, such that $S_\delta\subset Q$. Moreover, the componentwise exponential map and its inverse are bi-Lipschitz on the relevant bounded sets, with constants independent of $\delta$. Combined with \eqref{eq:shrinking-map-lipschitz}, this shows that $Z_\delta:\overline\Omega\to S_\delta$ is bi-Lipschitz, with
    \begin{equation*}
    \operatorname{Lip}(Z_\delta)+\operatorname{Lip}(Z_\delta^{-1})\leq C.
    \end{equation*}
    Therefore, the function $F_\delta:=f\circ Z_\delta^{-1}$ is well-defined on $S_\delta$ and satisfies
    \begin{equation*}
    \|F_\delta\|_{L^\infty(S_\delta)}+\operatorname{Lip}(F_\delta)\leq CL,
    \end{equation*}
    where we also used \eqref{eq:oscillation_f}. By the McShane extension theorem \cite{mcshane1934extension}, $F_\delta$ admits a Lipschitz extension $\widetilde F_\delta$ to $Q$ such that
    \begin{equation*}
    \|\widetilde F_\delta\|_{L^\infty(Q)}+\operatorname{Lip}(\widetilde F_\delta)\leq CL,
    \end{equation*}
    with $C$ independent of $\delta, N, $ and $f$.

\noindent
    \textbf{Step 2} (\textit{Polynomial approximation}).  Let \(\widetilde F^1_\delta\) be the rescaled version of \(\widetilde F_\delta\) after the affine rescaling of \(Q\) onto \([-1,1]^d\). Now we are in the setting to apply \cite[Theorem 14]{korda2025convergence} with coordinate degrees \(m_i=\lfloor N/d\rfloor\). Since \(N\geq d\), we have \(\lfloor N/d\rfloor\geq N/(2d)\). This gives a polynomial \(p^1_{\delta,N}\) of total degree at most \(N\) satisfying
\begin{equation}
    p^1_{\delta,N}(z)=\sum_{|k|_1\leq N}a^1_{\delta,N,k}z^k,\qquad \|\widetilde F^1_\delta-p^1_{\delta,N}\|_{L^\infty([-1,1]^d)}\leq\frac{CL}{N},\qquad \operatorname{Lip}(p^1_{\delta,N})\leq CL.
\end{equation}
Here and below, the sums are over multi-indices \(k\in\mathbb N_0^d\) and \(|k|_1\) denotes the \(\ell^1\) norm. In particular, we also have the estimate \(\|p^1_{\delta,N}\|_{L^\infty([-1,1]^d)}\leq CL\).

Now we wish to bound the coefficients. By \cite[Lemma 1]{korda2017convergence},
\begin{equation*}
    \max_{|k|_1\leq N}\frac{|a^1_{\delta,N,k}|}{\binom{|k|_1}{k}}\le3^{N+1}\|p^1_{\delta,N}\|_{L^\infty([-1,1]^d)},
\end{equation*}
where \(\binom{|k|_1}{k}:=|k|_1!/(k_1!\cdots k_d!)\). Summing over the multiindices and using \(\sum_{|k|_1=j}\binom{j}{k}=d^j\), we obtain
\begin{equation}
    \sum_{|k|_1\leq N}|a^1_{\delta,N,k}|\le3^{N+1}\|p^1_{\delta,N}\|_{L^\infty([-1,1]^d)}\sum_{j=0}^N d^j\leq Ce^{cN}L,
\end{equation}
with \(C,c\) independent of \(\delta\), \(N\), and \(f\).

Finally, let \(p_{\delta,N}\) denote the polynomial obtained by rescaling \(p^1_{\delta,N}\) back to \(Q\). Since \(Q\) is fixed, the effects of the rescaling can be absorbed into \(C\) and \(c\), which remain independent of \(\delta\), \(N\), and \(f\). This yields
\begin{equation}
    \label{eq:mollified-polynomial-approximation}
    p_{\delta,N}(z)=\sum_{|k|_1\leq N}a_{\delta,N,k}z^k,\qquad \|\widetilde F_\delta-p_{\delta,N}\|_{L^\infty(Q)}\leq\frac{CL}{N},\qquad \operatorname{Lip}(p_{\delta,N})\leq CL,
\end{equation}
and
\begin{equation}
    \label{eq:mollified-polynomial-coefficients}
    \sum_{|k|_1\leq N}|a_{\delta,N,k}|\leq Ce^{cN}L.
\end{equation}

\noindent
\textbf{Step 3} (\textit{Realization of Approximant by Mollifier}). We use the action of $\mathsf K_\delta$ on real exponentials to construct the desired approximation. The change of variables \(Z_\delta\) was chosen precisely so that each monomial in our polynomial approximation becomes such an exponential, \(Z_\delta(x)^k=e^{k\cdot\vartheta_\delta(x)}\), so that
\begin{equation}
    p_{\delta,N}(Z_\delta(x))=\sum_{|k|_1\leq N}a_{\delta,N,k}e^{k\cdot\vartheta_\delta(x)}.
\end{equation}
We will realize each term in this finite sum as the Ern-Guermond mollification of a suitable multiple of \(e^{k\cdot x}\). For this purpose, define \(m_\delta(k):=\int_{B(0,1)}\rho(z)e^{\delta r k\cdot z}\,\dd z\), where \(r\) is the fixed radius parameter in \eqref{def: mollification}. Directly from the definition of \(\mathsf K_\delta\), we obtain
\begin{equation}
    \label{eq:mollified-exponential-identity}
    \mathsf K_\delta(e^{k\cdot(\,\cdot\,)})(x) =\int_{B(0,1)}\rho(z)e^{k\cdot(\vartheta_\delta(x)+\delta r z)}\,\dd z =m_\delta(k)e^{k\cdot\vartheta_\delta(x)}.
\end{equation}
Thus, \(m_\delta(k)\) is taking the role of a multiplier associated with the Ern-Guermond mollification, and these multipliers cannot vanish. Since \(|z|\le1\), positivity and normalization of \(\rho\) give
\begin{equation}\label{eq:multiplier_bound}
    e^{-\delta r|k|}\leq m_\delta(k)\leq e^{\delta r|k|}.
\end{equation}
In particular, for \(0<\delta\leq \delta_0\) and \(|k|_1\leq N\), we have \(m_\delta(k)^{-1}\leq e^{\delta_0 rN}\), and so we can invert this multiplier at an exponential cost in \(N\).

We now define
\begin{equation}
    \label{eq:mollified-approximant-construction}
    w_{\delta,N}:=\mathscr C\left(\sum_{|k|_1\leq N}\frac{a_{\delta,N,k}}{m_\delta(k)}e^{k\cdot(\,\cdot\,)}\right).
\end{equation}
This function is smooth and has mean zero. Applying \eqref{eq:mollified-exponential-identity} term by term yields
\begin{equation}
    \mathscr C(\mathsf K_\delta w_{\delta,N}) =\mathscr C\left(\sum_{|k|_1\leq N}a_{\delta,N,k}e^{k\cdot\vartheta_\delta}\right) =\mathscr C(p_{\delta,N}\circ Z_\delta).
\end{equation}

Since \(\mathscr C (f)=f\) and \(f=F_\delta\circ Z_\delta\), the bound \(\|\mathscr C (g)\|_{L^\infty(\Omega)}\le2\|g\|_{L^\infty(\Omega)}\) and \eqref{eq:mollified-polynomial-approximation} imply
\begin{equation}
    \|f-\mathscr C(\mathsf K_\delta w_{\delta,N})\|_{L^\infty(\Omega)} \le2\|F_\delta-p_{\delta,N}\|_{L^\infty(S_\delta)} \leq\frac{CL}{N}.
\end{equation}

It remains to control the norm of the preimage \(w_{\delta,N}\). Choose \(R>0\) such that \(\overline\Omega\subset B(0,R)\). Since \(1\leq s<2\) we can bound
\begin{equation*}
    \|e^{k\cdot(\,\cdot\,)}\|_{H^s(\Omega)} \leq C_s\|e^{k\cdot(\,\cdot\,)}\|_{H^2(\Omega)} \leq C_s(1+|k|)^2e^{R|k|}.
\end{equation*}
Combining this estimate with the boundedness of \(\mathscr C\) on \(H^s(\Omega)\), \eqref{eq:multiplier_bound}, and \eqref{eq:mollified-polynomial-coefficients}, we obtain
\begin{equation}
\begin{aligned}
    \|w_{\delta,N}\|_{H^s(\Omega)} 
    & \leq C_s\sum_{|k|_1\leq N}|a_{\delta,N,k}|m_\delta(k)^{-1}(1+|k|)^2e^{R|k|} \\
    & \leq C_s(1+N)^2e^{(R+\delta_0 r)N}\sum_{|k|_1\leq N}|a_{\delta,N,k}| \; \leq \; Ce^{cN}L.
\end{aligned}
\end{equation}
In the last inequality, we absorb the lower-order factor \((1+N)^2\) into the exponential by enlarging \(C\) and \(c\). These constants remain independent of \(\delta\), \(N\), and \(f\). Together with the approximation estimate, this proves \eqref{eq:quantitative-mollified-approximation}.
\end{proof}

We next bound the error of the contact maps of an arbitrary $c$-concave potential by its dual energy gap, for every cost satisfying \ref{ass:cost}–\ref{ass:holder-cost} and under only the upper density bounds \ref{ass:bounded-densities}. We use it to convert convergence rates for the energy gap into rates for the transport maps. We refer to \S \ref{sec:main-results} for a comparison with related stability results.  

Let $\varphi_*$ be any centered optimal Kantorovich potential and set $\psi_* := \mathscr C (\varphi_*^c)$.
Recall that, by Theorem \ref{thm: plan - map} and its analogue with $\mu$ and $\nu$ interchanged, $\mathsf T_{\varphi_*}=\mathsf T_{\mu\sto\nu},\,\mu\text{-a.e.}$  and $\mathsf T_{\psi_* }=\mathsf T_{\nu\sto\mu},\,\nu\text{-a.e.}$
\begin{theorem}[Stability of Transport Maps]\label{thm:rates-static-contact-gap}
Every centered conjugate pair $\varphi=\mathscr C(\psi^c)$, $\psi=\mathscr C(\varphi^c)$, with energy gap $\mathsf e:=\mathscr E_*-\mathscr E(\varphi)$, satisfies
\begin{equation}\label{eq:rates-static-gradient-distance}
\|\nabla\varphi-\nabla\varphi_*\|_{L^1(\Omega,\mu)}+\|\nabla\psi-\nabla\psi_*\|_{L^1(\Omega,\nu)}\leq C\mathsf e^\kappa
\end{equation}
and
\begin{equation}\label{eq:rates-static-map-distance}
\|\mathsf T_\varphi-\mathsf T_{\varphi_*}\|_{L^1(\Omega,\mu)}+\|\mathsf T_\psi-\mathsf T_{\psi_*}\|_{L^1(\Omega,\nu)}\leq2\omega_h(C\mathsf e^\kappa).
\end{equation}
The constant $C$ depends only on the standing data and the bound $M$ in Assumption \ref{ass:bounded-densities}.
\end{theorem}

The proof proceeds in two stages. First, we use the duality defect and finite-difference estimates, together with the regularity of the cost and the gradient translation bounds, to control the difference between the gradients of the given and optimal Kantorovich potentials. Optimizing the finite-difference scale yields the exponent $\kappa=\alpha/(1+\alpha)$. We then pass from gradient stability to transport-map stability using the inverse-gradient modulus $\omega_h$ (Proposition \ref{prop: inverse gradient modulus}) and Jensen's inequality.

\begin{proof}
Choose \(0<\ell_0< \operatorname{dist}(\operatorname{supp} \nu,\partial\Omega)\). Fix a unit coordinate vector \(e_j\) and take \(0<\ell<\ell_0\). Define
\begin{equation*}
    v_j(y):=\partial_2 c(\mathsf T_{\nu \sto \mu}(y),y)\cdot e_j =-\partial_jh(\mathsf T_{\nu \sto \mu}(y)-y),
\end{equation*}
where \(\partial_2 c\) denotes differentiation of $c(\cdot,\cdot)$ with respect to the second argument, with the first argument held fixed.

For each \(y\in\operatorname{supp}\nu\), the choice of $\ell_0$ gives \(y\pm\ell e_j \in \Omega\). Let \(g\) be the duality defect for the $c$-concave function \(\psi\)
\begin{equation}\label{eq:duality_defect}
    g(y) := c(\mathsf T_{\nu \sto \mu}(y),y)- \psi^c(\mathsf T_{\nu \sto \mu}(y))-\psi(y)\geq 0.
\end{equation}
Using that \(\psi=(\psi^c)^c\), we may bound
\begin{align*}
        \psi(y\pm\ell e_j) &\leq c(\mathsf T_{\nu \sto \mu}(y),y\pm\ell e_j)-\psi^c(\mathsf T_{\nu \sto \mu}(y))\\
        &= c(\mathsf T_{\nu \sto \mu}(y),y)-\psi^c(\mathsf T_{\nu \sto \mu}(y)) + h(\mathsf T_{\nu \sto \mu}(y)-(y\pm\ell e_j))-h(\mathsf T_{\nu \sto \mu}(y)-y)\\
        &\leq c(\mathsf T_{\nu \sto \mu}(y),y)-\psi^c(\mathsf T_{\nu \sto \mu}(y)) \pm\ell v_j(y)+C\ell^{1+\alpha}\\
        &=\psi(y)+g(y)\pm\ell v_j(y)+C\ell^{1+\alpha},
\end{align*}
where we have used the \(C^{1,\alpha}\) regularity of \(h\) in the inequality.

Rearranging the \(\pm\) terms to look like difference quotients gives the inequalities
\begin{equation}
\label{eq:rates-contact-difference-quotients}
    \begin{aligned}
        \frac{\psi(y+\ell e_j)-\psi(y)}{\ell} &\leq v_j(y)+\frac{g(y)}{\ell}+C\ell^\alpha,\\
        \frac{\psi(y)-\psi(y-\ell e_j)}{\ell} &\geq v_j(y)-\frac{g(y)}{\ell}-C\ell^\alpha.
    \end{aligned}
\end{equation}
Writing $E_\pm(y):=\psi(y\pm\ell e_j)-\psi(y)\mp\ell\partial_j\psi(y)$, the two inequalities in \eqref{eq:rates-contact-difference-quotients} give
\begin{equation}\label{eq:pointwise_difference_ineq}
|\partial_j\psi(y)-v_j(y)|\leq\frac{g(y)}\ell+C\ell^\alpha+\frac{|E_+(y)|+|E_-(y)|}\ell.
\end{equation}
On the other hand, since \(\psi\) is $c$-concave and thus Lipschitz, we may use the fundamental theorem of calculus and Fubini's theorem to obtain
\begin{equation}
        \label{eq:fund_fubini}
        \int_{\operatorname{supp}\nu} \left|E_{\pm}(y)\right|\,\dd \nu(y)\leq \int_0^\ell\int_{\operatorname{supp}\nu} |\partial_j\psi(y\pm r e_j)-\partial_j\psi(y)| \,\dd \nu(y)\,\dd r.
\end{equation}
Using that \(\nu\) is a measure with bounded density, and the first estimate in \eqref{eq:conjugate-gradient-translation}, we may chain \eqref{eq:fund_fubini} to get
\begin{equation}\label{eq:integrated_E_estimate}
        \int_{\operatorname{supp}\nu} \bigl|E_{\pm}(y)\bigr|\,\dd \nu(y)\leq \int_0^\ell\int_{\operatorname{supp}\nu} |\partial_j\psi(y\pm r e_j)-\partial_j\psi(y)| \,\dd \nu(y)\,\dd r
        \leq C\int_0^\ell r^\alpha\,\dd r \leq C\ell^{1+\alpha}.
\end{equation}
Integrating \eqref{eq:pointwise_difference_ineq} against $\nu$, summing over the coordinate directions, and using \eqref{eq:integrated_E_estimate} gives
\begin{equation*}
    \int_\Omega |\partial_2 c(\mathsf T_{\nu \sto \mu}(y),y)-\nabla\psi(y)|\,\dd \nu(y) \leq C\left(\frac{\mathsf g}{\ell}+\ell^\alpha\right), \qquad \text{where} \quad \mathsf g := \int_\Omega g(y)\dd\nu(y).
\end{equation*}
The left-hand side is independent of \(\ell\), so we may optimize over \(0<\ell<\ell_0\). If \(0<\mathsf g<\ell_0^{1+\alpha}\), choose \(\ell=\mathsf g^{1/(1+\alpha)}\). If \(\mathsf g=0\), letting \(\ell\downarrow0\) shows that the left-hand side vanishes.

If \(\mathsf g\geq\ell_0^{1+\alpha}\), the uniform bounds on the cost and $c$-concave gradients by Theorem \ref{thm: c conc prop} (i) together with \(\nu(\Omega)=1\), give
\begin{equation*}
    \int_\Omega |\partial_2 c(\mathsf T_{\nu \sto \mu}(y),y)-\nabla\psi(y)|\,\dd \nu(y) \leq C \leq C\ell_0^{-\alpha}\mathsf g^\kappa.
\end{equation*}
Thus, after increasing \(C\) to absorb the dependence on \(\ell_0\), the following estimate holds in all cases:
\begin{equation*}
    \int_\Omega |\partial_2 c(\mathsf T_{\nu \sto \mu}(y),y)-\nabla\psi(y)|\,\dd \nu(y) \leq C\mathsf g^\kappa.
\end{equation*}

By the contact-gradient identity \eqref{eq:contact-gradient-second}, applied to the optimal conjugate pair, and since $\nu\ll\mathcal L^d$, we have
\begin{equation*}
\nabla\psi_*(y)=\partial_2c(\mathsf T_{\nu \sto \mu}(y),y)\qquad\text{for $\nu$-almost every }y.
\end{equation*}
Moreover, since $(\mathsf T_{\nu \sto \mu})\sharp\nu=\mu$ and the corresponding transport plan is optimal, the integrated duality defect satisfies
\begin{equation*}
\begin{aligned}
\mathsf g
&=\int_\Omega\bigl[c(\mathsf T_{\nu \sto \mu}(y),y)-\psi^c(\mathsf T_{\nu \sto \mu}(y))-\psi(y)\bigr]\,\dd\nu(y)\; =\mathscr E_*-\mathscr E(\psi^c) =\mathscr E_*-\mathscr E(\varphi) =\mathsf e.
\end{aligned}
\end{equation*}
Therefore we have
\begin{equation*}
\|\nabla\psi-\nabla\psi_*\|_{L^1(\Omega,\nu)}\leq C\mathsf e^\kappa.
\end{equation*}
Repeating the argument with $\mu$, $\varphi$, and $\mathsf T_{\mu\sto\nu}$ gives the corresponding estimate for $\nabla\varphi-\nabla\varphi_*$, completing the proof of \eqref{eq:rates-static-gradient-distance}.

To get the stability estimate on the transport maps, the definition of the transport maps and the definition of \(\omega_h\) imply
\begin{equation*}
    |\mathsf T_{\nu \sto \mu}(y)-\mathsf T_\psi(y)| \leq \omega_h\bigl(|\partial_2 c(\mathsf T_{\nu \sto \mu}(y),y)-\nabla\psi(y)|\bigr).
\end{equation*}
Integrating and using the concavity of \(\omega_h\) to apply Jensen's inequality, we obtain
\begin{equation}
    \begin{aligned}
        \int_\Omega|\mathsf T_{\nu \sto \mu}-\mathsf T_\psi|\,\dd \nu &\leq \omega_h\left( \int_\Omega |\partial_2 c(\mathsf T_{\nu \sto \mu}(y),y)-\nabla\psi(y)|\,\dd \nu(y) \right)\\
        &\leq\omega_h(C\mathsf e^\kappa).
    \end{aligned}
\end{equation}
The second estimate \eqref{eq:rates-static-map-distance} is proven by repeating the argument with measure \(\mu\), transport map \(\mathsf T_{\mu \sto \nu}\), and the given $c$-concave function \(\varphi\).
\end{proof}

We now have all the ingredients to prove the main theorem. As outlined in the introduction, the argument follows an HED-type strategy based on the classical convex gradient-flow estimates of Br\'ezis \cite[Chap. III, \S 3]{brezis1973ope}
and developed by Otto and Westdickenberg for the nonconvex Cahn--Hilliard equation \cite[\S 1.2, Lemmas 1.3--1.5]{otto2014relaxation}. Here $H$, $E$, and $D$ denote a squared distance to equilibrium, the energy gap, and the dissipation, respectively. In our setting, 
these quantities correspond to
\begin{equation*}
\mathsf H_s(t):=\|\varphi_*-\overline\varphi(t)\|_{H^s(\Omega)}^2,\qquad
\mathsf e(t):=\mathscr E_*-\mathscr E(\overline\varphi(t)),\qquad
\mathsf D(t):=\|\mathrm P_{\delta,s}[\overline\varphi^c(t)]\|_{H^s(\Omega)}^2
\end{equation*}
where $\varphi_*$ is a fixed centered optimal Kantorovich potential.

\begin{proof}[Proof of Theorem \ref{thm:mollified-Hs-rates}]
\noindent\\
    \textbf{Step 1} (\textit{Energy gap bounds}). 
    We first estimate the energy gap at a fixed time. Let $\varphi_* \in \mathfrak X$ be an optimal Kantorovich potential and define 
    \begin{equation*}
       f_t:= \varphi_*-\overline\varphi(t) \qquad \text{and}\qquad \sigma_t:=\mu-(\mathsf T_{\overline\varphi^c(t)})\sharp\nu.
    \end{equation*}
    Testing the $c$-transform defining \(\varphi_*^c\) at \(\mathsf T_{\overline\varphi^c(t)}(y)\) gives
    \begin{align*}
        \varphi_*^c(y)-\overline\varphi^c(t,y) &\leq c(\mathsf T_{\overline\varphi^c(t)}(y),y)-\varphi_*(\mathsf T_{\overline\varphi^c(t)}(y))-\overline\varphi^c(t,y)\\
        &=-f_t(\mathsf T_{\overline\varphi^c(t)}(y)),
    \end{align*}
    where the equality uses $\overline\varphi^c(t,y)=c(\mathsf T_{\overline\varphi^c(t)}(y),y)-\overline\varphi(t,\mathsf T_{\overline\varphi^c(t)}(y))$, which holds for $\nu$-a.e. $y$ by Remark \ref{rmk: infimum in c transform}.
    So we can bound the dual energy gap by
    \begin{equation*}
        \mathsf e(t) = \int_\Omega f_t\,\dd \mu +\int_\Omega(\varphi_*^c(y)-\overline\varphi^c(t,y))\,\dd \nu \leq \langle\sigma_t,f_t\rangle 
    \end{equation*}

\noindent
    \textbf{Step 2} (\textit{The differential inequality bound}).  Since \(\|\sigma_t\|_{\mathcal M}\leq2\), the Riesz identity \eqref{eq: regularized Riesz problem} gives
    \begin{equation}
        \label{eq:rates-static-energy-comparison}
        \begin{aligned}
            \mathsf e(t) &\leq \langle\sigma_t,f_t -\mathsf K_\delta f_t\rangle + \langle\sigma_t,\mathsf K_\delta f_t\rangle\\
            &\leq \langle\sigma_t,f_t-\mathsf K_\delta f_t\rangle +\langle P(t),f_t \rangle_{H^s}\\
            &\leq 2\|f_t-\mathsf K_\delta f_t\|_\infty +\|f_t\|_{H^s}\sqrt{\mathsf D(t)}.
        \end{aligned}
    \end{equation}
By Proposition \ref{prop:c-concave-frac_sobolev} and the uniform Lipschitz bounds on $c$-concave functions, there exists $M_s>0$ such that $\|f_t\|_{H^s(\Omega)}\leq M_s$ and $\operatorname{Lip}(f_t)\leq2L_c$ for every $t\geq0$. 
The mollification estimate \eqref{eq: Kdelta uniform approximation}, together with the uniform Lipschitz bound on $f_t$, yields
\begin{equation*}
\|f_t-\mathsf K_\delta f_t\|_{L^\infty(\Omega)}\leq C\delta\|\nabla f_t\|_{L^\infty(\Omega)}\leq C\delta,
\end{equation*}
where $C$ is independent of $t$ and $\delta$. Substituting into \eqref{eq:rates-static-energy-comparison}, we obtain a constant $a>0$ such that
\begin{equation}\label{eq:mollified-continuum-energy-coercivity}
\mathsf e(t)\leq a\delta+M_s\sqrt{\mathsf D(t)}.
\end{equation}
Define $g(t):=(\mathsf e(t)-a\delta)_+$. Theorem \ref{thm:long_time_behavior} gives that \(\mathsf e\) is Lipschitz, \(\mathsf e\geq0\), and $-\mathsf e'(t) \geq \mathsf D(t)$. This implies $g$ is Lipschitz and $g(t)\leq M_s\sqrt{\mathsf D(t)}$, so $\mathsf D(t)\geq g(t)^2/M_s^2$. On $\{g>0\}$, we have $g'=\mathsf e'$ almost everywhere, while $g'=0$ almost everywhere on $\{g=0\}$. Hence, using $-\mathsf e'\geq\mathsf D$, we conclude that
\begin{equation*}
g'(t)\leq-\frac{g(t)^2}{M_s^2}\qquad\text{for a.e. }t>0.
\end{equation*}

To solve this differential inequality, define
\begin{equation*}
    z(t):=\frac{M_s^2g(0)}{M_s^2+t g(0)}.
\end{equation*}
Then \(z'=-M_s^{-2}z^2\) and \(z(0)=g(0)\). Since \(g'\leq-M_s^{-2}g^2\), the function \(w:=(g-z)_+\) satisfies
\begin{equation*}
    w'\leq-\frac{g+z}{M_s^2}w \qquad w(0)=0.
\end{equation*}
Since $g,z,w\geq0$, we also have $-\frac{g+z}{M_s^2}w\leq 0$, and thus we must have \(w\equiv0\). We conclude that for every \(t>0\),
\begin{align*}
    \mathsf e(t)&\leq a\delta+\frac{M_s^2g(0)}{M_s^2+t g(0)}\\
    &\leq a\delta+\frac{\max\{g(0),M_s^2\}}{1+t}\;
    \leq C_s\left(\delta+\frac{1}{1+t}\right),
\end{align*}
where the last inequality uses the uniform bound on the initial energy gap.

\noindent
\textbf{Step 3} (\textit{Wasserstein bound}). Since \(f_t\) is centered and has a uniform Lipschitz constant, we have the alternative bound
\begin{equation*}
    \begin{aligned}
        \mathsf e(t) &\leq\langle\sigma_t,f_t\rangle\\
        &\leq C \sup
        \left\{\langle\sigma_t,\zeta\rangle\,:\,  \zeta\in\operatorname{Lip}(\overline\Omega),\ \operatorname{Lip}(\zeta)\leq1,\, \fint_\Omega\zeta\,\dd x=0\right\}\;
        = C \,W_1(\mu,\lambda_t),
    \end{aligned}
\end{equation*}
where \(\lambda_t:=(\mathsf T_{\overline\varphi^c(t)})\sharp\nu\).

We apply Lemma \ref{lem:quantitative-mollified-approximation} for each integer \(N\geq d\) to obtain an approximant \(w_{\delta,N,\zeta}\in H^s(\Omega)\) such that
\begin{equation*}
    \|\zeta-\mathscr C(\mathsf K_\delta w_{\delta,N,\zeta})\|_\infty \leq\frac{C}{N}, \qquad \text{and} \qquad  \|w_{\delta,N,\zeta}\|_{H^s}\leq Ce^{cN},
\end{equation*}
with constants independent of \(t, \zeta\), \(\delta\), and \(N\). Using the Riesz identity \eqref{eq: regularized Riesz problem} and \(\|\sigma_t\|_{\mathcal M}\leq2\), we obtain
\begin{equation*}
    \begin{aligned}
        \langle\sigma_t,\zeta\rangle &= \langle\sigma_t, \zeta-\mathscr C(\mathsf K_\delta w_{\delta,N,\zeta})\rangle + \langle P(t),w_{\delta,N,\zeta}\rangle_{H^s}\\
        &\leq\frac{C}{N}+Ce^{cN}\sqrt{\mathsf D(t)}.
    \end{aligned}
\end{equation*}
Taking the supremum over the \(1\)-Lipschitz test functions therefore gives
\begin{equation}
\label{eq:rates-polynomial-wasserstein-estimate}
    W_1(\mu,\lambda_t) \leq\frac{C}{N}+Ce^{cN}\sqrt{\mathsf D(t)}.
\end{equation}

Since \(\mathsf e(\cdot)\) is nonincreasing and \(\int_0^t \mathsf D(r)\,\dd r\leq\mathsf e(0)\), time averaging and Cauchy--Schwarz yield
\begin{equation*}
    \begin{aligned}
        \mathsf e(t) \leq\frac{1}{t}\int_0^t\mathsf e(r)\,\dd r 
        & \leq\frac{C}{t}\int_0^tW_1(\mu,\lambda_r)\,\dd r\\
        &\leq\frac{C}{N} +\frac{Ce^{cN}}{t}\int_0^t\sqrt{\mathsf D(r)}\,\dd r
        \leq\frac{C}{N} +Ce^{cN}\sqrt{\frac{\mathsf e(0)}{t}}.
    \end{aligned}
\end{equation*}
Fix \(0<\gamma<1/(2c)\) and, for sufficiently large \(t\), choose \(N=\lfloor\gamma\log(2+t)\rfloor\geq d\). The choice of $N$ also ensures that $e^{cN}\leq(2+t)^{c\gamma}$. Since \(c\gamma-1/2<0\), we have the estimate
\[\mathsf e(t)\leq C_s/\log(2+t)+C_st^{c\gamma-1/2} \leq C_s/\log(2+t),\]
where in the last inequality we have increased the constant $C_s$ to absorb the second term.
The uniform initial bound covers the remaining times. Combining the two estimates proves \eqref{eq:energy and maps-rate}. 

\noindent
\textbf{Step 4} (\textit{Other estimates}). Theorem \ref{thm:rates-static-contact-gap} gives \(\mathbb M_1\leq2\omega_h(C\mathsf e(t)^\kappa)\). 
Boundedness of \(\overline\Omega\) implies \(\mathbb M_q(t)\leq C_q \mathbb M_1^{1/q}\). Finally, pairing each current map with the corresponding optimal map at the same source point gives \(\mathbb W_q(t)\leq\mathbb M_q(t)\), which proves \eqref{eq:rates-general-Lq-maps}.
\end{proof}

For the \(p-\)Wasserstein distance cost, the modulus has an explicit form, which gives the following rates.

\begin{corollary}\label{cor:rates-power-costs}
Let \(h(z)=|z|^p/p\), where \(p>1\), and fix \(1\leq s<1+\min\{p-1,1\}/2\). Define 
\begin{equation}
\label{eq:rates-power-exponents}
    \theta_p = \frac{p-1}{p} \; \text{ when } 1<p\leq 2, \qquad \text{ and } \qquad \theta_p = \frac{1}{2(p-1)} \; \text{ when } p>2.
\end{equation}
Then for every $1\leq q<\infty$, there is a constant \(C_{s,p,q}>0\) independent of \(t\) and \(\delta\), such that, for the fixed-\(\delta\) evolution and every \(t>0\),
\begin{equation}
\label{eq:rates-power-conclusions}
        \mathbb W_q(t) \leq\mathbb M_q(t) \leq C_{s,p,q}\mathsf B_\delta(t)^{\theta_p/q}.
\end{equation}
\end{corollary}

\begin{proof}
For $h(z)=|z|^p/p$, the standing assumptions hold with $\alpha=\min\{p-1,1\}$. Hence the exponent $\kappa=\alpha/(1+\alpha)$ appearing in Theorem \ref{thm:mollified-Hs-rates} is given by 
\begin{equation*}
    \kappa = \frac{p-1}{p} \; \text{ when } 1<p\leq 2, \qquad \text{ and } \qquad \kappa = \frac{1}{2} \; \text{ when } p>2.
\end{equation*}
Moreover, Remark \ref{rmk: inverse gradient power costs} provides an explicit inverse-gradient modulus $\omega_h(\cdot)$ given by \eqref{eq: inverse gradient power modulus} such that, for every $r\geq0$, we have $\omega_h(r^\kappa)\leq C_p r^{\theta_p}$, where $\theta_p$ is defined in \eqref{eq:rates-power-exponents}. Substituting this estimate into the bounds of Theorem \ref{thm:mollified-Hs-rates}, and absorbing constants independent of $t$ and $\delta$, yields
\begin{equation*}
\mathbb M_q(t)\leq C_{s,p,q}\mathsf B_\delta(t)^{\theta_p/q}.
\end{equation*}
Using $\mathbb W_q(t)\leq\mathbb M_q(t)$ completes the proof.
\end{proof}

The energy gap estimate only shows a logarithmic decay for \(\delta\) fixed. However, our estimates suggest annealing \(\delta\) to get an algebraic convergence rate.

\begin{corollary}[Annealing for power costs]\label{cor:rates-annealing}
Let \(h(z)=|z|^p/p\), where \(p>1\), and fix \(1\leq s<1+\min\{p-1,1\}/2\). Set \(\delta(t):=\delta_0/(1+t)\). At the \(n\)-th step of the discrete scheme, use the direction
    \begin{equation*}
        G_n:=\mathsf K_{\delta(n\tau)} \mathrm P_{\delta(n\tau),s}[\Phi_n^c].
    \end{equation*}
    Then the following hold.
    \begin{enumerate}[label=(\roman*)]
 \item The corresponding interpolants admit subsequential continuum limits \(\overline\varphi,\overline{\psi} \in C^{0,1}_\mathrm{loc}([0,\infty)\times \overline\Omega)\), locally uniformly in time and space. These still satisfy the energy--dissipation inequality \eqref{eq: continuum EDI} for \(\mathsf D(t):=\|\mathrm P_{\delta(t),s} [\overline\psi(t)]\|_{H^s(\Omega)}^2\).
 \item For every $1\leq q<\infty$, there exist constants \(A_0,C_{s,p,q}>0\), such that for every \(t\geq0\)
    \begin{equation}\label{eq:rates-annealed-general}
    \mathsf e(t)\leq\frac{A_0}{1+t}
    \qquad\text{and}\qquad
    \mathbb W_q(t)\leq\mathbb M_q(t)
    \leq C_{s,p,q}(1+t)^{-\theta_p/q},
    \end{equation}
    with $\theta_p$ as in \eqref{eq:rates-power-exponents}. The constants depend only on the standing data, \(s\), \(p\), \(\delta_0\), and the initial energy gap.
\end{enumerate}

\end{corollary}

\begin{proof}
    Fix \(T>0\). On \([0,T]\), the smoothing scale lies in \([\delta_0/(1+T),\delta_0]\), so the smoothing and discrete increment bounds are uniform on $[0,T]$. We also have that \(\delta(\tau\lfloor t/\tau\rfloor)\to\delta(t)\) uniformly on \([0,T]\). Joint continuity of the ascent direction in the mollification scale and $c$-concave function allows the compactness and conjugate-equation arguments of Theorem \ref{thm: continuum limit dynamics - main} to apply on \([0,T]\). A diagonal extraction gives a trajectory \(\overline\varphi,\overline\psi\in C_{\mathrm{loc}}^{0,1}([0,\infty)\times\overline\Omega)\). Its energy gap is locally Lipschitz and satisfies \(-\mathsf e'(t)\geq \mathsf D(t)\) for almost every \(t>0\).

    The major difference comes from the differential inequality in Step 2 of the proof of Theorem \ref{thm:mollified-Hs-rates}. Choose \(A_0\geq\max\{\mathsf e(0), \, 2a\delta_0, \, 4M_s^2\}\), so that \((A_0-a\delta_0)^2\geq M_s^2A_0\), and define
\begin{equation*}
    g(t):=\left(\mathsf e(t)-\frac{A_0}{1+t}\right)_+.
\end{equation*}
Then \(g\) is locally Lipschitz and \(g(0)=0\). Using \eqref{eq:mollified-continuum-energy-coercivity} with \(\delta=\delta(t)\) and \(-\mathsf e'(t)\geq \mathsf D(t)\), we obtain, for almost every \(t\) such that \(g(t)>0\),
\begin{equation*}
    \begin{aligned}
        g'(t) &=\mathsf e'(t)+\frac{A_0}{(1+t)^2}\;\leq -\frac{1}{M_s^2} \left(g(t)+\frac{A_0-a\delta_0}{1+t}\right)^2 +\frac{A_0}{(1+t)^2}\; 
        \leq-\frac{g(t)^2}{M_s^2},
    \end{aligned}
\end{equation*}
where the last inequality follows from the choice of \(A_0\). On \(\{g=0\}\), we have \(g'=0\) almost everywhere, so \(g'\leq-g^2/M_s^2\) holds almost everywhere on \((0,\infty)\). Since \(g\geq0\) and \(g(0)=0\), it follows that \(g\equiv0\). This implies
\begin{equation*}
    \mathsf e(t)\leq\frac{A_0}{1+t} \qquad\text{for every }t\geq0.
\end{equation*}
    The proof for the other estimates doesn't change, and using the explicit exponents for the $p$ cost from Corollary \ref{cor:rates-power-costs} gives the transport-map estimates \eqref{eq:rates-annealed-general}.
\end{proof}

\begin{center}
    \textsc{Acknowledgments}
\end{center}
This work was partially supported by the Deutsche Forschungsgemeinschaft–320021702/GRK2326– Energy, Entropy, and Dissipative Dynamics (EDDy) while both authors were affiliated with RWTH Aachen University. 
L.G. also acknowledges support from the RTG grant of the Department of Mathematics, at the University of Utah (Award no. NSF DMS-2136198). The authors are grateful for useful discussions with Maria G. Westdickenberg on the HED method for convergence rates. We also thank Raghavendra Venkatraman for useful comments on earlier versions of the paper.

\bibliographystyle{amsplain}
\bibliography{references}

\end{document}